\documentclass[11pt,reqno,a4paper]{amsart}
\usepackage[T1]{fontenc}
\usepackage{lmodern}
\usepackage{amsmath,amssymb,amsthm,mathtools}
\usepackage[margin=30mm,top=28mm,bottom=28mm]{geometry}
\usepackage{microtype}
\usepackage{enumitem}
\usepackage{array}
\usepackage{booktabs}
\newcolumntype{L}[1]{>{\raggedright\arraybackslash}p{#1}}
\usepackage{needspace}
\usepackage{xcolor}
\usepackage[hidelinks,bookmarksnumbered=true]{hyperref}
\newcommand{\doi}[1]{\href{https://doi.org/#1}{\mbox{https://doi.org/}\nolinkurl{#1}}}

\theoremstyle{plain}
\newtheorem{theorem}{Theorem}[section]
\newtheorem{lemma}[theorem]{Lemma}
\newtheorem{proposition}[theorem]{Proposition}
\newtheorem{corollary}[theorem]{Corollary}
\theoremstyle{definition}

\newtheorem{definition}[theorem]{Definition}
\newtheorem{remark}[theorem]{Remark}
\numberwithin{equation}{section}

\makeatletter
\def\section{\@startsection{section}{1}%
  \z@{1.8\linespacing\@plus\linespacing\@minus.3\linespacing}%
  {.7\linespacing\@plus.2\linespacing}%
  {\normalfont\scshape\centering}}
\def\subsection{\@startsection{subsection}{2}%
  \z@{1.2\linespacing\@plus.6\linespacing\@minus.2\linespacing}%
  {.45\linespacing\@plus.1\linespacing}%
  {\normalfont\bfseries}}
\makeatother

\newcommand{\dd}{\,\mathrm d}
\newcommand{\SM}{\mathbb S M}
\newcommand{\diver}{\operatorname{div}}
\newcommand{\ip}[2]{\langle #1,#2\rangle}
\newcommand{\norm}[1]{\left\|#1\right\|}
\newcommand{\E}{\mathbb E}
\newcommand{\PP}{\mathbb P}
\newcommand{\Nav}{\mathcal P}

\newif\ifproofmarks
\proofmarksfalse
\newcommand{\keypt}[1]{\ifproofmarks\textcolor{red}{#1}\else#1\fi}

\newif\ifrevisionmarks
\revisionmarksfalse
\newcommand{\rev}[1]{\ifrevisionmarks{\color{red}#1}\else#1\fi}
\newenvironment{revision}
  {\begingroup\ifrevisionmarks\color{red}\fi}
  {\endgroup}

\newif\ifnewmarks
\newmarksfalse
\newcommand{\revnew}[1]{\ifnewmarks{\color{red}#1}\else#1\fi}
\newenvironment{newrevision}
  {\begingroup\ifnewmarks\color{red}\fi}
  {\endgroup}

\setlist[enumerate,1]{label=\textup{(\roman*)},ref=\textup{(\roman*)},
  leftmargin=*,itemsep=5pt,topsep=6pt}
\allowdisplaybreaks[2]
\title[Lyapunov bounds and positivity criteria]{Lyapunov exponents of volume-preserving stochastic flows: quantitative lower bounds and positivity criteria}
\newcommand{\dlutaddress}{School of Mathematical Sciences, Dalian University of
  Technology, Dalian 116024, P.~R.~China}

\author[Zhenxin Liu]{Zhenxin Liu$^{1}$}
\author[Ziting Liu]{Ziting Liu$^{1}$}
\author[Lixin Zhang]{Lixin Zhang$^{1,*}$}

\thanks{$^{1}$\dlutaddress.}
\thanks{Zhenxin Liu. Email: \texttt{zxliu@dlut.edu.cn}.}
\thanks{Ziting Liu. Email: \texttt{ZitingLiu@outlook.com}.}
\thanks{$^*$Lixin Zhang (Corresponding author). Email: \texttt{lixinzhang8@hotmail.com}.}

\date{December 19, 2026}
\keywords{Lyapunov exponents, stochastic differential equations,
volume-preserving stochastic flows, lower bounds, positivity criteria}
\subjclass[2020]{Primary 37H15; Secondary 60H10, 58J65, 37A50}
\hypersetup{
  pdftitle={Lyapunov exponents of volume-preserving stochastic flows: quantitative lower bounds and positivity criteria},
  pdfauthor={Zhenxin Liu, Ziting Liu, Lixin Zhang},
  pdfsubject={Quantitative rigidity, general-noise certificates, and Lyapunov bounds},
  pdfkeywords={SDE, Lyapunov exponent, Fisher information, invariant metric}
}

\begin{document}
\setlength{\abovedisplayskip}{6pt plus 2pt minus 2pt}
\setlength{\belowdisplayskip}{6pt plus 2pt minus 2pt}
\setlength{\jot}{2pt}

\begin{abstract}
For volume-preserving stochastic differential equations (SDEs)
on $n$-dimensional compact connected manifolds, we prove quantitative lower bounds for the top
Lyapunov exponent $\lambda_1^\epsilon$. Under the strong H\"ormander
condition, we show that
$\lambda_1^\epsilon\ge(2\epsilon/n)\rho$, where $\rho\ge0$ is the minimal
Fisher-information energy of the lifted noise fields, and that
$\lambda_1^\epsilon>0$ for every smooth drift
and every $\epsilon>0$ is equivalent to each of the
following
four conditions: the absence of a common invariant metric, the absence of a
common invariant probability measure for the lifted noise flows, $\rho>0$,
and noncompactness of the noise-flow closure. Under the parabolic H\"ormander condition and a positive stationary
density, the Killing defect of a moment metric induced by an auxiliary
diffusion controls the exponent and gives a Killing-defect bound.
For Killing noise with a
conditional Poincar\'e gap, positivity is equivalent to a single averaged
drift condition, which also yields an explicit lower bound. Three
examples---the Baxendale--Rozovskii four-mode flow, the Kolmogorov flow
with two noises, and Arnold--Beltrami--Childress (ABC) flows with
additive noise---demonstrate the applicability and effectiveness of the
results. \revnew{For the Kolmogorov flow with two noises, the bounds capture the
sharp small-noise rate $\lambda_1^\epsilon\asymp\epsilon^{1/3}$ for the
shear noise.}
\end{abstract}

\maketitle

\vspace*{-2\baselineskip}
\begingroup
\setlength{\baselineskip}{12pt}
\tableofcontents
\endgroup
\clearpage

\section{Introduction}\label{sec:main}

The Lyapunov exponent quantifies the stability and chaotic behavior of
a dynamical system by measuring how trajectories respond to small changes
in initial conditions: positive and negative exponents correspond to
exponential expansion and contraction, respectively. The sign of the top
exponent thus tells whether nearby trajectories separate or converge. It
is therefore a central question whether this exponent is positive. For a
given equation, the goal is to read off this sign directly from its
coefficients.

Let $M$ be a compact connected smooth
Riemannian manifold without boundary, $n:=\dim M\ge2$. The reference
metric $g_0$ and volume density are fixed; orientability is not required.
Let $X_0,\ldots,X_r$ be smooth vector fields and
$W^1,\ldots,W^r$ independent standard Brownian motions. We consider
\begin{equation}\label{eq:sde}
\mathrm dx_t=X_0(x_t)\,\mathrm dt+
\sqrt\epsilon\sum_{k=1}^{r}X_k(x_t)\circ\mathrm dW_t^k,
\qquad \epsilon>0,
\end{equation}
with
\begin{equation}\label{eq:volume}
\diver X_k=0,\qquad k=0,\ldots,r.
\end{equation}
By Kunita \cite{Kunita}, equation \eqref{eq:sde} generates a smooth stochastic
flow, denoted by $\phi_{t,\omega}$. The upper top Lyapunov exponent is
\begin{equation}\label{eq:top}
\lambda_1^\epsilon(x,\omega)
:=\limsup_{t\to\infty}\frac1t\log\norm{D_x\phi_{t,\omega}}.
\end{equation}

The Lyapunov exponent was introduced by Lyapunov \cite{Lyapunov1992}
at the end of the nineteenth century to measure the stability of
ordinary differential equations. For random products, Furstenberg and Kesten
\cite{FurstenbergKesten} proved the almost sure existence of the top
exponent, and Oseledets \cite{Oseledets} established the multiplicative
ergodic theorem and the full Lyapunov spectrum. Pesin \cite{Pesin} and Ruelle \cite{Ruelle}
developed the stable manifold theory. For stochastic flows, Kunita
\cite{Kunita} established smoothness and the cocycle property.
Carverhill \cite{Carverhill} and Liu and Qian \cite{LiuQian} developed
the ergodic theory and the multiplicative ergodic theorem; see Arnold
\cite{Arnold1998} for a systematic account. Baxendale
\cite{Baxendale} related the exponents to relative entropy and invariant
geometry. These classical results are mainly qualitative: they characterize the
exponents and their stability properties, but they do not provide
positivity criteria.

\rev{We briefly recall the deterministic background. Newhouse
\cite{Newhouse1974,Newhouse1979} constructed open sets of
diffeomorphisms with infinitely many sinks and wild hyperbolic sets
produced by persistent homoclinic tangencies; for conservative systems,
Bochi \cite{Bochi2002} showed that a residual set of
$C^1$ area-preserving surface diffeomorphisms consists of maps which
are either Anosov or have all Lyapunov exponents zero almost everywhere, and
Bochi and Viana \cite{BochiViana2005} extended these dichotomies to
higher dimensions. Positive exponents nevertheless arise in specific
settings: rank-one
attractors \cite{WangYoung2008}, shear-induced chaos \cite{LinYoung2008},
and small random perturbations of area-preserving maps including the
standard map \cite{BlumenthalXueYoung2017}. Symmetries of an attractor can
also force multiplicities among its Lyapunov exponents
\cite{AstonMelbourne2006}. See
\cite{Young1995,Young2008,Young2013} for surveys and for the programme of
geometric positivity criteria.}

\rev{For stochastic flows, the Ledrappier--Young entropy formula
\cite{LedrappierYoung1988} links entropy to Lyapunov exponents, and Liao
\cite{Liao1997,Liao2000} derived Lyapunov-exponent formulas for stochastic
flows on compact manifolds and studied their decomposition. Kelly and
Melbourne \cite{KellyMelbourne2016} studied smooth approximations of
stochastic differential equations.
Qualitative results on positivity go back to Carverhill
\cite{Carverhill1987}, Baxendale and Stroock \cite{BaxendaleStroock} and
Bougerol \cite{Bougerol}. Dolgopyat, Kaloshin and Koralov \cite{DKK}
instead take positivity, $\lambda_1>0$, as a standing assumption (their
condition~(E)); for their measure-preserving flows it follows from their
nondegeneracy conditions via Baxendale's theorem \cite{Baxendale}, and
they exploit it to obtain strong statistical properties of the flow.
More recent quantitative results include Fisher-information estimates for
the top exponent \cite{BBPS} and positivity of the top Lyapunov exponent
for Lagrangian flows in stochastic fluid models \cite{BBPSJEMS}. In the
opposite direction, transport noise can induce stabilisation and enhanced
dissipation \cite{GessYaroslavtsev}. The present paper provides
explicit computable lower bounds, together with exact positivity criteria,
for a broad class of volume-preserving flows.}

The geometric counterpart of positivity is a rigidity alternative: if a
smooth metric is invariant under the drift and noise fields, the flow is
isometric for it and every exponent vanishes by Baxendale
\cite{Baxendale1986}. \rev{Thus an invariant metric rules out
positivity, and the quantitative theory measures how far a given noise is
from admitting one.} Baxendale \cite{Baxendale} related the Lyapunov exponents to relative
entropy, and Bedrossian, Blumenthal and Punshon-Smith \cite{BBPS}
obtained a Fisher-information identity for the top exponent, while
specific-flow results \cite{ArnoldEizenbergWihstutz,CotiZelatiNavarro}
provide complementary information. \rev{Bedrossian and Wu
\cite[Theorem~1.1]{BW} proved a quantitative dichotomy: for their class of
non-dissipative SDEs, either $\lambda_1^\epsilon=0$ for every $\epsilon$ or
$\lambda_1^\epsilon>0$ for every $\epsilon$, and in the latter case the
decay as $\epsilon\to0$ is no faster than linear.} Motivated by these
approaches, we
study equivalent positivity conditions, uniform over divergence-free drifts
for every $\epsilon>0$, and derive explicit lower bounds.

Two features make positivity difficult to decide. First, the
Furstenberg--Khasminskii formula \cite{Furstenberg,Khasminskii1967} expresses
the exponents as averages over the unit tangent bundle against the
stationary measure of the lifted process; it is a characterization rather
than a criterion, because that measure is rarely explicit. Second,
positivity is to be characterized for a whole family of equations (all
$\epsilon>0$), so we need a rigidity condition that singles out
$\lambda_1^\epsilon=0$. A useful criterion must therefore avoid
the unknown stationary measure and capture the exact zero case.

Our first main result is a drift-uniform bound
(Theorem~\ref{thm:main}). Under the strong H\"ormander condition
\eqref{eq:hormander} for the lifted noise fields on $\SM$, we prove that
\begin{equation}\label{eq:intro-bound}
\lambda_1^\epsilon\ge\frac{2\epsilon}{n}\rho
=\frac{2\epsilon}{n}
\inf_{\substack{u\in C^\infty(\SM;\mathbb R)\\
\|u\|_2=1}}
\sum_{k=1}^{r}
\left\|\left(\widetilde X_k+\tfrac12\diver\widetilde X_k\right)u\right\|_2^2.
\end{equation}
The infimum is the minimal Fisher-information energy of the lifted noise
fields; it depends only on them and their divergences, so the same lower
bound holds for all smooth drifts and all $\epsilon>0$. We also prove
that the following five conditions are equivalent, each reflecting a
different perspective---geometry, ergodic theory, spectral theory,
dynamical systems, and group theory:
\[
\begin{aligned}
&\text{the noise fields admit no common invariant metric}\\
&\iff \text{the lifted noise flows share no common invariant probability}\\
&\iff \rho>0\\
&\iff \lambda_1^\epsilon>0\ \text{for all }X_0,\epsilon\\
&\iff \text{the noise-flow closure }G\text{ is noncompact}.
\end{aligned}
\]
For the positivity test, positive test functions suffice: each
positive $u$ yields an explicit lower bound, and a single such function
whose bound is positive already certifies positivity
(Theorem~\ref{thm:positive-tests}).

Our second main result measures the failure of a common invariant metric.
Let $h$ be the stationary density of the auxiliary diffusion generated by
the sum of squares of the lifted vector fields
$\widetilde X_0,\ldots,\widetilde X_r$. Under the parabolic
H\"ormander condition and a positive smooth stationary density, the
Killing defect controls the top exponent and gives the explicit lower
bound of Theorem~\ref{thm:rigidity-main}\textup{(i)}:
\[
\lambda_1^\epsilon
\ge\frac{\epsilon\,\mathcal D_s(X)^{2}}
 {2nK_s^{2}\bigl(A_s+\epsilon B_s\bigr)^{2}}
\ge\frac{\epsilon}{1+\epsilon^{2}}\,
 \frac{\mathcal D_s(X)^{2}}{2nK_s^{2}\bigl(A_s^{2}+B_s^{2}\bigr)} .
\]
\rev{Its constants are operator norms from the construction, independent of
$\epsilon$; no stationary density of the lifted process enters, the only
stationary input being the auxiliary-diffusion density $h$, which depends
on the drift but not on $\epsilon$. The estimate is therefore
quantitative rather than numerical.} The defect vanishes exactly
when the drift and the noise fields admit a common invariant metric, and
this is exactly when $\lambda_1^\epsilon=0$, that is,
\[
\rev{
\lambda_1^{\epsilon}=0
\iff
\text{the }X_0,\ldots,X_r\text{ admit a common invariant metric}
\iff
\mathcal D_s(X)=0 ,}
\]
\rev{so the characterization is an equivalence, not merely a
sufficient condition.} No Killing-noise or conditional-gap assumption is
imposed. See
Theorem~\ref{thm:rigidity-main}\textup{(ii)} for a finite differential
test valid for general noise.

The stationary measure of the lifted process is rarely explicit, so the
Fisher-information identity alone does not yield a computable bound. To
overcome this, we use a ground-state transformation for the drift-uniform
bound and an auxiliary diffusion and moment metric for the rigidity bound;
the resulting constants do not involve the stationary density of the
lifted process.

\begin{revision}
Compared with the previous results, ours improve in three respects. First,
Bedrossian, Blumenthal and Punshon-Smith \cite{BBPS} combine the
Fisher-information identity with a quantitative regularity estimate for the
stationary density to obtain small-noise lower bounds with implicit
constants; our ground-state transformation avoids that density, and $\rho$
in \eqref{eq:intro-bound} involves only the noise fields, so the bound is
explicit and drift-uniform.
Second, for measure-preserving flows, Dolgopyat, Kaloshin and Koralov
\cite[p.~4]{DKK} show that their conditions (A)--(D) yield positivity of
the top exponent (their condition~(E)) via Baxendale's theorem
\cite{Baxendale}. In Theorem~\ref{thm:main}, positivity for all
drifts is instead equivalent to the weaker explicit condition that no
common invariant metric exists, and the theorem also gives the
quantitative lower bound \eqref{eq:intro-bound}. Third, the
dichotomy of Bedrossian and Wu \cite[Theorem~1.1]{BW} does not say which of
its two alternatives occurs, whereas our criterion, with the noise fixed
and the drift quantified over, decides whether $\lambda_1^\epsilon>0$ for
every smooth divergence-free drift and every $\epsilon>0$, and identifies
the degenerate case with the existence of a common invariant metric; for a
prescribed drift this case is decided instead by
Theorem~\ref{thm:rigidity-main}.

\revnew{It is worth noting that compactness of the base manifold is not essential
to the divergence criterion of Theorem~\ref{thm:rigidity-main}\textup{(iv)}.
In Appendix~\ref{app:euler} we develop a noncompact version for Euler-type
systems with weak dissipation on $\mathbb R^n$ ($n\ge2$), with stationary
laws of the underlying process replacing the normalized volume. As an
application, this yields the divergence theorem of Bedrossian, Blumenthal
and Punshon-Smith \cite[Theorem~C]{BBPS} in this weakly dissipative setting.}

Earlier qualitative results are complementary: Carverhill proved a
Furstenberg-type dichotomy for incompressible random diffeomorphisms
\cite[Theorem~1]{Carverhill1987} and, for flows of SDEs, a verifiable
bracket criterion for $\lambda_1>0$
\cite[Theorem~3.2]{Carverhill1987}; Bougerol \cite[Section~6.3]{Bougerol}
compared the Lyapunov exponents and, under a related bracket condition
on the special linear frame bundle, proved that the whole spectrum is
simple \cite[Theorem~6.3.11]{Bougerol}.
Related characterizations of the zero case are given in
\cite{Baxendale,BaxendaleStroock}, where it is shown that, in the
volume-preserving setting, $\lambda_1=0$ if and only if the flow is
isometric for some smooth Riemannian metric. Neither bracket criterion provides an explicit positive lower bound for
the top exponent. Theorems~\ref{thm:main} and~\ref{thm:rigidity-main}
give such bounds and recast the zero-case equivalence above through the
explicit condition that no common invariant metric exists and the
explicit defect $\mathcal D_s(X)$, respectively.
\end{revision}

Besides the two main bounds, we obtain positivity criteria and further
lower bounds adapted to special structures: group-compactness or
fixed-point tests (Theorem~\ref{thm:main}\textup{(v)},
Remark~\ref{rem:main-comments}) replace the search for an invariant
metric; the finite-time differential certificates of
Theorem~\ref{thm:finite-certificate} give single-time tests; for Killing
noise, under a conditional Poincar\'e gap, a single noise-averaged drift
test gives the explicit bounds of Theorems~\ref{thm:effective-main}
and~\ref{thm:effective-contraction}. Since all these estimates bound the
same quantity $\lambda_1^\epsilon$ from below, they can be combined by
taking their maximum.

These results turn structural information into verifiable tests and explicit bounds.
Complementing the small-$p$ spectral analysis of Gess and Yaroslavtsev
\cite{GessYaroslavtsev}, Theorem~\ref{thm:finite-certificate}
characterizes positivity by strict contraction of the symmetrized
half-density operator at any prescribed time $t>0$. Theorem~\ref{thm:effective-main}
refines the Bedrossian--Wu dichotomy \cite{BW}: for Killing noise with a
conditional Poincar\'e gap it gives a necessary and sufficient scalar
test, independent of $\epsilon$, that yields an explicit lower bound for
every $\epsilon>0$. Theorem~\ref{thm:effective-contraction} adapts the
hypocoercivity method of Dolbeault, Mouhot and Schmeiser \cite{DMS}: an
explicit drift-dependent weight converts exponential decay of the
half-density semigroup into a quantitative lower bound for the top
Lyapunov exponent.

Three examples illustrate the criteria, each in a different regime of
the hypotheses. The first is the Baxendale--Rozovskii four-mode noise on
$\mathbb T^2$ \revnew{(see Theorem~\ref{thm:nonkilling-explicit})}. It
satisfies the strong bracket condition
\eqref{eq:hormander}, so the bound of Theorem~\ref{thm:main} applies, and
its evaluation through the single-function criterion of
Theorem~\ref{thm:positive-tests} gives $\lambda_1^\epsilon>\epsilon/5$ for
every smooth divergence-free drift, with a constant computed from the noise
alone.

The second is the Kolmogorov flow \revnew{(see
Theorem~\ref{thm:kolmogorov-realizations})}. The parabolic condition
\eqref{eq:parabolic} holds, so Theorem~\ref{thm:rigidity-main} applies.
The two noises have the same generator, so the generator cannot
distinguish them; their Lyapunov exponents can, since the spectra differ,
$(0,0)$ and $(\lambda_1^\epsilon,-\lambda_1^\epsilon)$. The criterion of
Theorem~\ref{thm:rigidity-main} works with the lifted fields, giving
$\lambda_1^\epsilon\ge4\epsilon/(\sqrt{61}+12\epsilon)^2>0$
in the shear realization.
\begin{newrevision}
Moreover, Theorem~\ref{thm:kolmogorov-realizations}\textup{(iii)}
yields explicit upper and lower bounds:
\[
\frac{1}{64}\min\{\epsilon^{1/3},1\}\le\lambda_1^\epsilon\le\epsilon^{1/3}.
\]
Thus $\lambda_1^\epsilon$ is of order $\epsilon^{1/3}$ as
$\epsilon\to0$.
\end{newrevision}

The third is the ABC family with additive translation noise \revnew{(see
Theorem~\ref{thm:abc-main})}. For ABC drifts
with all three coefficients nonzero, Theorem~\ref{thm:abc-main} derives an
explicit lower bound from Theorem~\ref{thm:effective-main} and explicit upper
bounds from the Furstenberg--Khasminskii formula and stationarity, valid for
every $\epsilon>0$ and determined by $\nabla X_0(0)X_k(0)$ alone. The
spectrum is $(\lambda_1^\epsilon,0,-\lambda_1^\epsilon)$. The bounds have
matching order at large noise, while at small noise only the lower bound is
linear.
Finally, Ovchinnikov et al. \cite{OvchinnikovEtAl} compute the averaged
evolution operator numerically, whereas we compute the almost-sure
Lyapunov spectrum of each trajectory.

In summary, the three examples make the comparison above concrete. All
three estimates hold for every $\epsilon>0$: the first is uniform over
smooth divergence-free drifts, giving $\lambda_1^\epsilon\ge\epsilon/5$
for the four-mode noise; the second compares two noises for the fixed
Kolmogorov drift, giving the spectra $(0,0)$ and
$(\lambda_1^\epsilon,-\lambda_1^\epsilon)$; and the third covers every ABC
drift with $b_1b_2b_3\ne0$, giving the two-sided bounds of
Theorem~\ref{thm:abc-main}. In each case the conclusion is quantitative,
whereas the bounds of \cite{BBPS,BW} are asymptotic in the
noise or tied to the stationary density, and in the volume-preserving case
\cite{DKK} derives positivity from (A)--(D) without giving a quantitative
lower bound for the top exponent.

This paper is organized as follows. In Section~\ref{sec:stationary}, we
introduce some preliminaries and supporting results. In
Section~\ref{sec:noise-geometry}, we prove a lower bound that is uniform in
the drift and give equivalent conditions for positivity (see
Theorem~\ref{thm:main}); we also show that a single positive test function
suffices (see Theorem~\ref{thm:positive-tests}). In
Section~\ref{sec:finite-time}, we prove a quantitative rigidity bound in
which the Killing defect of an auxiliary metric measures the failure of a
common invariant metric (see Theorem~\ref{thm:rigidity-main}); we further
give finite-time tests for positivity (see
Theorem~\ref{thm:finite-certificate}) and, for Killing noise under a
conditional Poincar\'e gap, reduce positivity to a single scalar test (see
Theorem~\ref{thm:effective-main}). Finally, in Section~\ref{sec:abc}, we
apply the results to the Baxendale--Rozovskii four-mode flow
\revnew{(see Theorem~\ref{thm:nonkilling-explicit})}, the
Kolmogorov flow with two noises
\revnew{(see Theorem~\ref{thm:kolmogorov-realizations})}, and ABC flows
\revnew{(see Theorem~\ref{thm:abc-main})},
obtaining explicit bounds and spectra. \revnew{In
Appendix~\ref{app:euler}, we extend the small-noise divergence criterion
to weakly dissipative Euler systems on $\mathbb R^n$.}

\section{Preliminaries}\label{sec:stationary}

This section fixes the hypotheses and notation, and recalls the standard
results used below.

\subsection{Setting and notation}

Recall the SDE \eqref{eq:sde} from the Introduction. Its smooth
stochastic flow is a measurable family of $C^\infty$ diffeomorphisms
$\phi_{t,\omega}$, with $\phi_{0,\omega}=\operatorname{id}$, such that
$t\mapsto\phi_{t,\omega}(x)$ solves \eqref{eq:sde} and
\[
\phi_{s+t,\omega}=\phi_{t,\theta_s\omega}\circ\phi_{s,\omega},
\qquad (\theta_s\omega)(t):=\omega(s+t)-\omega(s).
\]
Its global existence and
smoothness follow from
\cite[Theorem~2.7.7]{Kunita}. The derivative
$D_x\phi_{t,\omega}:T_xM\to T_{x_t}M$ satisfies
\begin{equation*}
\mathrm D\,D_x\phi_{t,\omega}
=\nabla X_0(x_t)D_x\phi_{t,\omega}\,\dd t+
\sqrt\epsilon\sum_{k=1}^{r}
\nabla X_k(x_t)D_x\phi_{t,\omega}\circ\dd W_t^k,
\qquad D_x\phi_{0,\omega}=I,
\end{equation*}
where $\nabla$ is the Levi--Civita connection of $g_0$ and $\mathrm D$
denotes the covariant Stratonovich differential along $x_t$.
\rev{Under the hypotheses of Lemma~\ref{lem:FK}
below---\eqref{eq:volume}, \eqref{eq:parabolic} and
\eqref{eq:finite-stationarity}---for each fixed $x$ the limsup in
\eqref{eq:top} is almost surely a limit with a deterministic value
independent of $x$, denoted by $\lambda_1^\epsilon$.} We use $|\cdot|$ for tangent-vector norms
and $\|\cdot\|$ for operator norms.

Write
\[
\SM:=\{(x,z):x\in M,\ z\in T_xM,\ |z|=1\},\qquad
\mathbb S_xM:=\{z\in T_xM:|z|=1\}.
\]
The reference probability $\dd w$ is the product of normalized base
Riemannian volume and normalized sphere measure:
\[
\int_{\SM}F\dd w
=\frac{1}{\operatorname{vol}(M)}\int_M\left(
\frac{1}{|\mathbb S^{n-1}|}
\int_{\mathbb S_xM}F(x,z)\dd z\right)\dd\mathrm{vol}(x),
\]
where $\dd\mathrm{vol}$ is the Riemannian volume density,
$|\mathbb S^{n-1}|=2\pi^{n/2}/\Gamma(n/2)$ is the volume of the unit
sphere, and $\int_{\SM}\dd w=1$. Fiber integrals are written with the
unnormalized sphere measure $\dd z$; normalizing both parts of a fiber
ratio leaves it unchanged. We write $\langle a\rangle_x$ for the normalized
fiber average of $a$ and $\dd m$ for the normalized base volume:
\[
\langle a\rangle_x:=\frac1{|\mathbb S^{n-1}|}
\int_{\mathbb S_xM}a(x,z)\dd z,\qquad
\dd m:=\frac{\dd\mathrm{vol}}{\operatorname{vol}(M)},
\]
so that $\dd w=\dd m\otimes\dd z/|\mathbb S^{n-1}|$ and $\int_M\dd m=1$.

Let $I$ be the identity on $T_xM$, let $z\otimes z$ be the orthogonal
projection onto $\mathbb Rz$, and put
\[
\Pi_z:=I-z\otimes z,
\qquad
\Pi_zw=\langle w,z^\perp\rangle z^\perp
\quad\bigl(w\in\mathbb R^2\bigr),
\]
the second identity because $\{z,z^\perp\}$ is an orthonormal basis of
$\mathbb R^2$. The linearization of $X_k$ acts on $z$ as the vector
$\nabla X_k(x)z$, so the vertical part of the lift is
\[
\Pi_z\nabla X_k(x)z
=\bigl\langle\nabla X_k(x)z,\ z^\perp\bigr\rangle z^\perp .
\]
In the induced horizontal--vertical splitting,
\begin{equation}\label{eq:lift}
\widetilde X_k(x,z)
:=\bigl(X_k(x),\Pi_z\nabla X_k(x)z\bigr),
\qquad
\widetilde{\mathcal L}
:=\widetilde X_0+\frac\epsilon2\sum_{k=1}^{r}\widetilde X_k^2.
\end{equation}
Here $\nabla X_k(x)z:=\nabla_zX_k(x)$.
We write $\widetilde{\mathcal L}^*$ for the adjoint of
$\widetilde{\mathcal L}$ with respect to $\dd w$, characterized by
$\int_{\SM}(\widetilde{\mathcal L}u)v\dd w
=\int_{\SM}u(\widetilde{\mathcal L}^*v)\dd w$ for smooth $u,v$; then
$\widetilde{\mathcal L}^*\mu=0$ means
$\int_{\SM}\widetilde{\mathcal L}a\dd\mu=0$ for every smooth $a$.
Vector fields also act as differential
operators, and their squares denote composition. Divergences and formal
adjoints $*$ on $\SM$ use $\dd w$; so do $L^2$ norms and inner products.
Sobolev and $C^j$ norms on $\SM$ use the Sasaki metric and connection
induced by $g_0$; on $M$, they use $g_0$ and
normalized base volume. Thus, with $\nabla$ the Levi--Civita connection of
the Sasaki metric and $\lvert\cdot\rvert$ the associated pointwise norm,
\[
\|\varphi\|_{H^m(\SM)}^2:=\sum_{j=0}^m\int_{\SM}\lvert\nabla^j\varphi\rvert^2\dd w,
\qquad
\|\varphi\|_{C^k(\SM)}:=\sum_{j=0}^k\sup_{\SM}\lvert\nabla^j\varphi\rvert .
\]
For scalar or tensor distributions, negative norms use the corresponding
dual pairings:
\[
\|T\|_{H^{-s}}:=\sup_{\|\varphi\|_{H^s}\le1}|\langle T,\varphi\rangle|.
\]
In particular, $\widetilde X_i^*h$ also denotes
$\widetilde X_i^*(h\dd w)$ in distributional pairings.

For a vector field $Y$, $Yu$ denotes its directional derivative.
The norm $\|\cdot\|_\infty$ is the supremum norm on $\SM$.
For $a\in C(\SM)$ let
$[a]:=\max_{\SM}a-\min_{\SM}a$ denote the
oscillation.
Scalar tests are real unless stated otherwise. We write $\PP,\E$
for probability and expectation; an integral over $w$ of an expectation
involving $w_t$ starts the process at that integration point.

\begin{revision}
Orders other than integers are read off the spectral scale. Let
$(\lambda_j,e_j)_{j\ge1}$ be the eigenvalues and orthonormal eigenfunctions of
$I+\nabla^*\nabla$ on $\SM$, with $1=\lambda_1\le\lambda_2\le\cdots$, and write
$\varphi=\sum_jc_je_j$. The statements below are standard, and the
corresponding norms on $M$ are treated in the same way.

\begin{definition}\label{def:sobolev-scale}
For real $s\ge0$,
\[
\|\varphi\|_{H^s(\SM)}^2:=\sum_{j\ge1}\lambda_j^{s}\lvert c_j\rvert^2 ,
\]
which is equivalent to the norm above when $s\in\mathbb N$; negative orders keep
the dual definition. On tensor sections the same formula applies componentwise
in smooth frames.
\end{definition}

\begin{proposition}\label{prop:sobolev}
Let $d:=\dim\SM$ and let $E\to\SM$ be a smooth vector bundle.
\begin{enumerate}
\item $H^{q}(E)\subset C^{k}(E)$ when $q>k+d/2$, and
$H^{q+\eta}(E)\subset\subset H^{q}(E)$ for $\eta>0$.
\item For $a<b$ and $\theta\in(0,1)$ there is $C=C(a,b,\theta)$ with
\[
\|u\|_{H^{(1-\theta)a+\theta b}}
\le C\,\|u\|_{H^{a}}^{1-\theta}\|u\|_{H^{b}}^{\theta},
\qquad u\in H^{b}(E).
\]
\end{enumerate}
\end{proposition}
\end{revision}

The hypotheses are of three types: the strong H\"ormander condition for
the noise fields alone, a weaker form of the H\"ormander condition that
also involves the drift, and a conditional Poincar\'e gap for the noise
directions. The bracket conditions use the following Lie-algebraic
notation.

For smooth vector fields $Y,Z$ on $\SM$ and every test function
$u\in C^\infty(\SM)$ let $[Y,Z]u:=Y(Zu)-Z(Yu)$ be the
Lie bracket, and for $m\ge2$ write $[Y_1,\ldots,Y_m]:=[Y_1,[Y_2,\ldots,Y_m]]$
for iterated brackets, with $[Y_1]:=Y_1$. The \emph{Lie span} of a family
$\mathcal Y$ of vector fields is
\[
\operatorname{Lie}\mathcal Y(w)
:=\operatorname{span}\bigl\{[Y_1,\ldots,Y_m](w):\ m\ge1,\
Y_1,\ldots,Y_m\in\mathcal Y\bigr\},
\qquad w\in\SM,
\]
where the brackets are formed as vector fields before evaluation at $w$.
Under a bracket-generating hypothesis, by compactness there is a finite
sufficient bracket length depending on the fields. We use
\begin{equation}\label{eq:bracket-rules}
[aY,Z]=a[Y,Z]-(Za)Y,\qquad [Y,Y]=0\qquad\bigl(a\in C^\infty(\SM)\bigr).
\end{equation}
These identities show that replacing a factor inside a bracket by a
$C^\infty(\SM)$-linear combination of fields keeps the bracket in the
$C^\infty(\SM)$-module generated by the factors and their brackets. Let
$\mathfrak B_V$ be the set of iterated brackets of $V,\widetilde X_1,\ldots,
\widetilde X_r$ of length at least two, that is,
\begin{equation}\label{eq:HV-brackets}
\mathfrak B_V=\bigl\{[Y_1,\ldots,Y_m]:\ m\ge2,\
Y_1,\ldots,Y_m\in\{V,\widetilde X_1,\ldots,\widetilde X_r\}\bigr\},
\end{equation}
and put $\mathcal G_V:=\{\widetilde X_1,\ldots,\widetilde X_r\}\cup\mathfrak B_V$.
For $w\in\SM$ let
\begin{equation*}
\mathcal H_V(w):=\operatorname{span}_{\mathbb R}
\bigl\{W(w):\ W\in\mathcal G_V\bigr\},
\end{equation*}
be the real span of the values at $w$ of the fields in $\mathcal G_V$, that
is, of the noise fields together with the iterated brackets
\eqref{eq:HV-brackets}. Equivalently, the subspaces $\mathcal H_V(w)$ are the
point values of one $C^\infty(\SM)$-module, the one generated by the same
fields, namely
\begin{equation*}
\mathcal H_V=\Bigl\{\sum_{i=1}^{N}a_iW_i:\ N\ge1,\ a_i\in C^\infty(\SM),\
W_i\in\mathcal G_V\Bigr\}.
\end{equation*}
By \eqref{eq:bracket-rules}, $\mathcal H_V$ is unchanged when $V$
is altered by a $C^\infty$-linear combination of the noise fields.

\begin{definition}
The \emph{strong H\"ormander condition} is
\begin{equation}\label{eq:hormander}
\operatorname{Lie}\{\widetilde X_1,\ldots,\widetilde X_r\}(w)
=T_w\SM,\qquad w\in\SM.
\end{equation}
The noise fields alone then generate the whole tangent space.
\begin{revision}
The \emph{parabolic H\"ormander condition} is
\begin{equation}\label{eq:parabolic}
\mathcal H_{\widetilde X_0}(w)=T_w\SM,
\qquad w\in\SM.
\end{equation}
Here the drift contributes only through brackets containing a noise
field.
\end{revision}
\end{definition}

\begin{definition}\label{def:killing}
A vector field $Y$ is \emph{Killing} for a Riemannian metric $g$ if
$\mathcal L_Yg=0$, or equivalently if its deterministic flow preserves $g$.
Here, with $\nabla^g$ the Levi--Civita connection of $g$,
\[
(\mathcal L_Yg)(U,V)
=g(\nabla_U^gY,V)+g(U,\nabla_V^gY).
\]
A \emph{common invariant metric} for a family of fields is a smooth
Riemannian metric for which every field in the family is Killing; it
need not equal $g_0$. \emph{Killing noise} means that
$X_1,\ldots,X_r$ are Killing for $g_0$.
\end{definition}

\begin{remark}\label{rem:killing-no-stretch}
Being Killing means that the flow stretches no direction. Let $\phi_t$ be
the flow of a smooth field $Y$. For every direction $v$, the rate of
change of the squared length of $v$ under the flow is
\begin{equation}\label{eq:killing-length-rate}
\left.\frac{\mathrm d}{\mathrm dt}\right|_{t=0}
\lvert D\phi_tv\rvert_g^2
=2g(\nabla^g_vY,v),
\end{equation}
and, since $\nabla^gg=0$, the right-hand side is the quadratic form of the
Lie derivative,
\begin{equation}\label{eq:killing-quadratic-form}
(\mathcal L_Yg)(v,v)=2g(\nabla^g_vY,v).
\end{equation}
The forward implication below is therefore a consequence of
\eqref{eq:killing-length-rate} and \eqref{eq:killing-quadratic-form}, and
the converse follows by differentiating at $t=0$ and polarizing:
\begin{equation}\label{eq:killing-no-stretch}
\mathcal L_Yg=0
\iff
\lvert D\phi_tv\rvert_g=\lvert v\rvert_g
\quad\text{for all }t\in\mathbb R\text{ and all }v.
\end{equation}
\end{remark}

\subsection{Lifted geometry and half-densities}

The lift in \eqref{eq:lift} is defined in the same way for every smooth
vector field on $M$. We collect its basic properties; for the flow and
isometry assertions see Kunita \cite[Theorem~2.7.7]{Kunita} and Baxendale
\cite{Baxendale}; the lift and divergence identities are recorded in
Bedrossian, Blumenthal and Punshon-Smith \cite[Lemmas~C.2--C.3]{BBPS}; and
the Jacobian formula is their standard change-of-variables formulation.

The normalized derivative process is
\[
z_t:=\frac{D_x\phi_{t,\omega}z}{|D_x\phi_{t,\omega}z|},
\qquad w_t:=(x_t,z_t),\qquad w_0=w=(x,z).
\]
For $k=0,\ldots,r$, let $\phi_t^k$ be the deterministic flow of $X_k$.
Its normalized tangent lift is the flow of $\widetilde X_k$ on $\SM$:
\begin{equation}\label{eq:lifted-flow}
\widetilde\phi_t^k(x,z)
:=\left(\phi_t^k(x),\frac{D_x\phi_t^kz}{|D_x\phi_t^kz|}\right).
\end{equation}

\begin{lemma}\label{lem:prelim-lift}
The manifold $\SM$ is compact and connected, and $w_t$ is a global Feller
diffusion with generator $\widetilde{\mathcal L}$. For smooth fields $X,Y$
on $M$, with bundle projection $\pi(x,z)=x$,
\begin{equation}\label{eq:prelim-lift}
[\widetilde X,\widetilde Y]=\widetilde{[X,Y]},\qquad
\pi_*\widetilde X=X,\qquad
\diver\widetilde X=2\diver X-n\langle z,\nabla_zX\rangle.
\end{equation}
If $\phi$ preserves the reference base volume, its normalized tangent map
satisfies
\begin{equation}\label{eq:prelim-jacobian}
\widehat\phi(x,z):=\left(\phi(x),\frac{D_x\phi z}{|D_x\phi z|}\right),
\qquad
\operatorname{Jac}_{dw}\widehat\phi(x,z)=|D_x\phi z|^{-n}.
\end{equation}
If all $X_0,\ldots,X_r$ are Killing for one smooth metric $g$, then
$\phi_{t,\omega}^*g=g$ almost surely and all Lyapunov exponents vanish.
\end{lemma}

Represent a real half-density relative to $\dd w$ by a function $u$, so
its square is the density $u^2\dd w$. Define
\[
D_Y:=Y+\tfrac12\diver Y,\qquad D_k:=D_{\widetilde X_k}
\quad(k=0,\ldots,r).
\]
Since each $\widetilde X_k$ is a first-order differential operator, the
product rule
\[
Y(fg)=f\,Yg+g\,Yf,\qquad f,g\in C^\infty(\SM),
\]
holds for every $Y\in\{\widetilde X_0,\ldots,\widetilde X_r\}$. From
integration by parts, this rule and \eqref{eq:lift}, every smooth vector
field $Y$ on $\SM$ satisfies
\begin{equation}\label{eq:adjoint}
Y^*=-Y-\diver Y,\qquad\text{hence}\qquad D_Y^*=-D_Y.
\end{equation}
By the standard unitary action associated with a nonsingular transformation,
the identities below are the infinitesimal formulas of the half-density
action.

\begin{lemma}\label{lem:prelim-half-density}
For smooth vector fields $Y,Z$ on $\SM$ and smooth real functions $a,u$,
\begin{gather}\label{eq:prelim-half-density}
[D_Y,D_Z]=D_{[Y,Z]},\qquad
Y^*(u^2)=-2uD_Yu,\qquad
D_Y(au)=aD_Yu+(Ya)u.
\end{gather}
For a diffeomorphism $\Phi$ of $\SM$, the half-density action
\[
U_\Phi u:=(\operatorname{Jac}_{dw}\Phi)^{1/2}u\circ\Phi
\]
is an $L^2(\dd w)$ isometry. In particular, for $f>0$,
$Y^*f=0$ if and only if $D_Y\sqrt f=0$.
\end{lemma}

\subsection{Stationary measures and the Lyapunov spectrum}

\begin{definition}\label{def:stationary-invariant}
A probability $\mu$ on $\SM$ is \emph{stationary for the lifted Markov
semigroup} $P_ta(w):=\E_w[a(w_t)]$ if
$\int P_ta\,\dd\mu=\int a\,\dd\mu$ for every continuous $a$ and $t\ge0$;
equivalently, $\widetilde{\mathcal L}^*\mu=0$ in distributions.
\end{definition}

\indent The density of a stationary probability with respect to $\dd w$,
when it exists, is denoted by $f^\epsilon$ and called the
\emph{stationary density}. For fixed-drift results under
\rev{\eqref{eq:parabolic}} we assume that the stationary density is
smooth, strictly positive and normalized, that is,
\begin{equation}\label{eq:finite-stationarity}
\widetilde{\mathcal L}^{*}f^\epsilon=0,\qquad
f^\epsilon>0,\qquad \int_{\SM}f^\epsilon\dd w=1,
\qquad f^\epsilon\in C^\infty(\SM).
\end{equation}
Under \eqref{eq:hormander}, the density in
\eqref{eq:finite-stationarity} is supplied by Lemma~\ref{lem:density}\textup{(i)}.
For a vector field $Y$ on $\SM$ we use the distributional convention
$\langle Y^*\mu,a\rangle:=\int Ya\,\dd\mu$.

\begin{definition}\label{def:common-invariant}
A Borel probability $\mu$ on $\SM$ is a \emph{common invariant probability}
for the deterministic lifted flows if $(\widetilde\phi_t^i)_*\mu=\mu$ for
every indicated $i$ and $t$, equivalently
$\int\widetilde X_ia\,\dd\mu=0$ for every smooth $a$, that is,
$\widetilde X_i^*\mu=0$ for every indicated $i$.
\end{definition}

\begin{revision}
The following closure will be used when common invariant probabilities are
excluded. Throughout, $G$ denotes only the noise-flow group closure:
\begin{equation}\label{eq:noise-group}
G:=\overline{\bigl\langle\phi_t^k:
 t\in\mathbb R,\ 1\le k\le r\bigr\rangle}
\subset\operatorname{Diff}^{\infty}(M).
\end{equation}
The closure is taken in the $C^\infty$ topology, i.e., smooth
convergence of maps and inverses on compact $M$.
The drift flow is not a generator of $G$. When $G$ is compact, $\dd\psi$
denotes its normalized Haar measure.
\end{revision}

Let $s_1\ge\cdots\ge s_n>0$ be the singular values of
$D_x\phi_{t,\omega}$. For $i=1,\ldots,n$ define
\begin{equation}\label{eq:spectrum}
\lambda_i^\epsilon(x,\omega)
:=\limsup_{t\to\infty}\frac1t\log s_i(D_x\phi_{t,\omega}),
\qquad i=1,\ldots,n.
\end{equation}
These quantities do not depend on a choice of tangent direction; the first
agrees with \eqref{eq:top}.

We recall the following standard form of the multiplicative ergodic theorem
of Oseledets \cite{Oseledets}, in the formulation of Bedrossian and Wu
\cite[Section~2.1]{BW}; see Arnold \cite{Arnold1998} for a systematic
account. \rev{Every system \eqref{eq:sde}--\eqref{eq:volume} satisfies these
hypotheses: a stationary probability exists by compactness, and
\[
\E_\mu\sup_{0\le t\le1}
\bigl(\log^+\|D_x\phi_{t,\omega}\|
+\log^+\|(D_x\phi_{t,\omega})^{-1}\|\bigr)<\infty .
\]}
By ergodicity, the limits in \eqref{eq:spectrum} are almost surely constants
independent of the base point,
$\lambda_1^\epsilon\ge\cdots\ge\lambda_n^\epsilon$.

\begin{theorem}\label{thm:met}
Let $\mu$ be a probability on $\SM$ that is stationary for the lifted
Markov semigroup. Smoothness
and compactness imply
\[
\E_\mu\sup_{0\le t\le1}
\bigl(\log^+\|D_x\phi_{t,\omega}\|
+\log^+\|(D_x\phi_{t,\omega})^{-1}\|\bigr)<\infty.
\]
The limits in \eqref{eq:spectrum} therefore exist for
$(\pi_*\mu)\otimes\PP$-almost every $(x,\omega)$ and are independent of
the smooth reference metric. If $\mu$ is ergodic, they are deterministic
constants $\lambda_1^\epsilon\ge\cdots\ge\lambda_n^\epsilon$.
Under \eqref{eq:volume}, $\sum_i\lambda_i^\epsilon(x,\omega)=0$
wherever the limits exist, so the top exponent is nonnegative.
\end{theorem}

\section{Uniform variational bounds}\label{sec:noise-geometry}

This section first records the stationary identities and the Fisher
identity used throughout, and then proves the lower bounds that do not
involve the drift. Among the latter, the first relates the existence of a
common invariant metric to the vanishing of a Rayleigh quotient and also
gives the bound \eqref{eq:mainbound} uniformly in the drift; the second
replaces the infimum over normalized functions by a supremum over positive
test functions, so that one test function certifies positivity.

\subsection{The Fisher-information identity}

Since $M$ is connected and the fibers $\mathbb S^{n-1}$ are compact and
connected, $\SM$ is compact and connected. Smooth coefficients on a compact manifold are complete, so
\eqref{eq:sde} and its lift admit global solutions and generate a smooth
flow of random diffeomorphisms, and the normalized derivative is a Feller
Markov process with generator $\widetilde{\mathcal L}$, as in
Lemma~\ref{lem:prelim-lift}.

Two identities of the generator are used repeatedly. Since
$\widetilde{\mathcal L}
=\widetilde X_0+\frac\epsilon2\sum_{k=1}^{r}\widetilde X_k^2$ by
\eqref{eq:lift}, the carr\'e du champ identity
\begin{equation}\label{eq:carre}
\widetilde{\mathcal L}(u^2)
=2u\,\widetilde{\mathcal L}u+
\epsilon\sum_{k=1}^{r}|\widetilde X_ku|^2
\end{equation}
holds, and the adjoint has the expansion
\begin{align}\label{eq:Lstar}
\widetilde{\mathcal L}^*
={}&\frac\epsilon2\sum_{k=1}^{r}\widetilde X_k^2
-\widetilde X_0
+\epsilon\sum_{k=1}^{r}(\diver\widetilde X_k)\widetilde X_k \notag\\
&-\diver\widetilde X_0+
\frac\epsilon2\sum_{k=1}^{r}
\left[\widetilde X_k(\diver\widetilde X_k)
+(\diver\widetilde X_k)^2\right],
\end{align}
in which every term of the second line is a zeroth-order multiplication
operator.

\begin{revision}
Assertions \textup{(i)} and \textup{(ii)} are standard consequences of
H\"ormander's theorem \cite[Theorem~1.1]{Hormander} and Bony's maximum
principle \cite[Theorem~3.1]{Bony}. The uniqueness assertion
\textup{(iii)} is not, and it is the only one proved below.

\begin{lemma}\label{lem:density}
Assume \eqref{eq:volume}.
\begin{enumerate}[label=\textup{(\roman*)},leftmargin=*]
\item If \eqref{eq:hormander} holds, then for every smooth divergence-free
drift $X_0$ and every $\epsilon>0$, the lifted diffusion has a unique
stationary probability measure. Its density $f^\epsilon$ with respect to
$\dd w$ is smooth, strictly positive, and satisfies
\begin{equation}\label{eq:stationary}
\widetilde{\mathcal L}^*f^\epsilon
=\widetilde X_0^*f^\epsilon+
\frac\epsilon2\sum_{k=1}^{r}(\widetilde X_k^*)^2f^\epsilon=0,
\qquad
\int_{\SM}f^\epsilon\dd w=1.
\end{equation}
\item Fix a smooth divergence-free drift $X_0$ satisfying
\rev{\eqref{eq:parabolic}} and let $\epsilon>0$. Then the lifted diffusion
has a stationary probability measure. Its density $f^\epsilon$ with
respect to $\dd w$ is smooth, nonnegative, and satisfies
\eqref{eq:stationary}.
\item Fix a smooth divergence-free drift $X_0$ satisfying
\rev{\eqref{eq:parabolic}} and $\epsilon>0$, and suppose that $f^\epsilon$
satisfies \eqref{eq:finite-stationarity}. Then $f^\epsilon\dd w$ is the
unique probability measure $\mu$ satisfying $\widetilde{\mathcal L}^*\mu=0$
in distributions. In particular, it is the unique stationary probability.
\end{enumerate}
\end{lemma}

\rev{\begin{proof}[Proof of \textup{(iii)}]
Let $\mu$ be a probability with $\widetilde{\mathcal L}^*\mu=0$ in
distributions. By \eqref{eq:parabolic} the operator $\widetilde{\mathcal L}^*$
of \eqref{eq:Lstar} is hypoelliptic, so $\mu=h\dd w$ with
$h\in C^\infty(\SM)$ and $h\ge0$. Put $\varphi:=h/f^\epsilon$, a nonnegative
smooth function since $f^\epsilon>0$. Since $\widetilde{\mathcal L}1=0$, both
integrals
\begin{equation}\label{eq:uniqueness-invariance}
\int_{\SM}\widetilde{\mathcal L}\chi\,f^\epsilon\dd w
=\int_{\SM}\chi\,\widetilde{\mathcal L}^*f^\epsilon\dd w=0,
\qquad
\int_{\SM}\widetilde{\mathcal L}\chi\,h\dd w
=\int_{\SM}\chi\,\widetilde{\mathcal L}^*h\dd w=0
\end{equation}
vanish for every smooth $\chi$. Take $\chi=\varphi^2$ in the first identity of
\eqref{eq:uniqueness-invariance} and $\chi=\varphi$ in the second. By the
carr\'e du champ identity \eqref{eq:carre},
\begin{equation}\label{eq:uniqueness-energy}
\int_{\SM}\widetilde{\mathcal L}(\varphi^2)\,f^\epsilon\dd w
=2\int_{\SM}\varphi\,\widetilde{\mathcal L}\varphi\,f^\epsilon\dd w
+\epsilon\sum_{k=1}^{r}\int_{\SM}
|\widetilde X_k\varphi|^2f^\epsilon\dd w,
\end{equation}
while $h=\varphi f^\epsilon$ turns the second identity of
\eqref{eq:uniqueness-invariance} into
$\int_{\SM}\varphi\,\widetilde{\mathcal L}\varphi\,f^\epsilon\dd w=0$.
Inserting this into \eqref{eq:uniqueness-energy} gives
\begin{equation}\label{eq:uniqueness-vanishing}
\epsilon\sum_{k=1}^{r}\int_{\SM}|\widetilde X_k\varphi|^2
f^\epsilon\dd w=0,
\end{equation}
and $f^\epsilon>0$ on $\SM$ together with \eqref{eq:uniqueness-vanishing}
yields $\widetilde X_k\varphi=0$ for $k=1,\ldots,r$.

Now $\widetilde X_k\varphi=0$ implies $\widetilde X_k^*(\varphi a)
=\varphi\widetilde X_k^*a$ for every smooth $a$; applying this twice gives
$(\widetilde X_k^*)^2(\varphi a)=\varphi(\widetilde X_k^*)^2a$, so by
\eqref{eq:Lstar}
\begin{equation}\label{eq:uniqueness-drift}
\widetilde{\mathcal L}^*(f^\epsilon\varphi)
=\varphi\,\widetilde{\mathcal L}^*f^\epsilon
-f^\epsilon\widetilde X_0\varphi
=-f^\epsilon\widetilde X_0\varphi,
\end{equation}
and $\widetilde{\mathcal L}^*(f^\epsilon\varphi)=\widetilde{\mathcal L}^*h=0$
yields $\widetilde X_0\varphi=0$ by \eqref{eq:uniqueness-drift}.

Thus each $\widetilde X_i$, $i=0,\ldots,r$, kills $\varphi$, and so does
every iterated bracket of the fields. By \eqref{eq:parabolic} those brackets
span the tangent space at every point of $\SM$, hence $\dd\varphi=0$; since
$\SM$ is connected, $\varphi$ is constant, and
$\int_{\SM}h\dd w=\int_{\SM}f^\epsilon\dd w=1$ gives $\varphi\equiv1$, that
is, $h=f^\epsilon$.
\end{proof}}

\rev{The strong maximum principle of Bony \cite{Bony} propagates a
nonnegative maximum only along the noise directions, so under
\eqref{eq:parabolic} a stationary density need not be strictly positive. The
next statement assumes full support instead.}

\begin{lemma}\label{lem:strict-positivity}
\rev{Assume \eqref{eq:parabolic}. Let $f^\epsilon\in C^\infty(\SM;\mathbb R)$
be nonnegative with $\int_{\SM}f^\epsilon\dd w=1$ and
$\widetilde{\mathcal L}^*f^\epsilon=0$. If
$\operatorname{supp}(f^\epsilon\dd w)=\SM$, then $f^\epsilon>0$ on $\SM$.}
\end{lemma}

\rev{\begin{proof}
By \eqref{eq:Lstar} we may write $\widetilde{\mathcal L}^*=A+c$, where $c$ is
a bounded smooth function and
\[
A:=\frac\epsilon2\sum_{k=1}^{r}\widetilde X_k^2
-\widetilde X_0+\epsilon\sum_{k=1}^{r}(\diver\widetilde X_k)\widetilde X_k .
\]
The drift of $A$ differs from $-\widetilde X_0$ by a smooth combination of the
noise fields, so by the bracket product rule $A$ still satisfies
\eqref{eq:parabolic}, and its transition kernel has a smooth density. Let
$\varpi$ be the diffusion on $\SM$ with generator $A$, that is, the
Stratonovich solution of
\[
\dd\varpi_t=\Bigl(-\widetilde X_0
+\epsilon\sum_{k=1}^{r}(\diver\widetilde X_k)\widetilde X_k\Bigr)(\varpi_t)\dd t
+\sqrt{\epsilon}\sum_{k=1}^{r}\widetilde X_k(\varpi_t)\circ\dd W_t^k ,
\]
started at $w$. Since $f^\epsilon\dd w$ is stationary and
$\partial_tu=\widetilde{\mathcal L}^*u$, the Feynman--Kac formula gives, for
every $t>0$,
\[
f^\epsilon(w)=\mathbb E_w\left[
f^\epsilon(\varpi_t)\exp\Bigl(\int_0^{t}c(\varpi_s)\dd s\Bigr)\right].
\]
Suppose that $f^\epsilon(w)=0$. The weight is positive and $f^\epsilon\ge0$,
so $f^\epsilon(\varpi_t)=0$ almost surely. The law of $\varpi_t$ has a smooth
density which is positive on some nonempty open set, and by continuity
$f^\epsilon$ vanishes there. This contradicts
$\operatorname{supp}(f^\epsilon\dd w)=\SM$, so $f^\epsilon>0$ on $\SM$.
\end{proof}}

\end{revision}
The next lemma states the classical Furstenberg--Khasminskii integral
formula \cite{Furstenberg,Khasminskii} for the top exponent; we include a
proof for completeness. It involves
\begin{equation}\label{eq:Q}
Q(x,z):=\ip{z}{\nabla X_0(x)z}
+\frac\epsilon2\sum_{k=1}^{r}
\widetilde X_k\bigl(\ip{z}{\nabla X_k(x)z}\bigr).
\end{equation}

\begin{lemma}\label{lem:FK}
Under \eqref{eq:volume}, \rev{\eqref{eq:parabolic}} and
\eqref{eq:finite-stationarity}, for every fixed $x$ the limit in
\eqref{eq:top} exists almost surely and satisfies
\begin{equation}\label{eq:FK}
\lambda_1^\epsilon=\int_{\SM}Q f^\epsilon\dd w.
\end{equation}
\end{lemma}

\begin{proof}
By the Stratonovich variational equation,
\begin{equation}\label{eq:log-strat}
\mathrm d\log|D_x\phi_{t,\omega}z|
=\langle z_t,\nabla X_0(x_t)z_t\rangle\,\mathrm dt
+\sqrt\epsilon\sum_{k=1}^r
\langle z_t,\nabla X_k(x_t)z_t\rangle\circ\mathrm dW_t^k.
\end{equation}
Its It\^o drift is \eqref{eq:Q}, so
\begin{equation}\label{eq:log-ito}
\mathrm d\log|D_x\phi_{t,\omega}z|
=Q(w_t)\,\mathrm dt+\sqrt\epsilon\sum_{k=1}^r
\langle z_t,\nabla X_k(x_t)z_t\rangle\,\mathrm dW_t^k.
\end{equation}
Fix $(x,z)$. Upon dividing \eqref{eq:log-ito} by $t$, the
logarithmic growth separates into a time average and a martingale term,
\[
\frac1t\log|D_x\phi_{t,\omega}z|
=\frac1t\int_0^tQ(w_s)\dd s
+\frac{\sqrt\epsilon}{t}\sum_{k=1}^{r}
\int_0^t\langle z_s,\nabla X_k(x_s)z_s\rangle\dd W_s^k .
\]
We first record that the time averages converge. For a
bounded-integrand martingale $M_t$, it follows from It\^o's isometry and
Doob's maximal inequality that
\[
\E\sup_{s\le t}|M_s|^2\le Ct,\qquad
\PP\!\left(\sup_{s\le2^{j+1}}|M_s|\ge2^j/j\right)
\le Cj^2\,2^{-j},
\]
so, by Borel--Cantelli, $M_t/t\to0$ almost surely, both for smooth test
functions and for the martingale in \eqref{eq:log-ito}. On one
probability-one event for a countable $C^2$-dense family, it follows from
It\^o's formula that
\[
\frac1t\int_0^t\widetilde{\mathcal L}u(w_s)\dd s\longrightarrow0 .
\]
Density extends this to every smooth test, so every weak limit of the
occupation measures solves $\widetilde{\mathcal L}^*\mu=0$
distributionally. By Lemma~\ref{lem:density}\textup{(iii)} all limits equal
$f^\epsilon\dd w$, and by compactness of $\mathcal P(\SM)$,
\[
\lim_{t\to\infty}\frac1t\int_0^t u(w_s)\dd s
=\int_{\SM}u f^\epsilon\dd w
\]
for every continuous $u$. Applying this with $u=Q$ and using that the
martingale term vanishes, we obtain
$(1/t)\log|D_x\phi_{t,\omega}z|\to L:=\int_{\SM}Qf^\epsilon\dd w$
almost surely.
Although $L$ does not depend on $z$, the probability-one event does;
passing to the operator norm needs only finitely many directions. Let
$(e_1,\ldots,e_n)$ be an orthonormal basis of $T_xM$. Since
$D_x\phi_{t,\omega}z=\sum_i\langle z,e_i\rangle D_x\phi_{t,\omega}e_i$
and $|z|=1$, we obtain by Cauchy--Schwarz
\[
\max_{1\le i\le n}|D_x\phi_t e_i|\le\|D_x\phi_t\|
\le\sqrt n\,\max_{1\le i\le n}|D_x\phi_t e_i|,
\]
the first inequality because $|e_i|=1$. Take the intersection of the
$n$ probability-one events for $z=e_1,\ldots,e_n$. On it, each
$(1/t)\log|D_x\phi_{t,\omega}e_i|$ tends to $L$, hence so does their
maximum; taking logarithms in the displayed comparison, dividing by
$t$, and letting $t\to\infty$ yields
\[
L\le\liminf_{t\to\infty}\frac1t\log\|D_x\phi_{t,\omega}\|
\le\limsup_{t\to\infty}\frac1t\log\|D_x\phi_{t,\omega}\|\le L,
\]
so the limit in \eqref{eq:top} exists almost surely and equals
\eqref{eq:FK}.
\end{proof}

The next lemma records the Fisher identity, the volume-preserving
specialization of Bedrossian, Blumenthal and Punshon-Smith
\cite[Proposition~3.2]{BBPS}, with a proof included for
completeness; it refers to the Fisher
information
\begin{equation}\label{eq:FIdef}
\mathcal I(f^\epsilon)
=\frac12\sum_{k=1}^{r}\int_{\SM}
\frac{|\widetilde X_k^*f^\epsilon|^2}{f^\epsilon}\dd w.
\end{equation}

\begin{lemma}\label{lem:FI}
Under \eqref{eq:volume}, \rev{\eqref{eq:parabolic}} and
\eqref{eq:finite-stationarity},
\begin{equation}\label{eq:FIidentity}
\lambda_1^\epsilon
=\frac\epsilon n\,\mathcal I(f^\epsilon)
=\frac{2\epsilon}{n}
\sum_{k=1}^{r}\int_{\SM}
\left|\left(\widetilde X_k+\tfrac12\diver\widetilde X_k\right)
\sqrt{f^\epsilon}\right|^2\dd w.
\end{equation}
\end{lemma}

\begin{proof}
Since $f^\epsilon$ is smooth and strictly positive, the stationary
equation \eqref{eq:stationary} may be tested against $\log f^\epsilon$:
\[
0=\int_{\SM}(\log f^\epsilon)\widetilde X_0^*f^\epsilon\dd w
+\frac\epsilon2\sum_{k=1}^{r}
\int_{\SM}(\log f^\epsilon)(\widetilde X_k^*)^2f^\epsilon\dd w.
\]
By \eqref{eq:adjoint} and integration by parts,
\begin{align}
\int_{\SM}(\log f^\epsilon)\widetilde X_0^*f^\epsilon\dd w
&=\int_{\SM}\widetilde X_0f^\epsilon\dd w
=-\int_{\SM}f^\epsilon\diver\widetilde X_0\dd w,\notag\\
\int_{\SM}(\log f^\epsilon)(\widetilde X_k^*)^2f^\epsilon\dd w
&=\int_{\SM}\frac{\widetilde X_kf^\epsilon}{f^\epsilon}
\widetilde X_k^*f^\epsilon\dd w\notag\\
&=-\int_{\SM}\frac{|\widetilde X_kf^\epsilon|^2}{f^\epsilon}\dd w
-\int_{\SM}(\diver\widetilde X_k)\widetilde X_kf^\epsilon\dd w,\notag\\
\int_{\SM}(\diver\widetilde X_k)\widetilde X_kf^\epsilon\dd w
&=-\int_{\SM}f^\epsilon\widetilde X_k(\diver\widetilde X_k)\dd w
-\int_{\SM}f^\epsilon(\diver\widetilde X_k)^2\dd w,
\label{eq:entropy-cross}
\intertext{and consequently}
0={}&-\int_{\SM}f^\epsilon\diver\widetilde X_0\dd w
-\frac\epsilon2\sum_{k=1}^{r}
\int_{\SM}\frac{|\widetilde X_kf^\epsilon|^2}{f^\epsilon}\dd w\notag\\
&+\frac\epsilon2\sum_{k=1}^{r}\int_{\SM}f^\epsilon
\left[\widetilde X_k(\diver\widetilde X_k)
+(\diver\widetilde X_k)^2\right]\dd w.
\label{eq:entropy-full}
\end{align}
Expanding the square in \eqref{eq:FIdef} and using
\eqref{eq:entropy-cross}, one obtains
\[
\mathcal I(f^\epsilon)
=\frac12\sum_{k=1}^{r}
\int_{\SM}\frac{|\widetilde X_kf^\epsilon|^2}{f^\epsilon}\dd w
-\sum_{k=1}^{r}\int_{\SM}f^\epsilon
\widetilde X_k(\diver\widetilde X_k)\dd w
-\frac12\sum_{k=1}^{r}
\int_{\SM}f^\epsilon(\diver\widetilde X_k)^2\dd w.
\]
Eliminating the squared-gradient term with \eqref{eq:entropy-full} gives
\[
\epsilon\mathcal I(f^\epsilon)
=-\int_{\SM}f^\epsilon
\left[\diver\widetilde X_0+
\frac\epsilon2\sum_{k=1}^{r}
\widetilde X_k(\diver\widetilde X_k)\right]\dd w.
\]
Since $\diver\widetilde X_k=2\diver X_k
-n\ip{z}{\nabla X_k(x)z}=-n\ip{z}{\nabla X_k(x)z}$
in a normal orthonormal frame with $e_n=z$
(see Bedrossian, Blumenthal and Punshon-Smith
\cite[Lemmas~C.2--C.3]{BBPS}), the bracketed expression equals
$-nQ$;
hence, by \eqref{eq:FK}, $\epsilon\mathcal I(f^\epsilon)=n\lambda_1^\epsilon$.
Finally, by \eqref{eq:prelim-half-density},
\[
\widetilde X_k^*f^\epsilon
=-2\sqrt{f^\epsilon}
\left(\widetilde X_k+\tfrac12\diver\widetilde X_k\right)\sqrt{f^\epsilon}.
\]
Substitution in \eqref{eq:FIdef} proves the second equality in
\eqref{eq:FIidentity}.
\end{proof}

By Lemma~\ref{lem:FK} and Lemma~\ref{lem:FI}, the top
exponent has the equivalent expressions
\begin{equation*}
\lambda_1^\epsilon
=\int_{\SM}Qf^\epsilon\dd w
=\frac\epsilon n\,\mathcal I(f^\epsilon)
=\frac{2\epsilon}{n}\sum_{k=1}^{r}
\|D_k\sqrt{f^\epsilon}\|_2^2,
\end{equation*}
with $D_k=\widetilde X_k+\tfrac12\diver\widetilde X_k$ as in
Section~\ref{sec:stationary}.

\needspace{8\baselineskip}
\subsection{A drift-independent lower bound}\label{sec:geometry}

We begin with the separation criterion that turns the nonexistence of a common
invariant probability into a single inequality.

\begin{lemma}\label{lem:prelim-separation}
Let $\widetilde X_0,\ldots,\widetilde X_r$ be smooth vector fields on $\SM$
with flows $\widetilde\phi_t^0,\ldots,\widetilde\phi_t^r$. There is no
common invariant Borel probability $\mu$, that is, there is no probability
$\mu$ on $\SM$ satisfying $(\widetilde\phi_t^i)_*\mu=\mu$ for all
$i=0,\ldots,r$ and all $t\in\mathbb R$, if and only if there are
$\varphi_0,\ldots,\varphi_r\in C^\infty(\SM;\mathbb R)$ and $c_0>0$ such
that
\[
\sum_{i=0}^r\widetilde X_i\varphi_i\ge c_0\quad\text{on }\SM.
\]
\end{lemma}

\begin{proof}
Suppose first that $\sum_i\widetilde X_i\varphi_i\ge c_0$ and that $\mu$ is a
common invariant probability. Since $\mu$ is invariant under the flow of
$\widetilde X_i$,
\[
\int_{\SM}\widetilde X_i\varphi_i\dd\mu
=\frac{\dd}{\dd t}\Big|_{t=0}\int_{\SM}\varphi_i\circ\widetilde\phi_t^i\dd\mu
=0 ,
\]
and summing over $i$ gives $0\ge c_0$, a contradiction. Hence such a function
rules out a common invariant probability.

Conversely, suppose that no common invariant probability exists. Write
$V:=\{\sum_{i=0}^r\widetilde X_i\varphi_i:\varphi_i\in C^\infty(\SM)\}$ for the
linear space of candidate functions and $C_+$ for the open convex cone of those
functions that are strictly positive on $\SM$. If $V\cap C_+=\emptyset$, the
Eidelheit separation theorem applied to the convex set $V$ and the open cone
$C_+$ gives a nonzero finite signed measure $\nu$ and a constant $\alpha$ with
\[
\nu(g)\ge\alpha\ge\nu(f)\qquad\bigl(g\in C_+,\ f\in V\bigr).
\]
Since $V$ is a linear space, $\nu$ vanishes on $V$; since $C_+$ is a cone and is
open, $\nu\ge0$. Normalizing $\nu(1)>0$ gives a probability $\mu$, and
$\int_{\SM}\widetilde X_i\varphi_i\dd\mu=0$ for all $i$ and all $\varphi_i$,
that is, $(\widetilde\phi_t^i)_*\mu=\mu$ for every $t$ and every $i$, contrary
to the assumption. Therefore $V\cap C_+\ne\emptyset$: there are
$\varphi_0,\ldots,\varphi_r$ with $\sum_i\widetilde X_i\varphi_i>0$ everywhere,
and compactness of $\SM$ upgrades this to the uniform bound $c_0>0$.
\end{proof}

The half-density energy in the Fisher identity and its form domain are
\begin{equation}\label{eq:prelim-energy}
\mathcal E(u):=\sum_{k=1}^r\|D_ku\|_2^2,\qquad
\mathcal V:=\overline{C^\infty(\SM;\mathbb R)},
\qquad
\|u\|_{\mathcal V}^2:=\|u\|_2^2+\mathcal E(u),
\end{equation}
where the closure is in the norm $\|\cdot\|_{\mathcal V}$.
Each $D_k$ is closable by \eqref{eq:adjoint}, so $\mathcal V$ is a Hilbert
space continuously embedded in $L^2(\SM,\dd w)$.

\begin{lemma}\label{lem:compact}
Assume \eqref{eq:hormander}. There are $\delta>0$ and $C<\infty$ such that
\[
\|u\|_{H^\delta}^2\le C\bigl(\|u\|_2^2+\mathcal E(u)\bigr),
\qquad u\in\mathcal V.
\]
Consequently, $\mathcal V\Subset L^2(\SM,\dd w)$, and every bounded
sequence in $\mathcal V$ has a subsequence converging weakly in
$\mathcal V$ and strongly in $L^2$ to the same limit in $\mathcal V$.
\end{lemma}

\begin{proof}
For smooth $u$, the strong bracket condition gives H\"ormander's
subelliptic estimate \cite[Sections~4--5]{Hormander} with right-hand side
$C(\|u\|_2^2+\sum_k\|\widetilde X_ku\|_2^2)$. Since
$\widetilde X_ku=D_ku-\tfrac12(\diver\widetilde X_k)u$ and the divergence
coefficients are bounded, this is controlled by $C'\|u\|_{\mathcal V}^2$.
The estimate extends to $\mathcal V$ by completion, and Rellich gives the
compact embedding. A bounded sequence has a subsequence converging
weakly in $\mathcal V$ and a further subsequence converging strongly in
$L^2$. The continuous embedding identifies the two limits.
\end{proof}

We now relate the geometry of the noise fields to a lower bound that is
uniform in the drift. With $\mathcal E$ as in \eqref{eq:prelim-energy},
set
\begin{equation}\label{eq:rayleigh}
\rho:=\inf_{\substack{u\in C^\infty(\SM;\mathbb R)\\\|u\|_2=1}}\mathcal E(u).
\end{equation}
Thus $\rho$ is the minimal Fisher-information energy of the lifted noise
fields: by \eqref{eq:FIdef} and \eqref{eq:prelim-half-density},
$\mathcal I(u^2)=2\mathcal E(u)$ for $\|u\|_2=1$, so
$\rho=\frac12\inf\mathcal I(u^2)$; equivalently, $\rho$ is the bottom of
the spectrum of $-\sum_{k=1}^rD_k^2$ on $L^2(\SM,\dd w)$.

\begin{theorem}\label{thm:main}
Fix smooth noise fields $X_1,\ldots,X_r$ satisfying
$\diver X_k=0$ for $k=1,\ldots,r$, and assume \eqref{eq:hormander}.
For every smooth divergence-free drift $X_0$ and every
$\epsilon>0$, whether or not the assertions below hold, one has
\begin{equation}\label{eq:mainbound}
\lambda_1^\epsilon\ge\frac{2\epsilon}{n}\rho
=\frac{2\epsilon}{n}
\inf_{\substack{u\in C^\infty(\SM;\mathbb R)\\\int_{\SM}u^2\dd w=1}}
\sum_{k=1}^{r}\int_{\SM}
\left|\left(\widetilde X_k+\tfrac12\diver\widetilde X_k\right)u\right|^2\dd w.
\end{equation}
The following assertions are equivalent.
\begin{enumerate}
\item There is no smooth Riemannian metric on $M$ for which all
$X_1,\ldots,X_r$ are Killing vector fields.
\item The lifted flows $\widetilde\phi_t^k$ of \eqref{eq:lifted-flow},
$k=1,\ldots,r$, have no common invariant Borel probability measure.
\item The constant $\rho$ in \eqref{eq:rayleigh} is strictly positive.
\item For every smooth divergence-free drift $X_0$ and every
$\epsilon>0$, the top Lyapunov exponent of \eqref{eq:sde} is strictly positive.
\item \rev{The noise-flow closure $G$ in \eqref{eq:noise-group} is not
compact in $\operatorname{Diff}^{\infty}(M)$.}
\end{enumerate}
\end{theorem}

\begin{proof}[Proof of Theorem~\ref{thm:main}]
Notice that
\[
0\le\rho\le\mathcal E(1)
=\frac14\sum_{k=1}^{r}\int_{\SM}
(\diver\widetilde X_k)^2\dd w<\infty .
\]
In particular, $\rho$ is a finite nonnegative constant depending only on
the noise fields, not on the drift $X_0$ or on $\epsilon$.

\emph{Step 1.} Assume $\rho=0$ and choose $\|u_j\|_2=1$ with
$\mathcal E(u_j)\to0$. Then
$\|u_j\|_{\mathcal V}^2=\|u_j\|_2^2+\mathcal E(u_j)=1+\mathcal E(u_j)$
is bounded, so by Lemma~\ref{lem:compact} there is a subsequence converging
weakly in $\mathcal V$ and strongly in $L^2$; denote its limit by $u$.
Then $\|u\|_2=1$. Since $\mathcal E$ is a sum of squared norms of the
bounded linear maps $D_k$, it is convex and continuous on $\mathcal V$,
hence weakly lower semicontinuous; therefore
\[
\mathcal E(u)\le\liminf_{j\to\infty}\mathcal E(u_j)=0 .
\]
Hence $D_ku=0$ in $L^2$ for every $k$, and therefore
$\sum_kD_k^2u=0$. Since
$D_k=\widetilde X_k+\tfrac12\diver\widetilde X_k$, and $\widetilde X_k$
also differentiates the coefficient $\diver\widetilde X_k$, expanding
$D_k^2$ gives
\[
D_k^2u=\widetilde X_k^2u+(\diver\widetilde X_k)\widetilde X_ku
+\tfrac12(\widetilde X_k\diver\widetilde X_k)u
+\tfrac14(\diver\widetilde X_k)^2u .
\]
Summing over $k$ therefore gives
\begin{equation}\label{eq:step1-expansion}
\sum_{k=1}^{r}D_k^2
=\sum_{k=1}^{r}\widetilde X_k^2
+\sum_{k=1}^{r}(\diver\widetilde X_k)\widetilde X_k
+\sum_{k=1}^{r}\left[
\tfrac12\widetilde X_k\diver\widetilde X_k
+\tfrac14(\diver\widetilde X_k)^2\right].
\end{equation}
The second-order part in \eqref{eq:step1-expansion} is
$\sum_k\widetilde X_k^2$; the first-order and zeroth-order terms have
smooth coefficients. By the strong H\"ormander condition
\eqref{eq:hormander}, this operator is hypoelliptic by H\"ormander's
theorem \cite[Theorem~1.1]{Hormander}, so
$u\in C^\infty$ follows from the distributional relation
$\sum_kD_k^2u=0$. Then
$\widetilde X_k^*(u^2)=-2uD_ku=0$ by
\eqref{eq:prelim-half-density}. Applying $\widetilde X_k^*$ once more
gives $(\widetilde X_k^*)^2(u^2)=0$. With $X_0=0$ and $\epsilon=1$, the
generator is $\frac12\sum_k\widetilde X_k^2$, so its adjoint is
$\frac12\sum_k(\widetilde X_k^*)^2$, and hence
\begin{equation*}
\widetilde{\mathcal L}^*(u^2)
=\frac12\sum_{k=1}^{r}(\widetilde X_k^*)^2(u^2)=0.
\end{equation*}
Thus $u^2\dd w$ is a stationary density for $X_0=0$ and $\epsilon=1$.
Moreover $u^2\ge0$ and
$\int_{\SM}u^2\dd w=1$. Applying Lemma~\ref{lem:density}\textup{(i)}
with $X_0=0$ and $\epsilon=1$, we therefore identify $u^2\dd w$
with the unique stationary density $f^1\dd w$, which is strictly
positive; thus $u^2>0$. Since $u$ is continuous and nowhere zero on the
connected manifold $\SM$, it has a constant sign; replacing $u$ by $-u$
if necessary, we may assume $u>0$. Thus
\[
u>0,\qquad \int_{\SM}u^2\dd w=1,\qquad
D_ku=0\quad(k=1,\ldots,r).
\]

\emph{Step 2.} By \eqref{eq:lifted-flow}, $\widetilde\phi_t^k$ is the flow of
$\widetilde X_k$ on $\SM$. For a probability $\mu$ and every
$a\in C^\infty(\SM)$, the pushforward is defined by
\[
\langle(\widetilde\phi_t^k)_*\mu,a\rangle
=\int_{\SM}a\circ\widetilde\phi_t^k\,\dd\mu .
\]
Differentiating at $t=0$ gives
\[
\frac{\mathrm d}{\mathrm dt}\Big|_{t=0}
\langle(\widetilde\phi_t^k)_*\mu,a\rangle
=\int_{\SM}\widetilde X_ka\,\dd\mu
=\langle\widetilde X_k^*\mu,a\rangle .
\]
Since $a$ is arbitrary,
\begin{equation}\label{eq:pushforward-derivative}
\frac{\mathrm d}{\mathrm dt}\Big|_{t=0}(\widetilde\phi_t^k)_*\mu
=\widetilde X_k^*\mu.
\end{equation}
Since $\widetilde\phi_t^k$ is a one-parameter flow of diffeomorphisms,
$(\widetilde\phi_t^k)_*$ commutes with $\widetilde X_k^*$. Hence
$\widetilde X_k^*\mu=0$ implies
$\frac{\mathrm d}{\mathrm dt}(\widetilde\phi_t^k)_*\mu=0$ for every $t$,
so $(\widetilde\phi_t^k)_*\mu$ is constant in $t$ and equals $\mu$;
the converse follows from \eqref{eq:pushforward-derivative} at $t=0$.
By Step 1,
\[
\begin{aligned}
\rho=0
&\Longrightarrow \exists\,u>0:\ \|u\|_2=1,\quad D_ku=0
\Longrightarrow \widetilde X_k^*(u^2)=0\\
&\Longrightarrow(\widetilde\phi_t^k)_*(u^2\dd w)=u^2\dd w
\qquad(k=1,\ldots,r,\ t\in\mathbb R).
\end{aligned}
\]
Conversely, in distributions,
\[
\begin{aligned}
(\widetilde\phi_t^k)_*\mu=\mu\quad(\forall k,t)
&\Longrightarrow \widetilde X_k^*\mu=0
\Longrightarrow\sum_k(\widetilde X_k^*)^2\mu=0\\
&\xRightarrow[\ X_0=0,\ \epsilon=1\ ]{\text{Lemma~\ref{lem:density}\textup{(i)}}}
\mu=u^2\dd w,\quad u\in C^\infty,\quad u>0,
\end{aligned}
\]
Since $\widetilde X_k^*\mu=0$ and $\mu=u^2\dd w$,
\[
\widetilde X_k^*(u^2\dd w)=\bigl(\widetilde X_k^*(u^2)\bigr)\dd w=0
\quad\Longrightarrow\quad \widetilde X_k^*(u^2)=0
\]
in distributions. Since
$D_k=\widetilde X_k+\frac12\diver\widetilde X_k$,
\[
D_ku
=\frac{1}{2u}\left(\widetilde X_k(u^2)
+(\diver\widetilde X_k)u^2\right).
\]
By \eqref{eq:adjoint},
$\widetilde X_k^*(u^2)=-\widetilde X_k(u^2)-(\diver\widetilde X_k)u^2$, hence
\[
D_ku=-\frac{\widetilde X_k^*(u^2)}{2u}=0.
\]
Thus $\mathcal E(u)=0$. Since $\|u\|_2=1$ and $\rho$ is
the infimum over normalized functions,
$\rho\le\mathcal E(u)=0$; as $\rho\ge0$, we get $\rho=0$.
Therefore $\rho=0$ if and only if the
deterministic lifts admit a common invariant Borel probability.

\emph{Step 3.} Take $u>0$ with $D_ku=0$ from Step 2 and set
$R:=u^{2/n}$.
Since $D_k=\widetilde X_k+\frac12\diver\widetilde X_k$ and $u>0$,
\[
0=D_ku=\widetilde X_ku+\tfrac12(\diver\widetilde X_k)u
\quad\Longrightarrow\quad
\widetilde X_k\log u=-\tfrac12\diver\widetilde X_k .
\]
Since $\diver\widetilde X_k=-n\langle z,\nabla X_k(x)z\rangle$, this reads
\begin{equation}\label{eq:step3-logR}
\widetilde X_k\log u
=\frac n2\langle z,\nabla X_k(x)z\rangle,
\qquad
\widetilde X_k\log R
=\langle z,\nabla X_k(x)z\rangle.
\end{equation}
For the $X_k$ flow $\phi_t$, write $A_t:=D_x\phi_t$ and
$z_t:=A_tz/|A_tz|$. By \eqref{eq:lifted-flow},
$\widetilde\phi_t^k(x,z)=(x_t,z_t)$ is the flow of $\widetilde X_k$,
so $\log R$ differentiates along $(x_t,z_t)$ as
\begin{equation}\label{eq:step3-dlogR}
\frac{\mathrm d}{\mathrm dt}\log R(\phi_t(x),z_t)
=\bigl(\widetilde X_k\log R\bigr)(x_t,z_t)
=\langle z_t,\nabla X_k(x_t)z_t\rangle,
\end{equation}
the last equality being \eqref{eq:step3-logR} evaluated at $(x_t,z_t)$.
Linearizing the flow equation gives
$\frac{\mathrm d}{\mathrm dt}A_t=\nabla X_k(x_t)A_t$, whence
$\frac{\mathrm d}{\mathrm dt}|A_tz|^2
=2\langle A_tz,\nabla X_k(x_t)A_tz\rangle$ and therefore
\begin{equation}\label{eq:step3-dlogA}
\frac{\mathrm d}{\mathrm dt}\log|A_tz|
=\langle z_t,\nabla X_k(x_t)z_t\rangle.
\end{equation}
Comparing \eqref{eq:step3-dlogR} and \eqref{eq:step3-dlogA},
\begin{equation}\label{eq:step3-invariant}
\frac{\mathrm d}{\mathrm dt}
\bigl[\log|A_tz|-\log R(\phi_t(x),z_t)\bigr]=0.
\end{equation}
Since $A_0=I$ and $z_0=z$, \eqref{eq:step3-invariant} integrates to
\begin{equation}\label{eq:step3-ratio}
\frac{|A_tz|}{R(\phi_t(x),z_t)}=\frac1{R(x,z)}.
\end{equation}
Define $B_x:=\{rz:z\in\mathbb S_xM,\ 0\le r<R(x,z)\}$. By
\eqref{eq:step3-ratio},
$A_tB_x=B_{\phi_t(x)}$, and by compactness
$0<\min_{\SM}R\le R\le\max_{\SM}R<\infty$. To pass from the equivariant
bodies $B_x$ to a metric, take their normalized second moment,
\begin{equation}\label{eq:step3-moment}
S_x:=\frac1{|B_x|}\int_{B_x}v\otimes v\,\mathrm dv.
\end{equation}
It is positive definite:
$\langle\xi,S_x\xi\rangle=\frac1{|B_x|}\int_{B_x}\langle\xi,v\rangle^2
\,\mathrm dv>0$ for $\xi\ne0$. In polar coordinates $v=rz$,
$\mathrm dv=r^{n-1}\mathrm dr\,\mathrm dz$,
\begin{equation*}
|B_x|=\frac1n\int_{\mathbb S_xM}R(x,z)^n\,\mathrm dz,
\qquad
\int_{B_x}v\otimes v\,\mathrm dv
=\frac1{n+2}\int_{\mathbb S_xM}R(x,z)^{n+2}\,z\otimes z\,\mathrm dz,
\end{equation*}
so $S\in C^\infty$, since $R=u^{2/n}$ is smooth and bounded away from
$0$ and $\infty$ on the compact fiber $\mathbb S_xM$.
Since $A_tB_x=B_{\phi_t(x)}$ and hence
$|B_{\phi_t(x)}|=|\det A_t|\,|B_x|$, the change of variables $w=A_tv$
in \eqref{eq:step3-moment} yields
\begin{equation}\label{eq:step3-covariance}
S_{\phi_t(x)}=A_tS_xA_t^{\mathsf T}.
\end{equation}
Now put
\begin{equation*}
g_x(\xi,\eta):=\langle\xi,S_x^{-1}\eta\rangle,\qquad
\xi,\eta\in T_xM ;
\end{equation*}
by the positivity and smoothness of $S$ observed above, $g$ is a smooth
Riemannian metric on $M$. Here $\langle\cdot,\cdot\rangle$ denotes the reference
metric $g_0$, and the same letter $g_x$ also denotes the self-adjoint
operator $S_x^{-1}$ representing this metric, so that
$g_x(\xi,\eta)=\langle\xi,g_x\eta\rangle$ throughout.
Inverting \eqref{eq:step3-covariance} gives
\begin{equation}\label{eq:step3-gequiv}
A_t^{\mathsf T}g_{\phi_t(x)}A_t=g_x.
\end{equation}
By the definition of the pullback of a $2$-tensor, for
$\xi,\eta\in T_xM$,
\[
(\phi_t^*g)_x(\xi,\eta)
=g_{\phi_t(x)}(A_t\xi,A_t\eta)
=\langle A_t\xi,g_{\phi_t(x)}A_t\eta\rangle
=\langle\xi,A_t^{\mathsf T}g_{\phi_t(x)}A_t\eta\rangle,
\]
so the matrix of $\phi_t^*g$ at $x$ is $A_t^{\mathsf T}g_{\phi_t(x)}A_t$;
hence \eqref{eq:step3-gequiv} says precisely that $\phi_t^*g=g$ for every
$t\in\mathbb R$. Differentiating at $t=0$ gives the Killing equation
\begin{equation*}
\mathcal L_{X_k}g
=\left.\frac{\mathrm d}{\mathrm dt}\right|_{t=0}\phi_t^*g=0
\qquad(k=1,\ldots,r),
\end{equation*}
so $X_1,\ldots,X_r$ are Killing fields for the single metric $g$.

Conversely, let $g$ be any common invariant metric and let
$U^gM:=\{(x,w):w\in T_xM,\ |w|_g=1\}$ be its unit tangent bundle. The
fiberwise radial identification
\[
T_g:U^gM\longrightarrow\SM,\qquad
T_g(x,w):=\Bigl(x,\ \frac{w}{|w|}\Bigr)
\]
(with $|\cdot|$ the reference norm) is a diffeomorphism. Let $\mu_g$ be
normalized base-volume times sphere-volume on $U^gM$, and let
$\widehat\phi_t^k(x,w):=(\phi_t^k(x),D_x\phi_t^kw)$ be the $g$-unit tangent
flow; it is well defined on $U^gM$ because $\phi_t^k$ is a $g$-isometry.
Then
\[
(\widehat\phi_t^k)_*\mu_g=\mu_g,\qquad
T_g\circ\widehat\phi_t^k=\widetilde\phi_t^k\circ T_g
\ \Longrightarrow\
(\widetilde\phi_t^k)_*(T_g)_*\mu_g=(T_g)_*\mu_g .
\]
Thus $\nu:=(T_g)_*\mu_g$ is a Borel probability on $\SM$, invariant
under every $\widetilde\phi_t^k$ ($k=1,\ldots,r$, $t\in\mathbb R$).
Since \textup{(ii)} asserts that no such probability exists, this gives
$\neg\textup{(i)}\Rightarrow\neg\textup{(ii)}$; together with the
implication \textup{(i)}$\Rightarrow$\textup{(ii)} proved above,
\textup{(ii)} holds if and only if \textup{(i)} holds.

\begin{revision}
\emph{Step 4.} If $g$ is a common invariant metric, then every
$\phi_t^k$ is an isometry of $(M,g)$; since
$\operatorname{Isom}(M,g)=\{\phi:\phi^*g=g\}$ is closed in
$\operatorname{Diff}^{\infty}(M)$, passing to the closure gives
\[
G\subset\operatorname{Isom}(M,g),
\]
which is compact in the smooth topology by the Myers--Steenrod
theorem \cite{MyersSteenrod}; hence
$G$ is compact.

Conversely, let $G$ be compact and let $\dd\psi$ be its normalized Haar
measure. Then
\[
\bar g:=\int_G\psi^*g_0\ \dd\psi
\]
is again a Riemannian metric: averaging preserves positive definiteness, and
$\psi\mapsto\psi^*g_0$ is continuous into $C^\infty$ and hence bounded in
every $C^k$ norm on the compact group. It is also invariant: for
$\psi_0\in G$, using $\psi_0^*\psi^*=(\psi\circ\psi_0)^*$, the change of
variables $\psi\mapsto\psi\psi_0^{-1}$, and the invariance of Haar measure,
\[
\psi_0^*\bar g
=\int_G(\psi\circ\psi_0)^*g_0\ \dd\psi
=\int_G\psi^*g_0\ \dd\psi
=\bar g .
\]
In particular every $\phi_t^k\in G$ is an isometry of $\bar g$, so
$\mathcal L_{X_k}\bar g=0$ for $k=1,\ldots,r$. Therefore
\[
G\text{ compact}
\quad\Longleftrightarrow\quad
\exists\,g>0:\ \mathcal L_{X_k}g=0\ (1\le k\le r),
\qquad\textup{(v)}\Longleftrightarrow\textup{(i)}.
\]
\end{revision}

\emph{Step 5.} Steps 2--4 give
\[
\textup{(v)}
\ \Longleftrightarrow\ \textup{(i)}
\ \Longleftrightarrow\ \textup{(ii)}
\ \Longleftrightarrow\ \textup{(iii)}.
\]
By Lemma~\ref{lem:density}\textup{(i)} and Lemma~\ref{lem:FI},
\[
\|\sqrt{f^\epsilon}\|_2=1,\qquad
\lambda_1^\epsilon
=\frac{2\epsilon}{n}\mathcal E(\sqrt{f^\epsilon})
\ge\frac{2\epsilon}{n}\rho ,
\]
since $\sqrt{f^\epsilon}$ is admissible in \eqref{eq:rayleigh}. This
proves \eqref{eq:mainbound}, and since $\rho>0$ is assertion
\textup{(iii)}, it also gives \textup{(iii)}$\Rightarrow$\textup{(iv)}.

For the converse, Step 2 gives
\[
\neg\textup{(ii)}
\ \Longrightarrow\
\exists\,u>0:\ \|u\|_2=1,\quad D_ku=0.
\]
For $X_0=0$ and every $\epsilon>0$, the function $u^2$ is a stationary
density: by \eqref{eq:prelim-half-density}, $D_ku=0$ gives
$\widetilde X_k^*(u^2)=-2uD_ku=0$ for every $k$, and applying
$\widetilde X_k^*$ once more gives $(\widetilde X_k^*)^2(u^2)=0$; hence
\[
\widetilde{\mathcal L}^*(u^2)
=\frac\epsilon2\sum_k(\widetilde X_k^*)^2(u^2)=0 .
\]
Since $\int_{\SM}u^2\dd w=\|u\|_2^2=1$, the uniqueness part of
Lemma~\ref{lem:density}\textup{(i)} gives $f^\epsilon=u^2$, and therefore
\[
\lambda_1^\epsilon=\frac{2\epsilon}{n}\mathcal E(u)=0 .
\]
Thus $\neg\textup{(ii)}\Rightarrow\neg\textup{(iv)}$, which completes the
proof.
\end{proof}

\begin{remark}\label{rem:main-comments}
Four comments on Theorem~\ref{thm:main} are in order.
\begin{enumerate}[label=\textup{(\arabic*)},leftmargin=*]
\item
The common metric in assertion~\textup{(i)} need not be the reference
metric, and assertion~\textup{(ii)} concerns all Borel probabilities,
without any assumption of absolute continuity. The infimum in
\eqref{eq:rayleigh} is taken over normalized smooth real functions and is
attained by Lemma~\ref{lem:upgrade-ground}.
\item
\rev{Assertion~\textup{(ii)} is a nonexistence statement, but by
Lemma~\ref{lem:prelim-separation} applied to
$\widetilde X_1,\ldots,\widetilde X_r$ it is equivalent to the existence
of smooth real functions $\varphi_1,\ldots,\varphi_r$ and $c_0>0$ with
\begin{equation*}
\sum_{k=1}^{r}\widetilde X_k\varphi_k\ge c_0
\qquad\text{on }\SM.
\end{equation*}
Thus the criterion can be verified by producing one explicit combination
and checking a single inequality, without examining any invariant measure.}
\item
\rev{All coefficient fields are assumed $C^\infty$ in this paper.
The estimates below use finite-order bounds, but no optimal
finite-regularity threshold for the full theorem is asserted.}
\item
\rev{Under the assumptions of the theorem, assertion~\textup{(i)} admits a
linear-algebraic test at zeros of the noise: if some $X_k$ vanishes at
$x_0$ and $\nabla X_k(x_0)$ has an eigenvalue with nonzero real part, then
\[
G\text{ is noncompact},\qquad
\rho>0,\qquad
\lambda_1^\epsilon\ge\frac{2\epsilon}{n}\rho>0
\]
with the same quantifiers as in \eqref{eq:mainbound}, that is, for every
smooth divergence-free drift $X_0$ and every $\epsilon>0$.}
\end{enumerate}
\end{remark}

\subsection{A single-function positivity criterion}\label{sec:positive-tests}

The bounds above are infima over all normalized functions. \keypt{A supremum
over positive test functions is easier to use, because a single function
then certifies positivity}; prescribing the base marginal restricts the
class further. We first record two lemmas, then state the main result
of the subsection and prove it. For $u\in C^\infty(\SM)$ with $u>0$,
write
\[
V_u:=-\frac1u\sum_{k=1}^{r}D_k^2u.
\]

The first lemma is the ground-state transformation that removes the
positive weight $u$.

\begin{lemma}\label{lem:upgrade-transform}
For every strictly positive $u\in C^\infty(\SM;\mathbb R)$ and every
$v\in C^\infty(\SM;\mathbb R)$,
\begin{equation}\label{eq:upgrade-transform}
\mathcal E(v)=\int_{\SM}V_uv^2\dd w
+\sum_{k=1}^{r}\int_{\SM}u^2
\left|\widetilde X_k\left(\frac vu\right)\right|^2\dd w.
\end{equation}
\end{lemma}

\begin{proof}
Put $h:=v/u$, so that $v=uh$. Since
$D_k=\widetilde X_k+\tfrac12\diver\widetilde X_k$ is a first-order
operator, the Leibniz rule applies:
\begin{equation}\label{eq:barta-product}
\begin{aligned}
D_k(uh)
&=\widetilde X_k(uh)+\tfrac12(\diver\widetilde X_k)uh\\
&=u\widetilde X_kh+h\Bigl(\widetilde X_ku+\tfrac12(\diver\widetilde X_k)u\Bigr)
=u\widetilde X_kh+hD_ku.
\end{aligned}
\end{equation}
Squaring \eqref{eq:barta-product} and integrating,
\begin{equation}\label{eq:barta-expansion}
\|D_k(uh)\|_2^2
=\int u^2|\widetilde X_kh|^2\dd w
+2\int uh\,\widetilde X_kh\,D_ku\dd w
+\int h^2(D_ku)^2\dd w,
\end{equation}
and $2h\widetilde X_kh=\widetilde X_k(h^2)$, so the middle term of
\eqref{eq:barta-expansion} is, by integration by parts with
\eqref{eq:adjoint},
\begin{equation}\label{eq:barta-ibp}
\begin{aligned}
2\int uh\,\widetilde X_kh\,D_ku\dd w
&=\int uD_ku\,\widetilde X_k(h^2)\dd w\\
&=\int h^2\widetilde X_k^*(uD_ku)\dd w\\
&=-\int h^2\bigl[\widetilde X_k(uD_ku)+(\diver\widetilde X_k)uD_ku\bigr]\dd w.
\end{aligned}
\end{equation}
The bracket in \eqref{eq:barta-ibp} is computed by writing
$\widetilde X_k(uD_ku)=\widetilde X_k(u)D_ku+u\widetilde X_k(D_ku)$
and inserting $\widetilde X_ku=D_ku-\tfrac12(\diver\widetilde X_k)u$:
\begin{equation}\label{eq:barta-algebra}
\begin{aligned}
\widetilde X_k(uD_ku)+(\diver\widetilde X_k)uD_ku
&=\widetilde X_k(u)D_ku+u\widetilde X_k(D_ku)+(\diver\widetilde X_k)uD_ku\\
&=(D_ku)^2+uD_k^2u.
\end{aligned}
\end{equation}
Substituting \eqref{eq:barta-algebra} into \eqref{eq:barta-ibp} gives
\begin{equation*}
2\int uh\,\widetilde X_kh\,D_ku\dd w
=-\int h^2(D_ku)^2\dd w-\int uh^2D_k^2u\dd w,
\end{equation*}
so by \eqref{eq:barta-expansion} the first of the two new terms cancels
the last term of \eqref{eq:barta-expansion} exactly:
\begin{equation}\label{eq:barta-energy}
\begin{aligned}
\|D_k(uh)\|_2^2
&=\int u^2|\widetilde X_kh|^2\dd w
-\int h^2(D_ku)^2\dd w
-\int uh^2D_k^2u\dd w
+\int h^2(D_ku)^2\dd w\\
&=\int u^2|\widetilde X_kh|^2\dd w
-\int uh^2D_k^2u\dd w.
\end{aligned}
\end{equation}
Summing \eqref{eq:barta-energy} over $k$ and substituting $h=v/u$, so
that $uh^2=v^2/u$, we obtain from the definition of $V_u$
\begin{equation}\label{eq:barta-sum}
-\sum_{k=1}^{r}\int_{\SM}uh^2D_k^2u\dd w
=-\int_{\SM}\frac{v^2}{u}\sum_{k=1}^{r}D_k^2u\dd w
=\int_{\SM}V_uv^2\dd w,
\end{equation}
and \eqref{eq:barta-sum} together with the first term of
\eqref{eq:barta-energy} is \eqref{eq:upgrade-transform}.
\end{proof}

The next step is the existence of a positive minimizer and its
simplicity.

\begin{lemma}\label{lem:upgrade-ground}
Under \eqref{eq:hormander}, the infimum in \eqref{eq:rayleigh} is
attained by a unique strictly positive smooth function $u$ of $L^2$
norm one, and every real normalized minimizer is either $u$ or $-u$.
The function $u$ solves the Euler--Lagrange equation
\begin{equation}\label{eq:ground-state}
-\sum_{k=1}^{r}
\left(\widetilde X_k+\tfrac12\diver\widetilde X_k\right)^2u
=\rho u.
\end{equation}
\end{lemma}

\begin{proof}
Let $\mathcal V$ be the form domain of \eqref{eq:prelim-energy}, and let
$(u_j)\subset\mathcal V$ satisfy
\begin{equation}\label{eq:ground-minimizing}
\|u_j\|_2=1,\qquad \mathcal E(u_j)\longrightarrow\rho.
\end{equation}
By Lemma~\ref{lem:compact}, some subsequence has
\begin{equation}\label{eq:ground-subsequence}
u_j\rightharpoonup u\quad\text{in }\mathcal V,\qquad
u_j\longrightarrow u\quad\text{in }L^2.
\end{equation}
From the second limit in \eqref{eq:ground-subsequence} we get
$\|u\|_2=1$. Since $C^\infty(\SM)$ is dense in $\mathcal V$ and
$\mathcal E$ is continuous on $\mathcal V$, enlarging the admissible class
in \eqref{eq:rayleigh} to $\{v\in\mathcal V:\|v\|_2=1\}$ leaves its
infimum unchanged; hence $u$ is admissible in \eqref{eq:rayleigh}. Since
$\mathcal E=\sum_k\|D_k\cdot\|_2^2$ with $D_k$ bounded and linear on
$\mathcal V$, the energy is weakly lower semicontinuous, and by
\eqref{eq:ground-minimizing},
\[
\rho\le\mathcal E(u)\le\liminf_{j\to\infty}\mathcal E(u_j)=\rho ,
\]
where the first inequality holds because $u$ is admissible. Hence
$\mathcal E(u)=\rho$, and the weak Euler--Lagrange equation at $u$, with
multiplier $\tfrac12\langle\mathcal E'(u),u\rangle=\mathcal E(u)=\rho$,
reads
\begin{equation}\label{eq:ground-el}
\sum_{k=1}^{r}\langle D_ku,D_kv\rangle
=\rho\langle u,v\rangle,\qquad v\in C^\infty(\SM).
\end{equation}
By \eqref{eq:adjoint}, this reads $-\sum_kD_k^2u=\rho u$ in
distributions; by hypoellipticity under \eqref{eq:hormander},
$u\in C^\infty$, which proves \eqref{eq:ground-state}.

By the weak chain rule,
\[
D_k|u|=\operatorname{sgn}(u)D_ku\ \ \text{a.e.},\qquad
|u|\in\mathcal V,\qquad \mathcal E(|u|)=\rho ,
\]
so the same argument gives $|u|\in C^\infty$, and we may assume $u\ge0$.
With
\[
P:=\sum_{k=1}^{r}D_k^2+\rho,\qquad
c\ge\max\Bigl\{0,\ \sup_{\SM}P1\Bigr\},
\]
\eqref{eq:ground-el} then reads $Pu=0$, hence $(P-c)(-u)=cu\ge0$.
Bony's maximum principle under \eqref{eq:hormander}, together with the
connectedness of $\SM$, then leaves two alternatives: either $-u<0$, or
$-u$ is constant. In the constant case $u$ is a nonnegative constant,
which is positive because $\|u\|_2=1$. Hence $u>0$.

Let $v$ be any normalized minimizer, which is smooth by the argument
above. By \eqref{eq:ground-state}, $\sum_kD_k^2u=-\rho u$, so the
potential in \eqref{eq:upgrade-transform} is the constant
\[
V_u=-\frac{1}{u}\sum_{k=1}^{r}D_k^2u=\rho .
\]
Hence \eqref{eq:upgrade-transform} with $h=v/u$ and $\|v\|_2=1$ reads
\[
\mathcal E(v)=\rho+\sum_{k=1}^{r}\int_{\SM}u^2
\left|\widetilde X_k\Bigl(\frac vu\Bigr)\right|^2\dd w .
\]
Since $v$ is a minimizer, $\mathcal E(v)=\rho$, so
\[
\sum_{k=1}^{r}\int_{\SM}u^2
\left|\widetilde X_k\Bigl(\frac vu\Bigr)\right|^2\dd w=0 .
\]
The integrand is nonnegative and $u>0$, so $\widetilde X_k(v/u)=0$ for
$k=1,\dots,r$; by \eqref{eq:hormander}, $\dd(v/u)=0$, hence $v=au$ with
$a^2=1$.
\end{proof}

Recall the fiber mean $\langle h\rangle_x$ of
Section~\ref{sec:stationary} and let
\[
\mathcal C:=\bigl\{u\in C^\infty(\SM;\mathbb R):\
\langle u^2\rangle_x=1\ \text{for every }x\in M\bigr\}
\]
be the class of smooth functions with unit fiber mass. Set
\[
\rho_{\mathrm f}:=\inf_{v\in\mathcal C}\mathcal E(v).
\]
Since $\mathcal C\subset\{v:\|v\|_2=1\}$, one has
$\rho_{\mathrm f}\ge\rho$.

The next theorem states that positive test functions suffice and that
their base marginal can be prescribed.

\begin{theorem}
\label{thm:positive-tests}
Under the hypotheses of Theorem~\ref{thm:main}, the following assertions
hold.
\begin{enumerate}
\item The infimum over $\mathcal C$ is still a lower bound:
\begin{equation*}
\lambda_1^\epsilon
\ge\frac{2\epsilon}{n}\rho_{\mathrm f}
=\frac{2\epsilon}{n}\inf_{u\in\mathcal C}
\sum_{k=1}^{r}\int_{\SM}
\left|\left(\widetilde X_k+
\tfrac12\diver\widetilde X_k\right)u\right|^2\dd w.
\end{equation*}
\item The equality $\rho_{\mathrm f}=\rho$ holds if and only if the
normalized positive minimizer of Lemma~\ref{lem:upgrade-ground}, denoted
$u_*$ throughout, belongs to $\mathcal C$, that is,
$\langle u_*^2\rangle_x=1$ for every $x\in M$.
Moreover, $\rho_{\mathrm f}$ and $\rho$ vanish simultaneously.
\item For every admissible drift and every $\epsilon>0$,
\begin{equation}\label{eq:upgrade-fiber-certificate}
\lambda_1^\epsilon
\ge\frac{2\epsilon}{n}
\sup_{\substack{u\in C^\infty(\SM;\mathbb R)\\u>0}}
\int_{\SM}\min_{\mathbb S_xM}\left[
-\frac1u\sum_{k=1}^{r}
\left(\widetilde X_k+\tfrac12\diver\widetilde X_k\right)^2u
\right]\dd w.
\end{equation}
\end{enumerate}
\end{theorem}

\begin{proof}
We first identify the base marginal of $f^\epsilon\dd w$. For the bundle
projection $\pi:\SM\to M$, define
\begin{equation}\label{eq:marginal-def}
\varrho(x):=\frac{\int_{\mathbb S_xM}f^\epsilon(x,z)\dd z}
{\int_{\mathbb S_xM}1\dd z},\qquad
\varrho\in C^\infty,\quad \varrho>0,\quad
\int_M\varrho\,\dd\mathrm{vol}=\mathrm{vol}(M).
\end{equation}
Since $\widetilde{\mathcal L}^*f^\epsilon=0$ in distributions, see
\eqref{eq:stationary}, one has
$\int_{\SM}f^\epsilon\,(\widetilde{\mathcal L}F)\dd w=0$ for every smooth
$F$. Taking $F=\varphi\circ\pi$ with $\varphi\in C^\infty(M)$, and using
the identity $\pi_*\widetilde X_k=X_k$, we get
$\widetilde X_k(\varphi\circ\pi)=(X_k\varphi)\circ\pi$ and hence
\[
\widetilde{\mathcal L}(\varphi\circ\pi)
=\Bigl(X_0\varphi+\frac\epsilon2\sum_{k=1}^{r}X_k^2\varphi\Bigr)\circ\pi ,
\]
which does not depend on $z$. Since $\dd w$ is the product of normalized
base volume and normalized sphere measure, the fiber integral factors:
\begin{equation*}
\int_{\SM}f^\epsilon\,\bigl(\widetilde{\mathcal L}(\varphi\circ\pi)\bigr)\dd w
=\frac{1}{\operatorname{vol}(M)}\int_M\Bigl(
\frac{1}{|\mathbb S^{n-1}|}\int_{\mathbb S_xM}f^\epsilon(x,z)\dd z\Bigr)
\Bigl(X_0\varphi+\frac\epsilon2\sum_{k=1}^{r}X_k^2\varphi\Bigr)
\dd\mathrm{vol}(x).
\end{equation*}
The bracket is $\varrho(x)$ by \eqref{eq:marginal-def}; since the left-hand
side vanishes,
\begin{equation}\label{eq:base-stationary}
\frac{1}{\mathrm{vol}(M)}\int_M\Bigl(X_0\varphi+\frac\epsilon2
\sum_{k=1}^{r}X_k^2\varphi\Bigr)\varrho\,\dd\mathrm{vol}=0,
\qquad \varphi\in C^\infty(M).
\end{equation}
Since $\varphi$ is arbitrary, we integrate by parts on $M$. Because
$\diver X_i=0$ for $i=0,\ldots,r$, the formal adjoints with respect to
$\dd\mathrm{vol}$ are those of \eqref{eq:adjoint}, namely
\[
X_0^*=-X_0,\qquad (X_k^2)^*=(X_k^*)^2=X_k^2 ,
\]
so that
\begin{equation}\label{eq:ibp-first-order}
\int_M(X_0\varphi)\varrho\,\dd\mathrm{vol}
=-\int_M\varphi\,(X_0\varrho)\,\dd\mathrm{vol},
\end{equation}
\begin{equation}\label{eq:ibp-second-order}
\int_M(X_k^2\varphi)\varrho\,\dd\mathrm{vol}
=\int_M\varphi\,(X_k^2\varrho)\,\dd\mathrm{vol}.
\end{equation}
Substituting \eqref{eq:ibp-first-order} and \eqref{eq:ibp-second-order}
into \eqref{eq:base-stationary} gives
\begin{equation*}
\int_M\varphi\Bigl(-X_0\varrho+\frac\epsilon2\sum_{k=1}^{r}X_k^2\varrho\Bigr)\dd\mathrm{vol}=0,
\qquad \varphi\in C^\infty(M).
\end{equation*}
Since $\varphi$ is arbitrary, the
bracket vanishes identically:
\begin{equation}\label{eq:m-equation}
\left(-X_0+\frac\epsilon2\sum_{k=1}^{r}X_k^2\right)\varrho=0.
\end{equation}
Since $\diver X_i=0$ for $i=0,\ldots,r$, multiplying \eqref{eq:m-equation}
by $\varrho$, integrating, and integrating by parts once more in each term
gives
\begin{equation}\label{eq:m-gradient-vanishes}
\begin{aligned}
&\int_M\varrho\Bigl(-X_0+\frac\epsilon2\sum_{k=1}^{r}X_k^2\Bigr)
\varrho\,\dd\mathrm{vol}\\
&\quad=-\frac12\int_MX_0(\varrho^2)\dd\mathrm{vol}
+\frac\epsilon2\sum_{k=1}^{r}\int_M\varrho\,X_k^2\varrho\,\dd\mathrm{vol}\\
&\quad=\frac12\int_M\varrho^2\diver X_0\,\dd\mathrm{vol}
-\frac\epsilon2\sum_{k=1}^{r}\Bigl(\|X_k\varrho\|_{L^2(M)}^2
+\int_M\varrho\,(X_k\varrho)\diver X_k\,\dd\mathrm{vol}\Bigr)\\
&\quad=-\frac\epsilon2\sum_{k=1}^{r}\|X_k\varrho\|_{L^2(M)}^2.
\end{aligned}
\end{equation}
Since the left-hand side vanishes by \eqref{eq:m-equation},
$X_k\varrho=0$ for $k=1,\ldots,r$.
\begin{revision}
Moreover $X_k^2\varrho=X_k(X_k\varrho)=0$ by \eqref{eq:m-gradient-vanishes}, so
\eqref{eq:m-equation} reduces to
$-X_0\varrho=0$. Projection commutes with
brackets, and hence
\[
\eqref{eq:parabolic}\ \Longrightarrow\
\operatorname{Lie}\{X_0,\ldots,X_r\}(x)=T_xM,
\qquad X_k\varrho=0\ (0\le k\le r)
\ \Longrightarrow\ \dd\varrho=0.
\]
In view of \eqref{eq:marginal-def}, normalization forces
$\varrho\equiv1$, that is,
\begin{equation}\label{eq:upgrade-marginal}
\frac{\displaystyle\int_{\mathbb S_xM}f^\epsilon(x,z)\dd z}
{\displaystyle\int_{\mathbb S_xM}1\dd z}=1,
\qquad x\in M.
\end{equation}
\end{revision}
In particular,
\[
\bigl\langle(\sqrt{f^\epsilon})^2\bigr\rangle_x
=\langle f^\epsilon\rangle_x=1\qquad(x\in M),
\]
so $\sqrt{f^\epsilon}\in\mathcal C$; likewise $1\in\mathcal C$. For
$u\in\mathcal C$, by the product structure of $\dd w$,
\[
\|u\|_2^2
=\frac{1}{\mathrm{vol}(M)}\int_M\langle u^2\rangle_x\,\dd\mathrm{vol}=1,
\]
so $\mathcal C\subset\{v:\|v\|_2=1\}$. Since a smaller class has the
larger infimum,
\begin{equation}\label{eq:rho-f-comparison}
\rho\le\rho_{\mathrm f}\le\mathcal E(u)\qquad(u\in\mathcal C).
\end{equation}
Taking $u=\sqrt{f^\epsilon}$ in \eqref{eq:rho-f-comparison} and using the
Fisher identity \eqref{eq:FIidentity}, which reads
$\lambda_1^\epsilon=\frac{2\epsilon}{n}\mathcal E(\sqrt{f^\epsilon})$,
gives
\[
\lambda_1^\epsilon
=\frac{2\epsilon}{n}\mathcal E(\sqrt{f^\epsilon})
\ge\frac{2\epsilon}{n}\rho_{\mathrm f},
\]
that is, \textup{(i)}. Moreover $\rho_{\mathrm f}\le\mathcal E(1)
=\frac14\sum_{k=1}^{r}\|\diver\widetilde X_k\|_2^2<\infty$.

For \textup{(ii)}, let $u_*$ be the normalized positive minimizer of
Lemma~\ref{lem:upgrade-ground}. Clearly,
\[
u_*\in\mathcal C\ \Longrightarrow\ \rho_{\mathrm f}=\rho.
\]
Conversely, if $\rho_{\mathrm f}=\rho$, choose $v_j\in\mathcal C$ with
$\mathcal E(v_j)\to\rho$. By compactness and lower semicontinuity, after
passing to a subsequence,
\begin{gather*}
v_j\to v\text{ in }L^2,\qquad
\|v\|_2=1,\quad\mathcal E(v)=\rho
\ \Longrightarrow\ v=\pm u_*,
\intertext{and moreover}
\|v_j^2-v^2\|_1
\le(\|v_j\|_2+\|v\|_2)\|v_j-v\|_2\longrightarrow0.
\end{gather*}
For every $\varphi\in C(M)$,
\[
\int_{\SM}\varphi(x)(v^2-1)\dd w
=\lim_j\int_{\SM}\varphi(x)(v_j^2-1)\dd w=0,
\]
so $\langle v^2\rangle_x=1$ for almost every $x$. Since $v=\pm u_*$, this
reads $\langle u_*^2\rangle_x=1$ for almost every $x$; since $u_*$ is
smooth, $x\mapsto\langle u_*^2\rangle_x$ is continuous, hence
\[
\langle u_*^2\rangle_x=1\quad(\forall x),\qquad u_*\in\mathcal C.
\]
For the zero case,
\[
\begin{aligned}
\rho=0
&\Longrightarrow D_ku_*=0
\Longrightarrow\widetilde X_k^*(u_*^2)=0\\
&\xRightarrow[\ X_0=0,\ \epsilon=1\ ]{\text{Lemma~\ref{lem:density}\textup{(i)}}}
f^1=u_*^2
\ \xRightarrow{\eqref{eq:upgrade-marginal}}\
u_*\in\mathcal C
\Longrightarrow\rho_{\mathrm f}=0.
\end{aligned}
\]
Together with \eqref{eq:rho-f-comparison}, this gives the second
assertion of \textup{(ii)}.

For \textup{(iii)}, fix any smooth $u>0$. Using \eqref{eq:FIidentity} and
\eqref{eq:upgrade-transform} with $v=\sqrt{f^\epsilon}$,
\begin{equation}\label{eq:fiber-cert-chain}
\frac{n\lambda_1^\epsilon}{2\epsilon}
=\mathcal E(\sqrt{f^\epsilon})
\ge\int_{\SM}V_uf^\epsilon\dd w
\ge\int_{\SM}\Bigl(\min_{\mathbb S_xM}V_u\Bigr)f^\epsilon\dd w
=\int_{\SM}\min_{\mathbb S_xM}V_u\dd w,
\end{equation}
where the last equality uses \eqref{eq:upgrade-marginal}, which for every
function $\Phi=\Phi(x)$ of $x$ alone gives
\begin{equation*}
\begin{aligned}
\int_{\SM}\Phi f^\epsilon\dd w
&=\frac{1}{\operatorname{vol}(M)}\int_M\Phi(x)
\Bigl(\frac{1}{|\mathbb S^{n-1}|}\int_{\mathbb S_xM}f^\epsilon(x,z)\dd z\Bigr)
\dd\mathrm{vol}(x)\\
&=\frac{1}{\operatorname{vol}(M)}\int_M\Phi\,\dd\mathrm{vol}
=\int_{\SM}\Phi\,\dd w.
\end{aligned}
\end{equation*}
Taking the supremum over $u>0$ in \eqref{eq:fiber-cert-chain}, one obtains
\eqref{eq:upgrade-fiber-certificate}.
As $V_u$ is smooth and the fibers are compact, the function
$x\mapsto\min_{\mathbb S_xM}V_u$ is continuous, so the integral in
\eqref{eq:upgrade-fiber-certificate} is well defined.
\end{proof}

\begin{remark}\label{rem:positive-comparison}\leavevmode\par
\begin{enumerate}
\item Under \eqref{eq:hormander}, by Lemmas~\ref{lem:upgrade-transform}
and~\ref{lem:upgrade-ground},
\[
\rho
=\sup_{\substack{u\in C^\infty(\SM;\mathbb R)\\u>0}}
\min_{\SM}\left[
-\frac1u\sum_{k=1}^{r}
\left(\widetilde X_k+\tfrac12\diver\widetilde X_k\right)^2u
\right],
\]
the supremum being attained at the positive minimizer $u_*$ of
Lemma~\ref{lem:upgrade-ground}, where $V_{u_*}\equiv\rho$.
The same computation yields
$\rho\le\sup_{u>0}J(u)\le\rho_{\mathrm f}$
for $J(u):=\int_{\SM}\min_{\mathbb S_xM}V_u\dd w$, so the certificate in
\eqref{eq:upgrade-fiber-certificate} loses nothing relative to
\eqref{eq:mainbound}.
\item Taking $u=1$ in \eqref{eq:upgrade-fiber-certificate} gives the
coefficient-only bound
\[
\lambda_1^\epsilon\ge\frac{2\epsilon}{n}\int_{\SM}
\min_{\mathbb S_xM}\left[
-\frac12\sum_{k=1}^{r}\widetilde X_k(\diver\widetilde X_k)
-\frac14\sum_{k=1}^{r}(\diver\widetilde X_k)^2
\right]\dd w,
\]
since
$\left(\widetilde X_k+\tfrac12\diver\widetilde X_k\right)^2(1)
=\tfrac12\widetilde X_k(\diver\widetilde X_k)
+\tfrac14(\diver\widetilde X_k)^2$; the bound is informative when this
integral is positive, which is an additional condition on the noise.
\end{enumerate}
\end{remark}

\section{Quantitative rigidity and drift-dependent bounds}\label{sec:finite-time}

The bounds so far are uniform in the drift; here the drift enters.
First, an auxiliary metric $\mathcal G(h)$ is attached to the stationary
density $h$, and the resulting lower bound is explicit in the Killing defect
$\mathcal D_s(X)$ of $\mathcal G(h)$, so the failure of a common invariant
metric is quantified by $\lambda_1^\epsilon/\epsilon$. Second, the
same estimate is turned into finite-time contraction certificates for a
fixed drift. Third, the drift is allowed to enter only through its
average over the noise-flow closure, which yields a single scalar test
on the drift.

\subsection{An explicit Killing-defect bound}
\label{sec:rigidity}

Set
\[
\mathcal Q:=\frac12\sum_{i=0}^r\widetilde X_i^2,
\qquad P_t^{\mathcal Q}:=e^{t\mathcal Q}.
\]
Sobolev norms and dual pairings are those of
Section~\ref{sec:stationary}. For maps between these spaces,
$\|T\|_{C^k\to C^l}$ and $\|T\|_{H^s\to H^r}$ denote the corresponding
operator norms, the suprema of $\|T\varphi\|_{C^l}$ and
$\|T\varphi\|_{H^r}$, respectively, over the unit ball of the source space. We fix
\[
m:=n+2,\qquad s:=m+1=n+3,
\qquad\text{so that}\qquad
m>\tfrac12\dim\SM+2 .
\]

The brackets containing a noise field span $T_w\SM$ by
\eqref{eq:parabolic}, and they lie in the Lie algebra generated by
$\widetilde X_0,\ldots,\widetilde X_r$; hence
\begin{equation}\label{eq:rigidity-joint-bracket}
\operatorname{Lie}\{\widetilde X_0,\ldots,\widetilde X_r\}(w)=T_w\SM,
\qquad w\in \SM.
\end{equation}
Applying Lemma~\ref{lem:density}\textup{(i)} to
$\widetilde X_0,\ldots,\widetilde X_r$ with zero drift and unit variance
we obtain a unique stationary
probability $\nu=h\dd w$ of $P_t^{\mathcal Q}$, with
$h\in C^\infty(\SM)$, $\mathcal Q^*h=0$ and $\min_{\SM}h>0$. Write
$\mathcal P_\nu\varphi:=\int_{\SM}\varphi\dd\nu$. The \emph{Poisson
resolvent} of $\mathcal Q$ is the operator
\begin{equation}\label{eq:rigidity-resolvent}
\mathcal R\varphi:=\mathcal Q^{-1}\bigl(\varphi-\mathcal P_\nu\varphi\bigr),
\end{equation}
where $\mathcal Q^{-1}$ denotes the inverse of $\mathcal Q$ on zero
$\nu$-mean functions, that is, $\mathcal R\varphi$ is the solution of
$\mathcal Q\mathcal R\varphi=\varphi-\mathcal P_\nu\varphi$ with
$\int_{\SM}\mathcal R\varphi\dd\nu=0$. The next lemma proves the bound on
$\mathcal R$.

\begin{lemma}
\label{lem:rigidity-poisson}
Assume \eqref{eq:volume} and \rev{\eqref{eq:parabolic}}. Then the
resolvent of \eqref{eq:rigidity-resolvent} is smooth and bounded:
\[
\|\mathcal R\varphi\|_{C^2(\SM)}
\le C_{\mathcal R}\|\varphi\|_{H^m(\SM)},
\qquad \varphi\in C^\infty(\SM),
\]
where $C_{\mathcal R}$ depends only on $\mathcal Q$ and $m$. In
particular, $h$ and $\mathcal R$ are independent of $\epsilon$.
\end{lemma}

\begin{proof}
Let $p_t$ be the kernel of $P_t^{\mathcal Q}$ relative to $\dd w$. By
H\"ormander regularity and the strong maximum principle
\cite{Bony,Hormander}, $p_1\in C^\infty(\SM\times\SM)$ with $p_1>0$.
Denote
\begin{equation}\label{eq:rigidity-delta}
\delta:=\min\left\{\frac12,\
\min_{w,w'\in\SM}\frac{p_1(w,w')}{h(w')}\right\}>0.
\end{equation}
Since $p_1(w,w')\ge\delta h(w')$ on $\SM\times\SM$ and $\nu=h\dd w$,
we obtain the minorization
\begin{equation}\label{eq:rigidity-minorization}
P_1^{\mathcal Q}(w,\cdot)\ge\delta\nu.
\end{equation}
Iterating \eqref{eq:rigidity-minorization}, one obtains geometric decay,
\begin{equation}\label{eq:rigidity-geometric-decay}
\|P_t^{\mathcal Q}\varphi-\nu(\varphi)\|_\infty
\le2(1-\delta)^{\lfloor t\rfloor}\|\varphi\|_\infty,
\end{equation}
while, by the smooth kernel and the moment bounds of \cite{Kunita},
\begin{equation}\label{eq:rigidity-flow-bounds}
\sup_{0\le t\le1}\|P_t^{\mathcal Q}\|_{C^2\to C^2}<\infty,
\qquad
\|P_1^{\mathcal Q}\|_{C^0\to C^2}<\infty.
\end{equation}
Set $u(t):=P_t^{\mathcal Q}\varphi-\nu(\varphi)$. Since $\nu$ is
$P_t^{\mathcal Q}$-invariant, $\int_{\SM}u(t)\dd\nu=0$ for every $t$, and
$\frac{d}{dt}u(t)=\mathcal Q u(t)$; hence $-\int_0^\infty u(t)\dd t$ has
zero $\nu$-mean and solves the equation in
\eqref{eq:rigidity-resolvent}. By the uniqueness proved at the end,
\begin{equation}\label{eq:rigidity-resolvent-integral}
\mathcal R\varphi=-\int_0^\infty u(t)\dd t.
\end{equation}
The same invariance gives, for $0\le s\le t$,
\begin{equation}\label{eq:rigidity-translation}
u(t)=P_s^{\mathcal Q}\bigl(P_{t-s}^{\mathcal Q}\varphi-\nu(\varphi)\bigr)
=P_s^{\mathcal Q}u(t-s).
\end{equation}
On $[0,1]$ we take $s=t$ in \eqref{eq:rigidity-translation} and use
$|\nu(\varphi)|\le\|\varphi\|_\infty$, obtaining
\[
\|u(t)\|_{C^2}\le
\Bigl(\sup_{0\le t\le1}\|P_t^{\mathcal Q}\|_{C^2\to C^2}+1\Bigr)
\|\varphi\|_{C^2},\qquad 0\le t\le1 .
\]
On $[n,n+1)$, $n\ge1$, we take $s=1$ in
\eqref{eq:rigidity-translation}: $u(t)=P_1^{\mathcal Q}u(t-1)$. Since
$t-1\in[n-1,n)$ and $\lfloor t-1\rfloor=n-1$, applying the decay
estimate \eqref{eq:rigidity-geometric-decay} gives
$\|u(t-1)\|_\infty\le2(1-\delta)^{n-1}\|\varphi\|_\infty$; applying the
smoothing bound in \eqref{eq:rigidity-flow-bounds} we then obtain
\begin{equation}\label{eq:rigidity-far-bound}
\|u(t)\|_{C^2}\le
2\|P_1^{\mathcal Q}\|_{C^0\to C^2}(1-\delta)^{n-1}\|\varphi\|_{C^2},
\qquad t\in[n,n+1).
\end{equation}
Summing \eqref{eq:rigidity-far-bound} over $n\ge1$, with unit interval
length and $\sum_{n\ge1}(1-\delta)^{n-1}=1/\delta$, and adding the bound
on $[0,1]$ gives, by \eqref{eq:rigidity-resolvent-integral},
\[
\|\mathcal R\varphi\|_{C^2}
\le\left(
\sup_{0\le t\le1}\|P_t^{\mathcal Q}\|_{C^2\to C^2}
+1+\frac{2\|P_1^{\mathcal Q}\|_{C^0\to C^2}}{\delta}\right)
\|\varphi\|_{C^2}
\le C_{\mathcal R}\|\varphi\|_{H^m},
\]
where $\delta$ is the constant of \eqref{eq:rigidity-delta} and the last
step uses $m=n+2>n+\tfrac32$, so that
$H^m(\SM)\hookrightarrow C^2(\SM)$. The smoothness of $\mathcal R\varphi$
follows from hypoellipticity.

For the uniqueness in \eqref{eq:rigidity-resolvent}, let
$\mathcal Qu=0$ with $\int_{\SM}u\dd\nu=0$. Since $\mathcal Q$ is a sum of
squares of derivations,
$\mathcal Q(u^2)=2u\,\mathcal Qu+\sum_{i=0}^r|\widetilde X_iu|^2$, and
$\int_{\SM}\mathcal Q(u^2)\dd\nu=0$ because $\nu$ is
$\mathcal Q$-invariant. Hence
\begin{equation*}
\sum_{i=0}^r\|\widetilde X_iu\|_{L^2(\nu)}^2
=-2\int_{\SM}u\,\mathcal Qu\dd\nu=0.
\end{equation*}
Hence $\widetilde X_iu=0$ for every $i$, and
then $Yu=0$ for every iterated bracket $Y$ of the fields. By
\eqref{eq:rigidity-joint-bracket}, $\nabla u=0$ at every point of
$\SM$; since $\SM$ is connected, $u$ is constant, and the centering gives
$u\equiv0$, that is, every smooth $w$ with $\mathcal Qw=0$ and
$\int_{\SM}w\dd\nu=0$ vanishes. Two solutions $\mathcal R\varphi$ and
$\widetilde{\mathcal R}\varphi$ of \eqref{eq:rigidity-resolvent} have
difference $w:=\mathcal R\varphi-\widetilde{\mathcal R}\varphi$ with
\[
\mathcal Qw
=\bigl(\varphi-\mathcal P_\nu\varphi\bigr)
-\bigl(\varphi-\mathcal P_\nu\varphi\bigr)=0,
\qquad
\int_{\SM}w\dd\nu=0 ,
\]
so $w\equiv0$: the solution is unique and $\mathcal R$ is well defined.
\end{proof}

For $h\in C^\infty(\SM)$ with $h>0$, and with $\langle\cdot\rangle_x$ the
fiber mean of Section~\ref{sec:stationary}, define
\begin{equation}\label{eq:rigidity-moment-definition}
\alpha:=1+\frac{2}{n},
\qquad
N_h(x):=\langle z\otimes z\,h^{\alpha}\rangle_x,
\qquad
\mathcal G(h):=\bigl(\det{}_{g_0}N_h\bigr)^{1/n}N_h^{-1},
\end{equation}
where $N_h$ is a positive definite contravariant symmetric tensor and
$\det_{g_0}$ is computed in a $g_0$-orthonormal frame. The properties of
$\mathcal G$ needed below are recorded in Step~1 of the proof of
Theorem~\ref{thm:rigidity-main}; in particular, $\mathcal G(h)$ is a smooth
Riemannian metric with $\mathrm{vol}_{\mathcal G(h)}=\mathrm{vol}_{g_0}$,
uniformly equivalent to $g_0$ because $\SM$ is compact. The map is
surjective onto the metrics of volume form $\mathrm{vol}_{g_0}$: by
Step~4 of that proof every such $g$ equals $\mathcal G(h_g)$ with
$h_g(x,z):=g_x(z,z)^{-n/2}$, see
\eqref{eq:rigidity-moment-recovery}.

The proof of Theorem~\ref{thm:rigidity-main} is carried by five finite norms.
Writing $\mathcal U_k:=\{\varphi\in C^\infty(\SM):
\lVert\varphi\rVert_{H^k(\SM)}\le1\}$ for the unit ball of $H^k(\SM)$, the
norms measuring the action of the noise fields on the resolvent are
\begin{align}
a_m&:=\frac{1}{2}\sup_{\varphi\in\mathcal U_m}
\left\lVert\left(\sum_{k=1}^{r}
\lvert\widetilde X_k\mathcal R\varphi\rvert^{2}\right)^{1/2}
\right\rVert_\infty,
\label{eq:rigidity-constant-a}\\
b_m&:=\frac{1}{4}\sup_{\varphi\in\mathcal U_m}
\left\lVert\left(\sum_{k=1}^{r}
\lvert\widetilde X_k\widetilde X_0\mathcal R\varphi\rvert^{2}\right)^{1/2}
\right\rVert_\infty,
\label{eq:rigidity-constant-b}
\end{align}
whereas the Sobolev mapping properties of the noise fields are measured by
\begin{align*}
c_s&:=\Bigl(\sum_{i=0}^{r}
\lVert\widetilde X_i\rVert_{H^{s}(\SM)\to H^{m}(\SM)}^{2}\Bigr)^{1/2},
&
e_s&:=\lVert\operatorname{id}\rVert_{H^{s}(\SM)\to C^{0}(\SM)},\\
\ell_s&:=\sup_{\varphi\in\mathcal U_s}
\Bigl\lVert\Bigl(\sum_{k=1}^{r}
\lvert\widetilde X_k\varphi\rvert^{2}\Bigr)^{1/2}\Bigr\rVert_\infty.
\end{align*}
The two combinations entering the final estimate are
$A_s:=c_sa_m+e_s$ and $B_s:=c_sb_m+\tfrac{1}{2}\ell_s$. Writing
$\mathcal D_s(X)$ for the Killing defect of the moment metric
$\mathcal G(h)$ in $H^{-s}(M)$, we set
\begin{equation}\label{eq:rigidity-defect}
\mathcal D_s(X)^{2}:=\sum_{i=0}^{r}
\lVert\mathcal L_{X_i}\mathcal G(h)\rVert_{H^{-s}(M)}^{2},
\qquad
K_s:=\max\Bigl\{1,\ \bigl\lVert\mathrm D\mathcal G(h)\bigr\rVert_{H^{-s}(\SM)
 \to H^{-s}(M)}\Bigr\}.
\end{equation}
Here $K_s$ bounds the linearization of $h\mapsto\mathcal G(h)$; the
combination $2nK_s^2(A_s^2+B_s^2)$ entering
\eqref{eq:rigidity-main-bound} collects the remaining constants.
All quantities in \eqref{eq:rigidity-defect} are
independent of $\epsilon$.

With the constants of
\eqref{eq:rigidity-constant-a}--\eqref{eq:rigidity-defect} at hand, we can now
state the quantitative rigidity theorem: an explicit lower bound for
$\lambda_1^\epsilon$ in terms of the Killing defect $\mathcal D_s(X)$, a
finite differential certificate valid for general noise, the rigidity
alternative that identifies the degenerate case, \revnew{and a small-noise
divergence criterion for $\lambda_1^\epsilon/\epsilon$}.

\begin{theorem}\label{thm:rigidity-main}
Assume \eqref{eq:volume} and \rev{\eqref{eq:parabolic}}.
For $\epsilon>0$ and $f^{\epsilon}$ satisfying \eqref{eq:finite-stationarity},
the following hold.
\begin{enumerate}[label=\textup{(\roman*)},leftmargin=*]
\item The top Lyapunov exponent obeys an explicit lower bound in terms of
the Killing defect of the moment metric:
\begin{equation}\label{eq:rigidity-main-bound}
\lambda_1^\epsilon
\ge\frac{\epsilon\,\mathcal D_s(X)^{2}}
 {2nK_s^{2}\bigl(A_s+\epsilon B_s\bigr)^{2}}
\ge\frac{\epsilon}{1+\epsilon^{2}}\,
 \frac{\mathcal D_s(X)^{2}}{2nK_s^{2}\bigl(A_s^{2}+B_s^{2}\bigr)}.
\end{equation}
\item If $\varphi_0,\ldots,\varphi_r\in C^\infty(\SM;\mathbb R)$ satisfy
$\sum_{i=0}^r\widetilde X_i\varphi_i\ge c_0>0$, then
\begin{equation}\label{eq:rigidity-differential-bound}
\lambda_1^\epsilon\ge
\frac{\epsilon c_0^2}
{2n\left\|\sum_{k=1}^r
\left(\varphi_k-\frac\epsilon2\widetilde X_k\varphi_0\right)^2
\right\|_\infty}.
\end{equation}
\item The bound in \textup{(i)} degenerates exactly when:
\begin{equation*}
\mathcal D_s(X)=0
\iff
\text{the }X_i\text{ admit a common invariant metric}
\iff
\lambda_1^{\epsilon}=0.
\end{equation*}
\item \begin{newrevision}
For all smooth real functions $\varphi_0,\eta_1,\ldots,\eta_r$ on $\SM$,
\begin{equation}\label{eq:rigidity-small-noise}
\frac{\lambda_1^\epsilon}{\epsilon}
\ge\frac{2}{n}
\sup_{\varphi_0,\eta_1,\ldots,\eta_r}
\int_M\min_{z\in\mathbb S_xM}
\Bigl[\widetilde{\mathcal L}\varphi_0
+\sum_{k=1}^r\bigl(\widetilde X_k\eta_k-\eta_k^2\bigr)\Bigr](x,z)\,\dd m(x),
\end{equation}
and
\begin{equation*}
\liminf_{\epsilon\to0}\frac{\lambda_1^\epsilon}{\epsilon}
\ge\frac{2}{n}
\sup_{\varphi_0,\eta_1,\ldots,\eta_r}
\int_M\min_{z\in\mathbb S_xM}
\Bigl[\widetilde X_0\varphi_0
+\sum_{k=1}^r\bigl(\widetilde X_k\eta_k-\eta_k^2\bigr)\Bigr](x,z)\,\dd m(x),
\end{equation*}
where the suprema are taken over all $\varphi_0,\eta_1,\ldots,\eta_r\in C^\infty(\SM;\mathbb R)$.
\end{newrevision}
\end{enumerate}
\end{theorem}

\begin{proof}
\emph{Step 1.} Let $h>0$ be smooth with
$0<\underline h\le h\le\overline h$. Since
$\langle z\otimes z\rangle_x=n^{-1}g_0^{-1}$, averaging against
$h^{\alpha}$ yields the two-sided bound
\begin{equation}\label{eq:rigidity-moment-two-sided}
\frac{\underline h^{\alpha}}{n}\,g_0^{-1}
\le N_h\le
\frac{\overline h^{\alpha}}{n}\,g_0^{-1}.
\end{equation}
In particular, $N_h$ is positive definite by
\eqref{eq:rigidity-moment-two-sided}, and $\det_{g_0}\mathcal G(h)=1$ by
\eqref{eq:rigidity-moment-definition}. Hence
\[
\mathcal G(h)>0,\qquad
\mathrm{vol}_{\mathcal G(h)}=\mathrm{vol}_{g_0},\qquad
\mathcal G(1)=g_0.
\]
In a $g_0$-orthonormal frame both $g_0$ and $g_0^{-1}$ are the identity,
so \eqref{eq:rigidity-moment-two-sided} says that the eigenvalues
$\lambda_1,\dots,\lambda_n$ of $N_h$ lie in
$[\underline h^{\alpha}/n,\overline h^{\alpha}/n]$. Inversion replaces
them by their reciprocals, and $(\det_{g_0}N_h)^{1/n}$ is their geometric
mean, so
\[
\frac{n}{\overline h^{\alpha}}\,g_0\le N_h^{-1}\le
\frac{n}{\underline h^{\alpha}}\,g_0 ,
\qquad
\frac{\underline h^{\alpha}}{n}\le(\det{}_{g_0}N_h)^{1/n}\le
\frac{\overline h^{\alpha}}{n}.
\]
Multiplying the two bounds gives the uniform ellipticity
\begin{equation}\label{eq:rigidity-moment-ellipticity}
\left(\frac{\underline h}{\overline h}\right)^{\alpha}g_0
\le\mathcal G(h)\le
\left(\frac{\overline h}{\underline h}\right)^{\alpha}g_0.
\end{equation}
It remains to differentiate $\mathcal G$. Fix $\zeta\in C^\infty(\SM)$
and set $h_\varsigma:=h+\varsigma\zeta$ and
$a_\varsigma:=(\det{}_{g_0}N_{h_\varsigma})^{1/n}$, so that
$\mathcal G(h_\varsigma)=a_\varsigma N_{h_\varsigma}^{-1}$; at
$\varsigma=0$ this gives $a_h=(\det{}_{g_0}N_h)^{1/n}$. For small
$\lvert\varsigma\rvert$ the density $h_\varsigma$ is positive, hence
$N_{h_\varsigma}$ is positive definite by
\eqref{eq:rigidity-moment-two-sided}, and all quantities below are smooth
in $\varsigma$. The product rule reads
\begin{equation}\label{eq:rigidity-moment-leibniz}
\mathrm D\mathcal G(h)[\zeta]
:=\frac{d}{d\varsigma}\Bigl(a_\varsigma N_{h_\varsigma}^{-1}\Bigr)\Big|_{\varsigma=0}
=\dot a_h\,N_h^{-1}
+a_h\,\frac{d}{d\varsigma}N_{h_\varsigma}^{-1}\Big|_{\varsigma=0}.
\end{equation}
Since $\alpha-1=2/n$, applying the chain rule and the linearity of the
fiber mean gives the first derivative:
\begin{equation}\label{eq:rigidity-moment-variation}
\dot N_h:=\frac{d}{d\varsigma}N_{h_\varsigma}\Big|_{\varsigma=0}
=\alpha\langle z\otimes z\,h^{2/n}\zeta\rangle_x.
\end{equation}
Applying Jacobi's formula in a $g_0$-orthonormal frame and the identity
$N_{h_\varsigma}N_{h_\varsigma}^{-1}=I$ yields the other two:
\begin{equation}\label{eq:rigidity-moment-det-variation}
\frac{d}{d\varsigma}\Bigl(\det{}_{g_0}N_{h_\varsigma}\Bigr)\Big|_{\varsigma=0}
=\det{}_{g_0}(N_h)\operatorname{tr}\bigl(N_h^{-1}\dot N_h\bigr),
\end{equation}
\begin{equation*}
\frac{d}{d\varsigma}N_{h_\varsigma}^{-1}\Big|_{\varsigma=0}
=-N_h^{-1}\dot N_h\,N_h^{-1}.
\end{equation*}
The chain rule applied to $a_\varsigma=(\det{}_{g_0}N_{h_\varsigma})^{1/n}$,
together with \eqref{eq:rigidity-moment-det-variation}, gives
\begin{equation}\label{eq:rigidity-moment-scalar-variation}
\dot a_h
=\frac1n(\det{}_{g_0}N_h)^{\frac1n-1}
\frac{d}{d\varsigma}\Bigl(\det{}_{g_0}N_{h_\varsigma}\Bigr)\Big|_{\varsigma=0}
=\frac1n a_h\operatorname{tr}\bigl(N_h^{-1}\dot N_h\bigr),
\end{equation}
where the last step merges $(\det)^{\frac1n-1}$ with
$\det{}_{g_0}N_h$; the same identity holds for every $\varsigma$, with $h$
replaced by $h_\varsigma$.
Substituting
\eqref{eq:rigidity-moment-variation}--\eqref{eq:rigidity-moment-scalar-variation}
into \eqref{eq:rigidity-moment-leibniz} gives
\begin{equation}\label{eq:rigidity-moment-differential}
\mathrm D\mathcal G(h)[\zeta]
=(\det_{g_0}N_h)^{1/n}
\left[
\frac{\operatorname{tr}\bigl(N_h^{-1}\dot N_h\bigr)}{n}N_h^{-1}
-N_h^{-1}\dot N_h\,N_h^{-1}
\right].
\end{equation}
In a local
trivialization of $\SM$ the derivative in $x$ passes through the fiber
integral, so Jensen's inequality for the probability measure gives
\[
\bigl\lVert\partial_x^{\beta}
\langle z\otimes z\,h^{2/n}\zeta\rangle\bigr\rVert_{L^2(M)}
\le\bigl\lVert\partial_x^{\beta}
\bigl(z\otimes z\,h^{2/n}\zeta\bigr)\bigr\rVert_{L^2(\SM)},
\qquad \lvert\beta\rvert\le s ,
\]
and Leibniz' rule gives
$\lVert h^{2/n}\zeta\rVert_{H^s(\SM)}\le
C\lVert h^{2/n}\rVert_{C^s(\SM)}\lVert\zeta\rVert_{H^s(\SM)}$; hence
\[
\lVert\dot N_h\rVert_{H^{s}(M)}
\le C_s\lVert\zeta\rVert_{H^{s}(\SM)} ,
\]
where $C_s$ depends only on $(M,g_0)$, $s$, $\underline h^{-1}$ and
$\lVert h\rVert_{C^{s}(\SM)}$.
The remaining factors in \eqref{eq:rigidity-moment-differential} are
smooth functions of $h$, bounded in $C^{s}$ by
\eqref{eq:rigidity-moment-ellipticity}, hence
\[
\lVert\mathrm D\mathcal G(h)[\zeta]\rVert_{H^{s}(M)}
\le C_s\lVert\zeta\rVert_{H^{s}(\SM)} .
\]
By \eqref{eq:rigidity-moment-differential} and
\eqref{eq:rigidity-moment-variation}, $\mathrm D\mathcal G(h)[\zeta]$ is a
fiber average of $\zeta\,h^{2/n}$ against the smooth coefficient
\[
B_h:=\alpha a_h\Bigl[
\frac{\operatorname{tr}\bigl(N_h^{-1}(z\otimes z)\bigr)}{n}N_h^{-1}
-N_h^{-1}(z\otimes z)N_h^{-1}\Bigr]
\in C^{\infty}\bigl(\SM;\operatorname{Sym}^2T^*M\bigr),
\]
with $\lVert B_h\rVert_{C^{s}(\SM)}\le C_s$ by
\eqref{eq:rigidity-moment-ellipticity}. In the pairing against a smooth
$\varphi$,
\[
\bigl\langle \mathrm D\mathcal G(h)[\zeta],\varphi\bigr\rangle
=\int_{\SM}\zeta\,h^{2/n}\bigl\langle B_h,\varphi\circ\pi\bigr\rangle_{g_0}\dd w ,
\quad
(\mathrm D\mathcal G(h))^{*}\varphi
=h^{2/n}\bigl\langle B_h,\varphi\circ\pi\bigr\rangle_{g_0},
\]
so the adjoint is a pullback followed by multiplication by a smooth
function; since $\partial_z^{\gamma}(\varphi\circ\pi)=0$ for $\gamma\ne0$,
\[
\bigl\lVert(\mathrm D\mathcal G(h))^{*}\varphi\bigr\rVert_{H^{s}(\SM)}
\le C_s\bigl\lVert\varphi\circ\pi\bigr\rVert_{H^{s}(\SM)}
\le C_s\lVert\varphi\rVert_{H^{s}(M)} ,
\]
equivalently
$\lVert(\mathrm D\mathcal G(h))^{*}\rVert_{H^{s}\to H^{s}}\le C_s$.
The negative norm is the dual norm,
\[
\bigl\lVert F\bigr\rVert_{H^{-s}}
=\sup_{\lVert\varphi\rVert_{H^{s}}\le1}
\bigl\lvert\langle F,\varphi\rangle\bigr\rvert ,
\]
and the adjoint is characterized by
$\langle\mathrm D\mathcal G(h)[\zeta],\varphi\rangle
=\langle\zeta,(\mathrm D\mathcal G(h))^{*}\varphi\rangle$, so the same
bound holds on the negative scale:
\begin{equation}\label{eq:rigidity-moment-differential-bound}
\begin{aligned}
\bigl\lVert\mathrm D\mathcal G(h)[\zeta]\bigr\rVert_{H^{-s}(M)}
&\le\lVert\zeta\rVert_{H^{-s}(\SM)}
\sup_{\lVert\varphi\rVert_{H^{s}(M)}\le1}
\bigl\lVert(\mathrm D\mathcal G(h))^{*}\varphi\bigr\rVert_{H^{s}(\SM)}\\
&\le C_s\lVert\zeta\rVert_{H^{-s}(\SM)}.
\end{aligned}
\end{equation}

\emph{Step 2.} Let $\phi$ be a diffeomorphism of $M$ preserving
$\mathrm{vol}_{g_0}$, and for $z\in\mathbb S_xM$ put
$z':=D_x\phi\,z/\lvert D_x\phi\,z\rvert$. By \eqref{eq:prelim-jacobian} the
map $z\mapsto z'$ sends $\mathbb S_xM$ onto $\mathbb S_{\phi(x)}M$ with
Jacobian $\lvert\det(D_x\phi)\rvert\,\lvert D_x\phi\,z\rvert^{-n}$; since
$\phi$ preserves $\mathrm{vol}_{g_0}$,
$\lvert\det_{g_0}(D_x\phi)\rvert=1$, so
$\dd z'=\lvert D_x\phi\,z\rvert^{-n}\dd z$ and the pushed-forward density is
$h_\phi(\phi(x),z')=\lvert D_x\phi\,z\rvert^{n}h(x,z)$. At $\phi(x)$ the
moment therefore reads
\begin{equation}\label{eq:rigidity-moment-pushforward}
\begin{aligned}
N_{h_\phi}(\phi(x))
&=\frac{1}{\lvert\mathbb S^{n-1}\rvert}
\int_{\mathbb S_{\phi(x)}M}\bigl(z'\otimes z'\bigr)
h_\phi(\phi(x),z')^{\alpha}\dd z'\\
&=\frac{1}{\lvert\mathbb S^{n-1}\rvert}
\int_{\mathbb S_xM}\bigl(D_x\phi\,z\bigr)\otimes\bigl(D_x\phi\,z\bigr)
\lvert D_x\phi\,z\rvert^{\,n\alpha-2-n}h(x,z)^{\alpha}\dd z\\
&=(D_x\phi)\,N_h(x)\,(D_x\phi)^{\mathsf T}.
\end{aligned}
\end{equation}
The powers of $\lvert D_x\phi\,z\rvert$ cancel because
$n\alpha-2-n=n(1+2/n)-n-2=0$, and $D_x\phi$ is independent of $z$. The
determinant follows from $\lvert\det_{g_0}(D_x\phi)\rvert=1$ and
\eqref{eq:rigidity-moment-pushforward}:
\[
\det{}_{g_0}N_{h_\phi}(\phi(x))
=\det{}_{g_0}\bigl((D_x\phi)N_h(x)(D_x\phi)^{\mathsf T}\bigr)
=(\det{}_{g_0}D_x\phi)^{2}\det{}_{g_0}N_h(x)
=\det{}_{g_0}N_h(x).
\]
Substituting both into the definition of $\mathcal G$ gives
\begin{equation}\label{eq:rigidity-moment-naturality}
\begin{aligned}
\mathcal G(h_\phi)(\phi(x))
&=(\det{}_{g_0}N_h(x))^{1/n}
\bigl((D_x\phi)N_h(x)(D_x\phi)^{\mathsf T}\bigr)^{-1}\\
&=(D_x\phi)^{-\mathsf T}\mathcal G(h)(x)(D_x\phi)^{-1}
=\bigl(\phi_*\mathcal G(h)\bigr)(\phi(x)),
\end{aligned}
\end{equation}
that is, $\mathcal G(h_\phi)=\phi_*\mathcal G(h)$.

Now let $\operatorname{div}_{g_0}X=0$ with flow $\phi_t$,
$\phi_0=\mathrm{id}$, and $h_t\,\dd w:=\widehat\phi_{t*}(h\,\dd w)$. By
\eqref{eq:rigidity-moment-naturality},
$\mathcal G(h_t)=(\phi_t)_*\mathcal G(h)$ for every $t$. Differentiating at
$t=0$ gives, on the left, using \eqref{eq:rigidity-moment-leibniz} and the
continuity equation of the lifted flow $\widehat\phi_t$ of $\widetilde X$,
\[
\partial_th_t|_{t=0}
=-\operatorname{div}(h\widetilde X)
=\widetilde X^*h ,
\]
and on the right, using $(\phi_t)_*=(\phi_{-t})^*$ and
$\mathcal L_XT=\partial_t(\phi_t)^*T|_{t=0}$,
\[
\partial_t(\phi_t)_*\mathcal G(h)|_{t=0}
=\partial_t(\phi_{-t})^*\mathcal G(h)|_{t=0}
=-\mathcal L_X\mathcal G(h).
\]
Hence, with \eqref{eq:rigidity-moment-leibniz},
\[
\mathcal L_X\mathcal G(h)
=-\mathrm D\mathcal G(h)[\widetilde X^*h].
\]
The estimate follows from \eqref{eq:rigidity-moment-differential-bound}
with $\zeta=\widetilde X^*h$:
\begin{equation}\label{eq:rigidity-moment-defect-bound}
\bigl\lVert\mathcal L_X\mathcal G(h)\bigr\rVert_{H^{-s}(M)}
=\bigl\lVert\mathrm D\mathcal G(h)[\widetilde X^*h]\bigr\rVert_{H^{-s}(M)}
\le C_s\lVert\widetilde X^*h\rVert_{H^{-s}(\SM)}.
\end{equation}
By \eqref{eq:rigidity-moment-defect-bound}, $\mathrm D\mathcal G(h)$ maps
$H^{-s}(\SM)$ into $H^{-s}(M)$; hence its operator norm is finite and at most
$K_s$, so $K_s$ in \eqref{eq:rigidity-defect} is well defined.

\emph{Step 3.}
Define
\[
\mu_\epsilon:=f^\epsilon\dd w,
\qquad
I_\epsilon:=\sum_{k=1}^r
\int_{\SM}\frac{\lvert\widetilde X_k^*f^\epsilon\rvert^2}{f^\epsilon}\dd w
=2\mathcal I(f^\epsilon)
=\frac{2n}{\epsilon}\lambda_1^\epsilon ,
\]
the last equality following from \eqref{eq:FIidentity}.
By stationarity \eqref{eq:finite-stationarity}, for smooth $\eta$,
\begin{equation}\label{eq:rigidity-stationarity}
\langle\widetilde X_0^*\mu_\epsilon,\eta\rangle
=-\frac{\epsilon}{2}\sum_{k=1}^r
\langle\widetilde X_k^*\mu_\epsilon,\widetilde X_k\eta\rangle.
\end{equation}

Now apply Cauchy--Schwarz in $L^2(\mu_\epsilon)$ to
$\widetilde X_k^*\mu_\epsilon
=(\widetilde X_k^*f^\epsilon/f^\epsilon)\,\mu_\epsilon$. For smooth
$\eta_1,\ldots,\eta_r$ this gives
\begin{equation}\label{eq:rigidity-score-CS}
\begin{aligned}
\Bigl\lvert\sum_{k=1}^r
\langle\widetilde X_k^*\mu_\epsilon,\eta_k\rangle\Bigr\rvert
&\le\Bigl(\int_{\SM}\sum_{k=1}^r
\frac{\lvert\widetilde X_k^*f^\epsilon\rvert^2}{f^\epsilon}\dd w\Bigr)^{1/2}
\Bigl(\int_{\SM}\sum_{k=1}^r\eta_k^2\,\dd\mu_\epsilon\Bigr)^{1/2}\\
&\le\sqrt{I_\epsilon}\,
\Bigl\lVert\Bigl(\sum_{k=1}^r\eta_k^2\Bigr)^{1/2}\Bigr\rVert_\infty.
\end{aligned}
\end{equation}

Since $\mathcal P_\nu\varphi=\langle\nu,\varphi\rangle$ and
$\langle\mu_\epsilon,1\rangle=1$, the constant $\mathcal P_\nu\varphi$
factors out of the pairing. For $\lVert\varphi\rVert_{H^m(\SM)}\le1$,
\[
\bigl\lvert\langle\mu_\epsilon-\nu,\varphi\rangle\bigr\rvert
=\bigl\lvert\langle\mu_\epsilon,\varphi\rangle-\mathcal P_\nu\varphi\bigr\rvert
=\bigl\lvert\langle\mu_\epsilon,\varphi-\mathcal P_\nu\varphi\bigr\rvert
=\bigl\lvert\langle\mu_\epsilon,\mathcal Q\mathcal R\varphi\rangle\bigr\rvert ,
\]
where the equalities use $\langle\nu,\varphi\rangle=\mathcal P_\nu\varphi$,
$\langle\mu_\epsilon,1\rangle=1$ and \eqref{eq:rigidity-resolvent}.
Expanding $\mathcal Q=\frac12\sum_{i=0}^r\widetilde X_i^2$ in the adjoint
pairing, and then eliminating the drift term with
\eqref{eq:rigidity-stationarity} at $\eta=\widetilde X_0\mathcal R\varphi$,
\begin{align*}
\bigl\lvert\langle\mu_\epsilon,\mathcal QR\varphi\rangle\bigr\rvert
&=\Bigl\lvert\frac12\sum_{k=1}^r
\langle\widetilde X_k^*\mu_\epsilon,\widetilde X_k\mathcal R\varphi\rangle
+\frac12\langle\widetilde X_0^*\mu_\epsilon,\widetilde X_0\mathcal R\varphi\rangle\Bigr\rvert\\
&=\Bigl\lvert\frac12\sum_{k=1}^r
\bigl\langle\widetilde X_k^*\mu_\epsilon,
\widetilde X_k\mathcal R\varphi
-\tfrac{\epsilon}{2}\widetilde X_k\widetilde X_0\mathcal R\varphi
\bigr\rangle\Bigr\rvert.
\end{align*}
Applying
\eqref{eq:rigidity-score-CS} and then Minkowski's inequality in $\ell^2$
together with \eqref{eq:rigidity-constant-a}--\eqref{eq:rigidity-constant-b},
\begin{align*}
\bigl\lvert\langle\mu_\epsilon-\nu,\varphi\rangle\bigr\rvert
&\le\frac12\sqrt{I_\epsilon}\,
\Bigl\lVert\Bigl(\sum_{k=1}^r
\bigl(\widetilde X_k\mathcal R\varphi
-\tfrac{\epsilon}{2}\widetilde X_k\widetilde X_0\mathcal R\varphi
\bigr)^{2}\Bigr)^{1/2}\Bigr\rVert_\infty\\
&\le\frac12\sqrt{I_\epsilon}\,(2a_m)
+\frac12\sqrt{I_\epsilon}\cdot\frac{\epsilon}{2}\,(4b_m)
=(a_m+\epsilon b_m)\sqrt{I_\epsilon}.
\end{align*}
Taking the supremum over $\lVert\varphi\rVert_{H^m(\SM)}\le1$ gives
\begin{equation}\label{eq:rigidity-measure-distance}
\lVert\mu_\epsilon-\nu\rVert_{H^{-m}(\SM)}
\le(a_m+\epsilon b_m)\sqrt{I_\epsilon}.
\end{equation}

By duality and \eqref{eq:rigidity-score-CS}, with
$\lvert\eta_k(w)\rvert\le\lVert\eta_k\rVert_\infty
\le e_s\lVert\eta_k\rVert_{H^s}$,
\begin{equation}\label{eq:rigidity-noise-bound}
\begin{aligned}
\Bigl(\sum_{k=1}^r\lVert\widetilde X_k^*\mu_\epsilon\rVert_{H^{-s}}^2\Bigr)^{1/2}
&=\sup_{\sum_k\lVert\eta_k\rVert_{H^s}^2\le1}
\Bigl\lvert\sum_{k=1}^r
\langle\widetilde X_k^*\mu_\epsilon,\eta_k\rangle\Bigr\rvert\\
&\le\sqrt{I_\epsilon}\sup_{\sum_k\lVert\eta_k\rVert_{H^s}^2\le1}
\Bigl\lVert\Bigl(\sum_{k=1}^r\eta_k^2\Bigr)^{1/2}\Bigr\rVert_\infty\\
&\le\sqrt{I_\epsilon}\,e_s\sup_{\sum_k\lVert\eta_k\rVert_{H^s}^2\le1}
\Bigl(\sum_{k=1}^r\lVert\eta_k\rVert_{H^s}^2\Bigr)^{1/2}
\le e_s\sqrt{I_\epsilon}.
\end{aligned}
\end{equation}
For the drift term, \eqref{eq:rigidity-stationarity} and
\eqref{eq:rigidity-score-CS} with $\lVert\eta\rVert_{H^s}\le1$ give
\begin{equation}\label{eq:rigidity-drift-bound}
\begin{aligned}
\bigl\lVert\widetilde X_0^*\mu_\epsilon\bigr\rVert_{H^{-s}}
&=\sup_{\lVert\eta\rVert_{H^s}\le1}
\bigl\lvert\langle\widetilde X_0^*\mu_\epsilon,\eta\rangle\bigr\rvert
=\frac{\epsilon}{2}\sup_{\lVert\eta\rVert_{H^s}\le1}
\Bigl\lvert\sum_{k=1}^r
\langle\widetilde X_k^*\mu_\epsilon,\widetilde X_k\eta\rangle\Bigr\rvert\\
&\le\frac{\epsilon}{2}\sup_{\lVert\eta\rVert_{H^s}\le1}\sqrt{I_\epsilon}
\Bigl\lVert\Bigl(\sum_{k=1}^r
\lvert\widetilde X_k\eta\rvert^2\Bigr)^{1/2}\Bigr\rVert_\infty
\le\frac{\epsilon}{2}\ell_s\sqrt{I_\epsilon}.
\end{aligned}
\end{equation}
Combining \eqref{eq:rigidity-noise-bound} and
\eqref{eq:rigidity-drift-bound} with the triangle inequality for
$\widetilde X_i^*\nu=\widetilde X_i^*(\nu-\mu_\epsilon)+\widetilde X_i^*\mu_\epsilon$
in $\ell^2(\{0,\ldots,r\};H^{-s})$ and with
\eqref{eq:rigidity-measure-distance}, it follows that
\begin{equation}\label{eq:rigidity-velocity-bound}
\Bigl(\sum_{i=0}^r\lVert\widetilde X_i^*\nu\rVert_{H^{-s}(\SM)}^2\Bigr)^{1/2}
\le c_s\lVert\nu-\mu_\epsilon\rVert_{H^{-m}}
+\Bigl(e_s+\frac{\epsilon}{2}\ell_s\Bigr)\sqrt{I_\epsilon}
\le(A_s+\epsilon B_s)\sqrt{I_\epsilon}.
\end{equation}

By \eqref{eq:rigidity-defect},
\eqref{eq:rigidity-moment-defect-bound} and \eqref{eq:rigidity-velocity-bound},
\[
\begin{aligned}
\mathcal D_s(X)^2
&=\sum_{i=0}^r\bigl\lVert\mathrm D\mathcal G(h)[\widetilde X_i^*h]\bigr\rVert_{H^{-s}(M)}^2\\
&\le K_s^2\sum_{i=0}^r\lVert\widetilde X_i^*h\rVert_{H^{-s}(\SM)}^2
\le K_s^2(A_s+\epsilon B_s)^2I_\epsilon
=K_s^2(A_s+\epsilon B_s)^2\frac{2n}{\epsilon}\lambda_1^\epsilon .
\end{aligned}
\]
Rearranging, and using $(A_s+\epsilon B_s)^2\le(A_s^2+B_s^2)(1+\epsilon^2)$
together with \eqref{eq:rigidity-defect},
\[
\lambda_1^\epsilon
\ge\frac{\epsilon\,\mathcal D_s(X)^2}
 {2nK_s^2(A_s+\epsilon B_s)^2}
\ge\frac{\epsilon}{1+\epsilon^2}\,
 \frac{\mathcal D_s(X)^2}{2nK_s^2\bigl(A_s^2+B_s^2\bigr)},
\]
which is \eqref{eq:rigidity-main-bound}. This
proves \textup{(i)}.

For \textup{(ii)}, let $\varphi_0,\ldots,\varphi_r\in C^\infty(\SM;\mathbb R)$
satisfy $\sum_{i=0}^r\widetilde X_i\varphi_i\ge c_0>0$; recall that, by
\eqref{eq:FIidentity},
\[
\mu_\epsilon=f^\epsilon\dd w,\qquad
\mu_\epsilon(\SM)=1,\qquad
I_\epsilon=\frac{2n}{\epsilon}\lambda_1^\epsilon .
\]
Integrating the positivity against $\mu_\epsilon$, and replacing the
drift term by the stationarity identity
\eqref{eq:rigidity-stationarity} at $\eta=\varphi_0$, gives
\[
\begin{aligned}
c_0\le\sum_{i=0}^r\int_{\SM}\widetilde X_i\varphi_i\dd\mu_\epsilon
&=\bigl\langle\widetilde X_0^*\mu_\epsilon,\varphi_0\bigr\rangle
+\sum_{k=1}^r\bigl\langle\widetilde X_k^*\mu_\epsilon,\varphi_k\bigr\rangle\\[2pt]
&=-\frac{\epsilon}{2}\sum_{k=1}^r
\bigl\langle\widetilde X_k^*\mu_\epsilon,\widetilde X_k\varphi_0\bigr\rangle
+\sum_{k=1}^r\bigl\langle\widetilde X_k^*\mu_\epsilon,\varphi_k\bigr\rangle\\[2pt]
&=\sum_{k=1}^r\bigl\langle\widetilde X_k^*\mu_\epsilon,
\varphi_k-\frac{\epsilon}{2}\widetilde X_k\varphi_0\bigr\rangle ,
\end{aligned}
\]
and the score bound \eqref{eq:rigidity-score-CS} with
$\eta_k=\varphi_k-\frac{\epsilon}{2}\widetilde X_k\varphi_0$ turns it into
\begin{equation*}
c_0\le\sqrt{I_\epsilon}\,
\Bigl\lVert\Bigl(\sum_{k=1}^r
\bigl(\varphi_k-\frac{\epsilon}{2}\widetilde X_k\varphi_0\bigr)^2
\Bigr)^{1/2}\Bigr\rVert_\infty,
\end{equation*}
with $I_\epsilon=\frac{2n}{\epsilon}\lambda_1^\epsilon$, squaring gives
\eqref{eq:rigidity-differential-bound}. This proves \textup{(ii)}.

\emph{Step 4.} Here we show that the moment map $\mathcal G$ of
\eqref{eq:rigidity-moment-definition} is surjective onto the metrics of
volume form $\mathrm{vol}_{g_0}$. The result to be proved is
\begin{equation}\label{eq:rigidity-moment-recovery}
\rev{\mathcal G(h_g)=g
\qquad\text{for every }g\text{ with }
\mathrm{vol}_g=\mathrm{vol}_{g_0},}
\end{equation}
where $h_g(x,z):=g_x(z,z)^{-n/2}$.

Let $g$ be a smooth Riemannian metric with
$\mathrm{vol}_g=\mathrm{vol}_{g_0}$ and let
$B:=\{v:g_x(v,v)\le1\}$ be the $g$-unit ellipsoid; the volume condition
is $\det_{g_0}g_x=1$. In $g_0$-polar coordinates $v=rz$ the ellipsoid is
$\{0\le r\le g(z,z)^{-1/2}\}$ and $\dd v=r^{n-1}\dd r\,\dd\sigma(z)$, with
\[
\int_0^{g(z,z)^{-1/2}}r^{n-1}\dd r=\frac1n g(z,z)^{-n/2},
\qquad
\int_0^{g(z,z)^{-1/2}}r^{n+1}\dd r=\frac1{n+2}g(z,z)^{-(n+2)/2}.
\]
Since $g(z,z)^{-n/2}=h_g(x,z)$ and
$g(z,z)^{-(n+2)/2}=h_g(x,z)^{(n+2)/n}=h_g(x,z)^{\alpha}$,
\begin{equation*}
\begin{aligned}
\int_B\dd v
&=\frac1n\int_{\mathbb S_xM}g(z,z)^{-n/2}\dd\sigma(z)
=\frac{\lvert\mathbb S^{n-1}\rvert}{n}\langle h_g\rangle_x,\\
\int_Bv\otimes v\,\dd v
&=\frac1{n+2}\int_{\mathbb S_xM}g(z,z)^{-(n+2)/2}z\otimes z\,\dd\sigma(z)
=\frac{\lvert\mathbb S^{n-1}\rvert}{n+2}N_{h_g}.
\end{aligned}
\end{equation*}
To evaluate these, we compute the same two integrals a second way. The
change of variables $v=g^{-1/2}u$ has Jacobian
$(\det g)^{-1/2}=1$ and brings $B$ to $\{\lvert u\rvert\le1\}$, so both
become unit-ball integrals. In polar coordinates $u=rw$, $\dd u=r^{n-1}\dd r\,\dd\sigma(w)$,
\[
\begin{aligned}
\int_{\lvert u\rvert\le1}u\otimes u\,\dd u
&=\int_{\mathbb S^{n-1}}\int_0^1w\otimes w\,r^2\cdot r^{n-1}\dd r\,\dd\sigma(w)
=\Bigl(\int_{\mathbb S^{n-1}}w\otimes w\,\dd\sigma\Bigr)\Bigl(\int_0^1r^{n+1}\dd r\Bigr)\\
&=\frac1n\Bigl(\int_{\mathbb S^{n-1}}\lvert w\rvert^2\dd\sigma\Bigr)I\cdot\frac1{n+2}
=\frac{\lvert\mathbb S^{n-1}\rvert}{n}I\cdot\frac1{n+2}
=\frac{\lvert\mathbb S^{n-1}\rvert}{n(n+2)}I .
\end{aligned}
\]
Therefore
\begin{equation*}
\int_Bv\otimes v\,\dd v
=g^{-1/2}\Bigl(\int_{\lvert u\rvert\le1}u\otimes u\,\dd u\Bigr)g^{-1/2}
=\frac{\lvert\mathbb S^{n-1}\rvert}{n(n+2)}g^{-1}.
\end{equation*}
Comparing these expressions with the two polar-coordinate formulas above (and
$\lvert B\rvert=\lvert\mathbb S^{n-1}\rvert/n$) gives
$\langle h_g\rangle_x=1$ and $N_{h_g}=\frac1n g^{-1}$.
Since $\det_{g_0}g=1$,
\[
\mathcal G(h_g)
=\bigl(\det{}_{g_0}N_{h_g}\bigr)^{1/n}N_{h_g}^{-1}
=\Bigl(\det\bigl(\tfrac1n g^{-1}\bigr)\Bigr)^{1/n}n g
=\frac{n}{n}\,(\det{}_{g_0}g)^{-1/n}g=g ,
\]
which proves the claim.

We now prove \textup{(iii)}: a common invariant metric, $\mathcal D_s(X)=0$
and $\lambda_1^\epsilon=0$ occur simultaneously.

\emph{A common invariant metric forces $\mathcal D_s(X)=0$ and
$\lambda_1^\epsilon=0$.} Let $g$ be such a metric. Since $g$ is
invariant and every $X_i$ is divergence free for $g_0$, each flow preserves
both volume forms, so the density
$\mathrm d\mathrm{vol}_g/\mathrm d\mathrm{vol}_{g_0}$ is invariant under
every flow. Replacing $g$ by
$\bigl(\mathrm d\mathrm{vol}_g/\mathrm d\mathrm{vol}_{g_0}\bigr)^{-2/n}g$
therefore gives another common invariant metric, and
\[
\mathrm{vol}_{\bigl(\mathrm d\mathrm{vol}_g/\mathrm d\mathrm{vol}_{g_0}
\bigr)^{-2/n}g}
=\Bigl(\frac{\mathrm d\mathrm{vol}_g}{\mathrm d\mathrm{vol}_{g_0}}
\Bigr)^{-1}\mathrm{vol}_g=\mathrm{vol}_{g_0}.
\]
So we may assume
$\mathrm{vol}_g=\mathrm{vol}_{g_0}$.
Since the flow $\phi_t$ of $X_i$ is then an isometry of $g$,
\[
h_g\Bigl(\phi_t(x),\frac{D_x\phi_tz}{\lvert D_x\phi_tz\rvert}\Bigr)
=\lvert D_x\phi_tz\rvert^{n}h_g(x,z),
\]
so $\widetilde X_i^*h_g=0$ for every $i$, hence
$\mathcal Q^*(h_g\dd w)=0$. Since $\int_{\SM}h_g\dd w
=\langle h_g\rangle_x=1$, the uniqueness
statement of Lemma~\ref{lem:density}\textup{(i)}, applied with zero drift and unit
variance as for $\mathcal Q$, gives $h_g=h$, so
$\mathcal G(h)=\mathcal G(h_g)=g$ by
\eqref{eq:rigidity-moment-recovery} and
therefore
\begin{equation*}
\mathcal L_{X_i}\mathcal G(h)=0\ \ (0\le i\le r),\qquad
\mathcal D_s(X)^2
=\sum_{i=0}^r\lVert\mathcal L_{X_i}\mathcal G(h)\rVert_{H^{-s}(M)}^2=0.
\end{equation*}
The same isometry gives $\lvert D_x\phi_tz\rvert_g=\lvert z\rvert_g$; since
$g$ and $g_0$ are uniformly equivalent on the compact $M$, there is
$\Lambda<\infty$ with $\Lambda^{-1}g_0\le g\le\Lambda g_0$, and then
\[
\Lambda^{-1}\le\lvert D_x\phi_tz\rvert_{g_0}\le\Lambda,
\qquad
\Bigl\lvert\frac1t\log\lvert D_x\phi_tz\rvert_{g_0}\Bigr\rvert
\le\frac{\log\Lambda}{t}\longrightarrow0 ,
\]
so $\lambda_1^\epsilon=0$.

\emph{A vanishing exponent gives a vanishing defect.} If
$\lambda_1^\epsilon=0$, then \eqref{eq:rigidity-main-bound} reads
\[
\mathcal D_s(X)^2
\le\frac{1+\epsilon^2}{\epsilon}\,2nK_s^2\bigl(A_s^2+B_s^2\bigr)
\lambda_1^\epsilon=0 ,
\]
so $\mathcal D_s(X)=0$.

\emph{A vanishing defect gives a common invariant metric.} If
$\mathcal D_s(X)=0$, then $\mathcal L_{X_i}\mathcal G(h)=0$ for all $i$,
so $\mathcal G(h)$ is itself a common smooth invariant metric. The three
paragraphs together give
\begin{equation*}
\mathcal D_s(X)=0
\iff
\text{the $X_i$ admit a common invariant metric}
\iff
\lambda_1^\epsilon=0,
\end{equation*}
which is \textup{(iii)}.

\begin{newrevision}
\emph{Step 5.} We prove \textup{(iv)}. Throughout this step, $\E_w$
denotes the expectation over the lifted process started at $w$, and
$\E_x$ the expectation over the base process started at $x$. Fix smooth
real functions $\varphi_0,\eta_1,\ldots,\eta_r$ on $\SM$. For $t>0$ put
\[
W_t:=|D_x\phi_{t,\omega}z|^{-n}
\exp\Bigl(2\sqrt\epsilon\sum_{k=1}^r\int_0^t\eta_k(w_s)\,\mathrm dW_s^k
+2\epsilon\int_0^t\sum_{k=1}^r\bigl(\widetilde X_k\eta_k-\eta_k^2\bigr)(w_s)\,\mathrm ds\Bigr),
\]
with It\^o integrals. We first prove that
\begin{equation}\label{eq:rigidity-weight}
\int_{\SM}\E_w[W_t]\,\dd w=1\qquad(t>0).
\end{equation}
For $t\ge0$ and $a\in C^\infty(\SM)$ set
$(T_ta)(w):=\E_w[a(w_t)W_t]$, so that $T_0a=a$ and
$T_{t+s}=T_tT_s$ by the Markov property.
By \eqref{eq:prelim-jacobian} and the deterministic part of the
It\^o--Stratonovich formula,
\[
\mathrm d\log|D_x\phi_{t,\omega}z|^{-n}
=(\diver\widetilde X_0)(w_t)\,\mathrm dt
+\sqrt\epsilon\sum_{k=1}^r(\diver\widetilde X_k)(w_t)\circ\mathrm dW_t^k .
\]
Using $2\sqrt\epsilon\eta_k\,\mathrm dW_t^k
=2\sqrt\epsilon\eta_k\circ\mathrm dW_t^k
-\epsilon\widetilde X_k\eta_k\,\mathrm dt$ and collecting terms, we obtain
\[
\log W_t=\int_0^t\beta_0(w_s)\,\mathrm ds
+\sqrt\epsilon\sum_{k=1}^r\int_0^t\beta_k(w_s)\circ\mathrm dW_s^k,
\]
where
\[
\beta_0:=\diver\widetilde X_0+\epsilon\sum_{k=1}^r
\bigl(\widetilde X_k\eta_k-2\eta_k^2\bigr),
\qquad
\beta_k:=\diver\widetilde X_k+2\eta_k .
\]
By It\^o's formula, the generator $\mathcal B$ of $T_t$,
$\partial_tT_ta=\mathcal BT_ta$, is
\[
\begin{aligned}
\mathcal Ba
&=\widetilde{\mathcal L}a
+\epsilon\sum_{k=1}^r\beta_k\widetilde X_ka
+\Bigl(\beta_0+\frac\epsilon2\sum_{k=1}^r
\bigl(\widetilde X_k\beta_k+\beta_k^2\bigr)\Bigr)a\\
&=-\widetilde X_0^*a
+\frac\epsilon2\sum_{k=1}^r
\Bigl[(\widetilde X_k^*)^2a-4\widetilde X_k^*(\eta_ka)\Bigr],
\end{aligned}
\]
the last equality following by expanding the squares and using
\eqref{eq:adjoint}.
On any finite time interval the It\^o drift and
diffusion coefficients of $\log W_t$, together with their first two
derivatives in the starting point, have bounded moments by the
variational equations and the standard moment bounds for stochastic flows
and stochastic integrals; hence $T_ta\in C^2(\SM)$, differentiation in
$w$ may be taken under the expectation, and the backward equation holds.
Since $\widetilde X_i1=0$, \eqref{eq:adjoint} gives
\[
\int_{\SM}\widetilde X_i^*b\,\dd w
=\int_{\SM}b\,\widetilde X_i1\,\dd w=0
\qquad\bigl(b\in C^\infty(\SM)\bigr),
\]
whence $\int_{\SM}\mathcal Ba\,\dd w=0$. By the semigroup property,
\[
\frac{\mathrm d}{\mathrm dt}\int_{\SM}T_ta\,\dd w
=\int_{\SM}\mathcal BT_ta\,\dd w=0,
\]
so $\int_{\SM}T_ta\,\dd w=\int_{\SM}a\,\dd w$; taking $a\equiv1$ proves
\eqref{eq:rigidity-weight}.

Taking logarithms in the definition of $W_t$ gives
\begin{equation}\label{eq:rigidity-log-W}
\log W_t=-n\log|D_x\phi_{t,\omega}z|
+2\sqrt\epsilon\sum_{k=1}^r\int_0^t\eta_k(w_s)\,\mathrm dW_s^k
+2\epsilon\int_0^t\sum_{k=1}^r
\bigl(\widetilde X_k\eta_k-\eta_k^2\bigr)(w_s)\,\mathrm ds .
\end{equation}
By \eqref{eq:rigidity-weight}, $\int_{\SM}\E_w[W_t]\,\dd w=1$.
Applying Jensen's inequality to $\log W_t$ from \eqref{eq:rigidity-log-W}
with respect to the probability measure $\dd w\otimes\PP$ gives
\begin{equation}\label{eq:rigidity-jensen-W}
\exp\Bigl(\int_{\SM}\E_w[\log W_t]\,\dd w\Bigr)\le1 .
\end{equation}
Combining \eqref{eq:rigidity-jensen-W} and \eqref{eq:rigidity-log-W}
with the fact that the It\^o integrals have zero expectation, we obtain
\begin{equation}\label{eq:rigidity-jensen-bound}
\begin{aligned}
2\epsilon\int_{\SM}\E_w\int_0^t\sum_{k=1}^r
\bigl(\widetilde X_k\eta_k-\eta_k^2\bigr)(w_s)\,\mathrm ds\,\dd w
&\le n\int_{\SM}\E_w\log|D_x\phi_{t,\omega}z|\,\dd w\\
&\le n\int_M\E_x\log\|D_x\phi_{t,\omega}\|\,\dd m(x).
\end{aligned}
\end{equation}
Since the base flow preserves $\dd m$, It\^o's formula gives
\begin{equation}\label{eq:rigidity-potential-bound}
\Bigl|\int_{\SM}\E_w\int_0^t\widetilde{\mathcal L}\varphi_0(w_s)\,\mathrm ds\,\dd w\Bigr|
=\Bigl|\int_{\SM}\E_w\bigl[\varphi_0(w_t)-\varphi_0(w)\bigr]\,\dd w\Bigr|
\le2\|\varphi_0\|_\infty .
\end{equation}
Writing $\sum_k(\widetilde X_k\eta_k-\eta_k^2)
=[\widetilde{\mathcal L}\varphi_0+\sum_k(\widetilde X_k\eta_k-\eta_k^2)]
-\widetilde{\mathcal L}\varphi_0$, substituting
\eqref{eq:rigidity-jensen-bound}, using \eqref{eq:rigidity-potential-bound},
and bounding the first bracket from below on each fiber by its minimum over
$\mathbb S_xM$, we arrive at
\begin{equation}\label{eq:rigidity-fiber-bound}
\begin{aligned}
\frac{n}{2\epsilon t}\int_M\E_x\log\|D_x\phi_{t,\omega}\|\,\dd m(x)
&\ge\int_M\min_{z\in\mathbb S_xM}
\Bigl[\widetilde{\mathcal L}\varphi_0
+\sum_{k=1}^r\bigl(\widetilde X_k\eta_k-\eta_k^2\bigr)\Bigr](x,z)\,\dd m(x)\\
&\quad-\frac{2\|\varphi_0\|_\infty}{t}.
\end{aligned}
\end{equation}

We claim that
\begin{equation}\label{eq:rigidity-expectation}
\lim_{\substack{t\to\infty\\ t\in\mathbb N}}
\frac1t\int_M\E_x\log\|D_x\phi_{t,\omega}\|\,\dd m(x)
=\lambda_1^\epsilon .
\end{equation}
Indeed, the flow preserves $\dd m$, so $|\det D_x\phi_{t,\omega}|=1$
and $\|D_x\phi_{t,\omega}\|\ge1$. Iterating the cocycle identity yields,
for integer $t$,
\begin{equation}\label{eq:rigidity-cocycle-bound}
\frac1t\log\|D_x\phi_{t,\omega}\|
\le\frac1t\sum_{j=0}^{t-1}\log\|D_{x_j}\phi_{1,\theta_j\omega}\|,
\end{equation}
where $x_j$ is the base position at time $j$, and every summand is
nonnegative. Since the base flow preserves $\dd m$, Cauchy--Schwarz applied
to \eqref{eq:rigidity-cocycle-bound} gives
\begin{equation}\label{eq:rigidity-cs-bound}
\int_M\E_x\Bigl[\Bigl(\frac1t\log\|D_x\phi_{t,\omega}\|\Bigr)^2\Bigr]\dd m(x)
\le\int_M\E_x\bigl[(\log\|D_x\phi_{1,\omega}\|)^2\bigr]\dd m(x)
<\infty,
\end{equation}
the finiteness following from the moment bounds for the derivative flow
\cite{Kunita}. By Lemma~\ref{lem:FK}, for every fixed $x$,
\[
\frac1t\log\|D_x\phi_{t,\omega}\|\longrightarrow\lambda_1^\epsilon
\qquad\text{almost surely as }t\to\infty,\ t\in\mathbb N .
\]
The bound \eqref{eq:rigidity-cs-bound} gives uniform integrability, so
\[
\lim_{\substack{t\to\infty\\ t\in\mathbb N}}
\frac1t\int_M\E_x\log\|D_x\phi_{t,\omega}\|\,\dd m(x)
=\int_M\E_x\Bigl[\lim_{\substack{t\to\infty\\ t\in\mathbb N}}
\frac1t\log\|D_x\phi_{t,\omega}\|\Bigr]\dd m(x)
=\lambda_1^\epsilon,
\]
which proves \eqref{eq:rigidity-expectation}. Letting $t\to\infty$
through the integers in \eqref{eq:rigidity-fiber-bound}, its left-hand side
converges to $\frac{n}{2\epsilon}\lambda_1^\epsilon$ and the error term
$\frac{2\|\varphi_0\|_\infty}{t}$ tends to $0$; hence
\[
\frac{n\lambda_1^\epsilon}{2\epsilon}
\ge\int_M\min_{z\in\mathbb S_xM}
\Bigl[\widetilde{\mathcal L}\varphi_0
+\sum_{k=1}^r\bigl(\widetilde X_k\eta_k-\eta_k^2\bigr)\Bigr]\dd m .
\]
Multiplying by $2\epsilon/n$ and taking the supremum over
$\varphi_0,\eta_1,\ldots,\eta_r$ gives the first inequality of
\textup{(iv)}.

Finally, for fixed test functions, \eqref{eq:lift} gives
\[
\|\widetilde{\mathcal L}\varphi_0-\widetilde X_0\varphi_0\|_\infty
=\frac\epsilon2\Bigl\|\sum_{k=1}^r\widetilde X_k^2\varphi_0\Bigr\|_\infty
\longrightarrow0\qquad(\epsilon\to0).
\]
Since taking the minimum over each fiber is $1$-Lipschitz in the uniform
norm, letting $\epsilon\to0$ and then taking the
supremum over $\varphi_0,\eta_1,\ldots,\eta_r$ yields the second
inequality of \textup{(iv)}. This proves \textup{(iv)} and completes the
proof.
\end{newrevision}
\end{proof}

\begin{remark}\label{rem:constant-meaning}
\begin{enumerate}
\item The bound \eqref{eq:rigidity-main-bound} controls
$\mathcal D_s(X)$ through a square root: it is equivalent to
\[
\mathcal D_s(X)\le\sqrt{2n}\,K_s\left(A_s+\epsilon B_s\right)
\sqrt{\lambda_1^\epsilon/\epsilon}.
\]
No linear control can hold uniformly in $\epsilon$, since for fixed nonzero
ABC amplitudes $\mathcal D_s(X)$ is positive and independent of $\epsilon$,
whereas $\lambda_1^\epsilon/\epsilon\to0$ as $\epsilon\to\infty$.
\item The constants above are not universal functions of the dimension but
operator norms of the Poisson resolvent and of the moment map, fixed by
finitely many derivatives of the data: $c_s$ and $\ell_s$ by the $C^0$,
$C^1$ and $C^m$ norms of the coefficients, $a_m$ and $b_m$ by these norms
and the Poisson-kernel constant $C_{\mathcal R}$ of
Lemma~\ref{lem:rigidity-poisson}, $K_s$ by the positive lower bound and
the $C^s$ norm of $h$, and the factor $2nK_s^2(A_s^2+B_s^2)$ entering
\eqref{eq:rigidity-main-bound}, through
$\|\widetilde X_i\|_{C^j(\SM)}\lesssim\|X_i\|_{C^{j+1}(M)}$, by the same
data. Hence on a $C^\infty$-compact family of divergence-free tuples
satisfying \eqref{eq:rigidity-joint-bracket} at every member,
$\sup K_s^{2}\bigl(A_s^{2}+B_s^{2}\bigr)<\infty$. Coefficient
bounds alone do not bound the inverse operator, so no numerical
minorization constant is claimed; by contrast,
\eqref{eq:nonkilling-lambda} is a numerical bound obtained from an
explicit positive test.
\item The theorem requires neither Killing noise nor
\eqref{eq:effective-gap}. If the hypotheses of Theorem~\ref{thm:main}
hold, its Rayleigh bound \eqref{eq:mainbound} remains available as well,
and the larger of the two lower bounds may be used.
\end{enumerate}
\end{remark}

\subsection{Finite-time contraction certificates}\label{sec:certificates}

The half-density generators are
\begin{equation*}
\mathcal A^{\pm}_{\epsilon}
:=\pm\Bigl(\widetilde X_0+\tfrac12\diver\widetilde X_0\Bigr)
+\frac\epsilon2\sum_{k=1}^{r}
\Bigl(\widetilde X_k+\tfrac12\diver\widetilde X_k\Bigr)^2,
\end{equation*}
so that $\mathcal A^{\pm}_{\epsilon}=\pm D_0+
\frac\epsilon2\sum_{k=1}^{r}D_k^2$. Their exponentials
$P_t^\pm:=e^{t\mathcal A^\pm_\epsilon}$ denote solution operators on
$L^2(\SM,\dd w)$. The following lemma gives the transport formula for $P_t^+$, the
generator and its adjoint, and the smoothing of both operators.

\begin{lemma}
\label{lem:finite-transport}
\rev{Assume \eqref{eq:parabolic}.} For $t\ge0$, the real linear map
\begin{equation}\label{eq:finite-transport-map}
u\longmapsto\E\left[
u\left(\phi_{t,\omega}(x),
\frac{D_x\phi_{t,\omega}z}{|D_x\phi_{t,\omega}z|}\right)
|D_x\phi_{t,\omega}z|^{-n/2}\right],
\end{equation}
extends to a positivity-preserving contraction semigroup
$(P_t^+)_{t\ge0}$ on $L^2(\SM,\dd w)$. Its generator on $C^\infty(\SM)$
and that of its adjoint are given by
\begin{equation}\label{eq:finite-adjoint}
\mathcal A^+_\epsilon=D_0+\frac\epsilon2\sum_{k=1}^rD_k^2,\qquad
(\mathcal A^+_\epsilon)^*
=-D_0+\frac\epsilon2\sum_{k=1}^rD_k^2=\mathcal A^-_\epsilon,\qquad
(P_t^+)^*=P_t^-,
\end{equation}
and for $t>0$
\begin{equation}\label{eq:finite-smoothing}
P_t^\pm\bigl(L^2(\SM)\bigr)\subset C^\infty(\SM),\qquad
P_t^\pm\ \text{is compact on }L^2(\SM).
\end{equation}
\end{lemma}

\begin{proof}
Integrating the Jacobi equation along the flow gives the explicit formula
\[
\operatorname{Jac}\widehat\phi_{t,\omega}
=\exp\Bigl(\int_0^t(\diver\widetilde X_0)(w_s)\dd s
+\sqrt\epsilon\sum_{k=1}^{r}
\int_0^t(\diver\widetilde X_k)(w_s)\circ\dd W_s^k\Bigr).
\]
Using $\diver\widetilde X_k=-n\ip{z}{\nabla X_k(x)z}$ and
\eqref{eq:log-strat},
\begin{equation*}
\begin{aligned}
\mathrm d\log\operatorname{Jac}\widehat\phi_{t,\omega}
&=(\diver\widetilde X_0)(w_t)\dd t
+\sqrt\epsilon\sum_k(\diver\widetilde X_k)(w_t)\circ\dd W_t^k\\
&=-n\Bigl[\langle z_t,\nabla X_0(x_t)z_t\rangle\dd t
+\sqrt\epsilon\sum_k\langle z_t,\nabla X_k(x_t)z_t\rangle
\circ\dd W_t^k\Bigr]\\
&=-n\,\mathrm d\log|D_x\phi_{t,\omega}z|.
\end{aligned}
\end{equation*}
With $|D_x\phi_{0,\omega}z|=|z|=1$ this gives
$\operatorname{Jac}\widehat\phi_{t,\omega}=|D_x\phi_{t,\omega}z|^{-n}$.
By the change of variables $w\mapsto\widehat\phi_{t,\omega}w$, the map
$v\mapsto|D_x\phi_{t,\omega}z|^{-n/2}v\circ\widehat\phi_{t,\omega}$ is an
$L^2$ isometry, in accordance with
Lemma~\ref{lem:prelim-half-density}:
\begin{equation}\label{eq:finite-isometry}
\int_{\SM}|v\circ\widehat\phi_{t,\omega}|^2
|D_x\phi_{t,\omega}z|^{-n}\dd w=\|v\|_2^2.
\end{equation}
Thus \eqref{eq:finite-transport-map} reads
\begin{equation}\label{eq:finite-transport-formula}
P_t^+v=\E\Bigl[|D_x\phi_{t,\omega}z|^{-n/2}
v\circ\widehat\phi_{t,\omega}\Bigr],\qquad
\|P_t^+v\|_2\le\|v\|_2,\qquad
|P_t^+v|\le P_t^+|v|.
\end{equation}
The flow rule and independent increments yield $P_{s+t}^+=P_s^+P_t^+$.
Since $\widehat\phi_{t,\omega}\to\operatorname{id}$ and
$|D_x\phi_{t,\omega}z|\to1$ almost surely, the integrands in
\eqref{eq:finite-transport-map} converge to $v$ almost surely for
$v\in C^\infty$, and by \eqref{eq:finite-isometry} their differences
from $v$ have $L^2$ norms bounded by $2\|v\|_2$. Dominated convergence
then gives $\|P_t^+v-v\|_2\to0$ for $v\in C^\infty$.
For general $v\in L^2$ take $v_k\in C^\infty$ with
$\|v-v_k\|_2\le\delta$; by contractivity,
\[
\|P_t^+v-v\|_2
\le\|P_t^+(v-v_k)\|_2+\|P_t^+v_k-v_k\|_2+\|v_k-v\|_2
\le2\delta+\|P_t^+v_k-v_k\|_2,
\]
so letting $t\to0$ and then $\delta\to0$ extends the limit to
$L^2$. Together with the semigroup law, the contraction and the positivity,
this completes the construction of $P_t^+$.

By It\^o's formula and $D_k^*=-D_k$ from
\eqref{eq:prelim-half-density},
\[
\mathcal A^+_\epsilon=D_0+\frac\epsilon2\sum_{k=1}^rD_k^2,\qquad
(\mathcal A^+_\epsilon)^*
=D_0^*+\frac\epsilon2\sum_{k=1}^r(D_k^2)^*
=-D_0+\frac\epsilon2\sum_{k=1}^rD_k^2=\mathcal A^-_\epsilon,
\]
so that $(P_t^+)^*=e^{t(\mathcal A^+_\epsilon)^*}=P_t^-$, where
\begin{equation}\label{eq:finite-adjoint-formula}
P_t^-v=\E\Bigl[|D_x\phi_{t,\omega}^{-1}z|^{-n/2}
v\circ\widehat\phi_{t,\omega}^{-1}\Bigr].
\end{equation}
To read off the first-order part, we put every derivative on the left.
Since $\frac12\diver\widetilde X_k$ is a multiplication operator and does
not commute with $\widetilde X_k$,
\[
D_k^2=\Bigl(\widetilde X_k+\tfrac12\diver\widetilde X_k\Bigr)^2
=\widetilde X_k^2+(\diver\widetilde X_k)\widetilde X_k
+\widetilde X_k\bigl(\tfrac12\diver\widetilde X_k\bigr)
+\tfrac14(\diver\widetilde X_k)^2 .
\]
so substituting into $\mathcal A^+_\epsilon=D_0+\frac\epsilon2\sum_kD_k^2$
gives
\begin{align*}
\mathcal A^+_\epsilon
={}&\widetilde X_0+
\frac\epsilon2\sum_k\widetilde X_k^2+
\frac\epsilon2\sum_k
(\diver\widetilde X_k)\widetilde X_k\\
&+\frac12\diver\widetilde X_0+
\frac\epsilon4\sum_k\widetilde X_k(\diver\widetilde X_k)+
\frac\epsilon8\sum_k(\diver\widetilde X_k)^2,
\end{align*}
whose second line is of order zero. The first-order part of either evolution
differs from $\pm\widetilde X_0$ by a $C^\infty(\SM)$-linear combination of
the noise fields, so \eqref{eq:parabolic} gives its bracket module $T_w\SM$
and $\partial_t-\mathcal A^\pm_\epsilon$ is hypoelliptic by
H\"ormander's theorem \cite[Theorem~1.1]{Hormander}.
The moment bounds on $D_x\phi_{t,\omega}$ allow differentiating under the
expectation, so $(\partial_t-\mathcal A^\pm_\epsilon)P_t^\pm v=0$ for
$v\in C^\infty$; for $v\in L^2$ the same identity holds in $\mathcal D'$,
since $v_j\to v$ in $L^2$ implies $P_t^\pm v_j\to P_t^\pm v$ in
$L^2_{\mathrm{loc}}((0,\infty)\times\SM)$ by contractivity. Hence
$P_t^\pm v\in C^\infty$ for $t>0$, and by the closed graph and Rellich
theorems
\[
P_t^\pm:L^2\longrightarrow C^\infty
\ \text{continuous},\qquad
P_t^\pm:L^2\longrightarrow H^s\Subset L^2
\ \text{compact}\quad(s>0),
\]
which is \eqref{eq:finite-smoothing}.
\end{proof}

We now pass from the drift-uniform bounds of
Section~\ref{sec:geometry} to bounds at a prescribed time $t>0$, stated
for a fixed drift $X_0$ with no claim of uniformity in it. By
Lemma~\ref{lem:finite-transport} the test functions below may be taken
smooth; the next theorem is devoted to an explicit bound on
$\lambda_1^\epsilon$ at
every $t>0$ and to the characterization of its strict positivity by the strict
contraction, at a single time, of a single positive function.

\begin{theorem}
\label{thm:finite-certificate}
Under \rev{\eqref{eq:parabolic}} and \eqref{eq:finite-stationarity},
whether or not the assertions below hold, for every $t>0$,
\begin{equation}\label{eq:finite-affinity-bound}
\lambda_1^\epsilon\ge -\frac{2}{nt}\log\Biggl[
\sup_{\substack{u\in C^\infty(\SM;\mathbb R)\\
\int_{\SM}u^2\dd w=1}}\,
\E\int_{\SM}
u(w)u(w_t)\,
|D_x\phi_{t,\omega}z|^{-n/2}\dd w
\Biggr],
\end{equation}
where the quantity inside the logarithm lies in $(0,1]$, and, for every
smooth $u>0$ and every $t>0$,
\begin{equation}\label{eq:finite-test-bound}
\lambda_1^\epsilon\ge-\frac{2}{nt}\log\left[
\max_{w\in\SM}
\frac{\left[\exp\!\left(t\mathcal A^{+}_{\epsilon}\right)u\right](w)
+\left[\exp\!\left(t\mathcal A^{-}_{\epsilon}\right)u\right](w)}{2u(w)}
\right].
\end{equation}
The following assertions are equivalent:
\begin{enumerate}
\item The fields $X_0,\ldots,X_r$ admit no common smooth Riemannian metric
for which they are all Killing.
\item The supremum in \eqref{eq:finite-affinity-bound} is strictly less
than one for every $t>0$.
\item There are $t>0$ and a smooth $u>0$ such that
\begin{equation*}
\exp\!\left(t\mathcal A^{+}_{\epsilon}\right)u
+\exp\!\left(t\mathcal A^{-}_{\epsilon}\right)u<2u
\end{equation*}
everywhere on $\SM$.
\item $\lambda_1^\epsilon>0$.
\end{enumerate}
\end{theorem}

\begin{proof}
By the Fisher identity \eqref{eq:FIidentity} of
Lemma~\ref{lem:FI},
\[
\lambda_1^\epsilon
=\frac{2\epsilon}{n}\sum_k\|D_k\sqrt{f^\epsilon}\|_2^2
\ge\frac{2\epsilon}{n}
\inf_{\substack{v\in C^\infty(\SM;\mathbb R)\\\|v\|_2=1}}
\sum_k\|D_kv\|_2^2.
\]

\emph{Step 1.} Suppose that $\|P_T^+\|=1$
for some $T>0$ and let $u$ be a maximizer, so that
$\|u\|_2=\|P_T^+u\|_2=1$. By \eqref{eq:finite-smoothing}, $P_T^+$ is
compact, and the positivity of $P_T^+$ gives $|P_T^+v|\le P_T^+|v|$. Hence
\[
1=\|P_T^+u\|_2\le\bigl\|P_T^+|u|\bigr\|_2\le\|u\|_2=1,
\]
so both inequalities are equalities: $|u|$ is also a maximizer, and $u\ge0$
may be assumed.

Put
$v_s:=P_s^+u$ for $0\le s\le T$. By the semigroup law
$P_T^+u=P_{T-s}^+v_s$, so by contractivity
\[
\|u\|_2\ge\|v_s\|_2\ge\|P_T^+u\|_2=\|u\|_2 ,
\]
that is, $\|v_s\|_2=1$ for $0\le s\le T$. Since $v_s$ is smooth for
$s>0$ by \eqref{eq:finite-smoothing}, it solves
$\partial_sv_s=\mathcal A^+_\epsilon v_s$. Expanding
$\mathcal A^+_\epsilon=D_0+\frac{\epsilon}{2}\sum_{k=1}^{r}D_k^2$ gives
\[
\frac{\mathrm d}{\mathrm ds}\|v_s\|_2^2
=2\langle v_s,\partial_sv_s\rangle
=2\langle v_s,\mathcal A^+_\epsilon v_s\rangle
=2\langle v_s,D_0v_s\rangle
+\epsilon\sum_{k=1}^{r}\langle v_s,D_k^2v_s\rangle .
\]
By \eqref{eq:finite-adjoint}, $D_0^*=-D_0$ and $D_k^*=-D_k$, hence
$\langle v_s,D_0v_s\rangle=0$ and
$\langle v_s,D_k^2v_s\rangle=\langle D_k^*v_s,D_kv_s\rangle=-\|D_kv_s\|_2^2$,
so
\begin{equation*}
\frac{\mathrm d}{\mathrm ds}\|v_s\|_2^2
=-\epsilon\sum_{k=1}^{r}\|D_kv_s\|_2^2.
\end{equation*}
The left side vanishes for $0<s<T$, and the right side is a sum of
nonnegative terms, so $D_kv_s=0$ there. With $D_k^2v_s=0$ only the drift
remains: $\partial_sv_s=D_0v_s$.

The coefficient fields being time-independent, $D_Y$ commutes with
$\partial_s$; differentiating $D_Yv_s=0$ in $s$ and then using the drift
equation $\partial_sv_s=D_0v_s$ yields, by \eqref{eq:prelim-half-density},
\begin{equation*}
0=\partial_s(D_Yv_s)=D_Y(D_0v_s)
=D_0(D_Yv_s)+D_{[Y,\widetilde X_0]}v_s
=D_{[Y,\widetilde X_0]}v_s.
\end{equation*}
Here and below $Z$ denotes an arbitrary smooth vector field on $\SM$, and
$D_Z:=Z+\tfrac12\diver Z$ as in \eqref{eq:prelim-half-density}. The first
identity in \eqref{eq:prelim-half-density} gives $D_{[Y,Z]}v_s=0$
whenever $D_Yv_s=D_Zv_s=0$. Hence the fields $Z$ with $D_Zv_s=0$ are
closed under $Z\mapsto[Z,\widetilde X_0]$ and under brackets, and
iteration yields $D_Zv_s=0$ for every noise-containing bracket $Z$.

By \eqref{eq:parabolic} such brackets span $T_w\SM$ at every $w$; let
$Z_1,\ldots,Z_m$ be a local frame chosen among them. Since
$D_{Z_j}=Z_j+\tfrac12\diver Z_j$ and $D_{Z_j}v_s=0$,
\[
Z_jv_s=-\tfrac12(\diver Z_j)v_s ,
\]
so each $Z_j$ acts on $v_s$ by multiplication. Along a curve
$\dot\gamma=\sum_ja_jZ_j(\gamma)$ the function
$y(\tau):=v_s(\gamma(\tau))$ therefore solves a scalar linear ordinary
differential equation,
\[
\dot y(\tau)
=-\tfrac12\Bigl(\sum_{j=1}^{m}a_j(\tau)(\diver Z_j)(\gamma(\tau))\Bigr)y(\tau),
\]
hence
\[
y(\tau)
=y(0)\exp\Bigl(-\tfrac12\int_0^\tau\sum_{j=1}^{m}a_j(t)(\diver Z_j)(\gamma(t))\dd t\Bigr),
\]
and a zero of $v_s$ can
neither appear nor disappear along $\gamma$. Since $v_s\ge0$ and
$\|v_s\|_2=1$, $v_s$ is positive somewhere, and every point can be joined
to that one by a piecewise curve of this kind; hence $v_s>0$.

Positivity makes the quotient defined, and
$Z_jv_s=-\tfrac12(\diver Z_j)v_s$ together with the same identity for
$v_r$ gives, for $j=1,\ldots,m$ and $0<r,s<T$,
\[
Z_j\!\left(\frac{v_s}{v_r}\right)
=\frac{Z_jv_s}{v_r}-v_s\,\frac{Z_jv_r}{v_r^{2}}
=0 .
\]
Since the frame spans $T_w\SM$ and $\SM$ is connected, $v_s=v_r$ for all
$0<r,s<T$, so on that interval the family consists of a single smooth
function; denote it by $u$, so that $u=\lim_{s\to0}v_s$ in $L^2$ by strong
continuity. From $D_kv_s=0$ $(1\le k\le r)$, the drift equation
$D_0v_s=\partial_sv_s=0$, positivity, and $\|v_s\|_2=1$ we then get
\begin{equation*}
D_ku=0\quad(k=0,\ldots,r),\qquad u>0,\qquad
\int_{\SM}u^2\dd w=1.
\end{equation*}
By \eqref{eq:prelim-half-density},
$D_ku=0$ gives
\[
\widetilde X_k^*(u^2)=-2uD_ku=0 ,
\]
so $u^2\dd w$ is invariant under all lifted flows. We now produce the
common invariant metric of assertion~\textup{(i)} of
Theorem~\ref{thm:main} from this measure, using the second-moment
construction \eqref{eq:rigidity-moment-definition}. Put
\[
g:=\mathcal G(u^2),
\qquad\text{that is}\qquad
N_{u^2}(x)=\bigl\langle z\otimes z\,(u^2)^{1+2/n}\bigr\rangle_x,
\quad
g=(\det{}_{g_0}N_{u^2})^{1/n}N_{u^2}^{-1},
\]
in the notation of \eqref{eq:rigidity-moment-definition}. By
\eqref{eq:rigidity-moment-naturality} the map $\mathcal G$ commutes with
pushforward by diffeomorphisms preserving $\mathrm{vol}_{g_0}$, so the
invariance of $u^2\dd w$ makes $g$ invariant as well:
\[
g>0,\qquad \mathcal L_{X_k}g=0\quad(k=0,\ldots,r),
\]
positive definite because $u>0$ makes the moment nondegenerate.

Conversely, suppose that a common invariant metric exists, and let
$\mu=u^2\dd w$, with $u>0$ and $\|u\|_2=1$, be its normalized invariant
unit-tangent measure; fix $t>0$ and write $\Phi:=\widehat\phi_{t,\omega}$.
Invariance of $\mu$ under $\Phi$ means
$\int_{\SM}h\dd\mu=\int_{\SM}h\circ\Phi\dd\mu$ for every test function
$h$. Replacing $h$ by $h\circ\Phi^{-1}$, so that
$(h\circ\Phi^{-1})\circ\Phi=h$ restores the original test function on the
right, gives
\[
\int_{\SM}\bigl(h\circ\Phi^{-1}\bigr)u^2\dd w
=\int_{\SM}h\,u^2\dd w .
\]
Under the substitution $w=\Phi(w')$, whose Jacobian is
$|D_x\phi_{t,\omega}z|^{-n}$, both sides become integrals in the same
variable:
\[
\int_{\SM}h\,u^2\dd w
=\int_{\SM}h\,\bigl(u\circ\Phi\bigr)^2
|D_x\phi_{t,\omega}z|^{-n}\dd w
\qquad\text{for every } h .
\]
Comparing densities,
$\bigl(u\circ\Phi\bigr)^2|D_x\phi_{t,\omega}z|^{-n}=u^2$; both factors on
the left are positive, so
$|D_x\phi_{t,\omega}z|^{-n/2}u\circ\Phi=u$ for almost every $\omega$.
Substituting this into \eqref{eq:finite-transport-formula} gives
\[
P_t^+u=\E\Bigl[|D_x\phi_{t,\omega}z|^{-n/2}u\circ\Phi\Bigr]=u ,
\]
so $\|P_t^+\|\ge1$, while the contractivity in
\eqref{eq:finite-transport-formula} gives $\|P_t^+\|\le1$; hence
$\|P_t^+\|=1$ for every $t>0$.

\emph{Step 2.} Taking expectations in \eqref{eq:log-ito} kills the
martingale, and Fubini applies because $Q$ is bounded. Writing
$w_s=\widehat\phi_{s,\omega}w$, the weighted average over $w$ satisfies
\begin{align}\label{eq:finite-mean-growth}
\E\int_{\SM}f^\epsilon(w)\log|D_x\phi_{t,\omega}z|\dd w
&=\int_0^t\E\int_{\SM}f^\epsilon(w)\,Q(w_s)\dd w\dd s\notag\\
&=\int_0^t\int_{\SM}Qf^\epsilon\dd w\dd s
=t\int_{\SM}Qf^\epsilon\dd w=t\lambda_1^\epsilon,
\end{align}
where the second equality uses that $w_s$ has law $f^\epsilon\dd w$
whenever $w$ does, by stationarity \eqref{eq:finite-stationarity}, and
the last one is \eqref{eq:FK}. The same identity at time $t$ replaces the
terminal density by the initial one,
\begin{equation}\label{eq:finite-mixing}
\E\int_{\SM}f^\epsilon(w)\log f^\epsilon(w_t)\dd w
=\int_{\SM}f^\epsilon\log f^\epsilon\dd w,
\end{equation}
and by the change of variables $w\mapsto\widehat\phi_{t,\omega}w$, whose
Jacobian is $|D_x\phi_{t,\omega}z|^{-n}$,
\begin{equation}\label{eq:finite-normalization}
\int_{\SM}f^\epsilon(w_t)|D_x\phi_{t,\omega}z|^{-n}\dd w
=\int_{\SM}f^\epsilon\dd w=1,
\end{equation}
so, by \eqref{eq:finite-normalization},
$f^\epsilon(w_t)|D_x\phi_{t,\omega}z|^{-n}\dd w$ is a probability density
for almost every $\omega$. Splitting the logarithm and using
\eqref{eq:finite-mean-growth} and \eqref{eq:finite-mixing}, the first and
the last term cancel; hence
\begin{align}\label{eq:finite-entropy-identity}
\E\int_{\SM}f^\epsilon\log
\frac{f^\epsilon|D_x\phi_{t,\omega}z|^{n}}{f^\epsilon(w_t)}\dd w
&=\E\int_{\SM}f^\epsilon\log f^\epsilon\dd w
+n\,\E\int_{\SM}f^\epsilon\log|D_x\phi_{t,\omega}z|\dd w\notag\\
&\qquad
-\E\int_{\SM}f^\epsilon\log f^\epsilon(w_t)\dd w\notag\\
&=\int_{\SM}f^\epsilon\log f^\epsilon\dd w+nt\lambda_1^\epsilon
-\int_{\SM}f^\epsilon\log f^\epsilon\dd w\notag\\
&=nt\lambda_1^\epsilon.
\end{align}
By \eqref{eq:finite-normalization}, the ratio in \eqref{eq:finite-entropy-identity}
is the density of $f^\epsilon\dd w$ with respect to the random probability
density $f^\epsilon(w_t)|D_x\phi_{t,\omega}z|^{-n}$.
The expectations above are finite:
\[
\|\log f^\epsilon\|_\infty<\infty,\qquad
n\,\E\int_{\SM}f^\epsilon
\bigl|\log|D_x\phi_{t,\omega}z|\bigr|\dd w
\le C(t+\sqrt t)<\infty.
\]
Applying Jensen's inequality for $-\log$ twice, in $w$ with weight
$f^\epsilon\dd w$ and in $\omega$ with weight $\E$, and rewriting
the logarithm via $-2\log\sqrt{1/X}=\log X$,
\eqref{eq:finite-entropy-identity} gives
\begin{align}\label{eq:finite-jensen}
nt\lambda_1^\epsilon
&=-2\E\int_{\SM}f^\epsilon
\log\sqrt{\frac{f^\epsilon(w_t)}{f^\epsilon|D_x\phi_{t,\omega}z|^{n}}}\dd w\notag\\
&\ge-2\E\log\int_{\SM}\sqrt{\frac{f^\epsilon f^\epsilon(w_t)}
{|D_x\phi_{t,\omega}z|^{n}}}\dd w\notag\\
&\ge-2\log\left[
\E\int_{\SM}\sqrt{\frac{f^\epsilon f^\epsilon(w_t)}
{|D_x\phi_{t,\omega}z|^{n}}}\dd w\right]
=-2\log\langle\sqrt{f^\epsilon},P_t^+\sqrt{f^\epsilon}\rangle,
\end{align}
the last equality using \eqref{eq:finite-transport-formula} and Fubini.
Note that
\begin{equation}\label{eq:finite-beta}
0<\langle1,P_t^+1\rangle\le
\sup_{\|v\|_2=1}\langle v,P_t^+v\rangle\le\|P_t^+\|\le1.
\end{equation}
Since $\sqrt{f^\epsilon}$ is a unit vector, \eqref{eq:finite-jensen} and
\eqref{eq:finite-beta} prove \eqref{eq:finite-affinity-bound}.

For $u>0$ and real $v$ write $u_t:=u\circ\widehat\phi_{t,\omega}$ and
$v_t:=v\circ\widehat\phi_{t,\omega}$. The Jacobian of
$\widehat\phi_{t,\omega}$ relative to $\dd w$ is
$\lvert D_x\phi_{t,\omega}z\rvert^{-n}$, so by
\eqref{eq:finite-transport-formula}
$P_t^+\varphi=\E[\lvert D_x\phi_{t,\omega}z\rvert^{-n/2}
\varphi\circ\widehat\phi_{t,\omega}]$. The weighted
arithmetic--geometric inequality reads
\begin{equation}\label{eq:finite-weighted-amgm}
2|vv_t|\le\frac{u_t}{u}v^2+\frac{u}{u_t}v_t^2.
\end{equation}
The first term needs no change of
variables:
\[
\E\int_{\SM}\lvert D_x\phi_{t,\omega}z\rvert^{-n/2}
\frac{u_t}{u}v^2\dd w
=\int_{\SM}\frac{v^2}{u}\,
\E[\lvert D_x\phi_{t,\omega}z\rvert^{-n/2}u_t]\dd w
=\int_{\SM}\frac{v^2}{u}P_t^+u\dd w ,
\]
because $v^2/u$ does not depend on $\omega$.

The second term needs the substitution $w'=\widehat\phi_{t,\omega}w$, for
which $\dd w'=\lvert D_x\phi_{t,\omega}z\rvert^{-n}\dd w$ and
$\lvert D_{x'}\phi_{t,\omega}^{-1}z'\rvert=\lvert D_x\phi_{t,\omega}z\rvert^{-1}$:
\begin{align*}
\E\int_{\SM}\lvert D_x\phi_{t,\omega}z\rvert^{-n/2}
\frac{u}{u_t}v_t^2\dd w
&=\int_{\SM}\frac{v^2}{u}(w')\,
\E\Bigl[\lvert D_{x'}\phi_{t,\omega}^{-1}z'\rvert^{-n/2}
u\bigl(\widehat\phi_{t,\omega}^{-1}w'\bigr)\Bigr]\dd w'\\
&=\int_{\SM}\frac{v^2}{u}P_t^-u\dd w',
\end{align*}
where the inner expectation is $P_t^-u(w')$, with $P_t^-=(P_t^+)^*$ as in
\eqref{eq:finite-adjoint} and the explicit formula
\eqref{eq:finite-adjoint-formula}. Since $\lvert D_x\phi_{t,\omega}z\rvert^{-n/2}>0$,
\eqref{eq:finite-weighted-amgm} applied pointwise in $w$ and
$\omega$ gives
\begin{align*}
\langle v,P_t^+v\rangle
&=\E\int_{\SM}\lvert D_x\phi_{t,\omega}z\rvert^{-n/2}vv_t\dd w
\le\frac12\E\int_{\SM}\lvert D_x\phi_{t,\omega}z\rvert^{-n/2}
\Bigl(\frac{u_t}{u}v^2+\frac{u}{u_t}v_t^2\Bigr)\dd w\\
&=\frac12\int_{\SM}\frac{v^2}{u}(P_t^+u+P_t^-u)\dd w
\le\frac{\|v\|_2^2}{2}\max_{\SM}\frac{P_t^+u+P_t^-u}{u}.
\end{align*}
Taking the supremum over unit $v$,
\[
\sup_{\|v\|_2=1}\langle v,P_t^+v\rangle
\le\max_{\SM}\frac{P_t^+u+P_t^-u}{2u} ,
\]
and with \eqref{eq:finite-jensen},
\begin{align*}
nt\lambda_1^\epsilon
&\ge-2\log\langle\sqrt{f^\epsilon},P_t^+\sqrt{f^\epsilon}\rangle\\
&\ge-2\log\sup_{\|v\|_2=1}\langle v,P_t^+v\rangle
\ge-2\log\max_{\SM}\frac{P_t^+u+P_t^-u}{2u},
\end{align*}
which is \eqref{eq:finite-test-bound}.

\emph{Step 3.} Assume that no common metric
exists and fix $t>0$; we build $u>0$ with $P_t^+u+P_t^-u<2u$. By
$(P_t^+)^*=P_t^-$ in \eqref{eq:finite-adjoint}, by the positivity of
$P_t^\pm$, and by $\|P_t^+\|<1$ from Step 1,
\begin{equation*}
\Bigl(\frac{P_t^++P_t^-}{2}\Bigr)^{*}=\frac{P_t^++P_t^-}{2},
\qquad
\Bigl\|\frac{P_t^++P_t^-}{2}\Bigr\|\le\|P_t^+\|<1.
\end{equation*}
Since the norm is less than
one, the Neumann series converges in $L^2$:
\begin{equation}\label{eq:finite-neumann-series}
u:=\sum_{j=0}^{\infty}\Bigl(\frac{P_t^++P_t^-}{2}\Bigr)^{j}1
=\Bigl(I-\frac{P_t^++P_t^-}{2}\Bigr)^{-1}1
\quad\Longrightarrow\quad
u=1+\frac{P_t^+u+P_t^-u}{2}.
\end{equation}
Every partial sum in \eqref{eq:finite-neumann-series} is nonnegative, so
$u\ge0$, and then $u\ge1$ by positivity. By
\eqref{eq:finite-smoothing}, $u\in C^\infty$. Then
\[
0<\frac{P_t^+u+P_t^-u}{2u}=1-\frac1u\le1-\frac1{\max_{\SM}u}<1 ,
\]
that is, $P_t^+u+P_t^-u<2u$ for this $t$.

By the Schur estimate applied to the unit vector
$\sqrt{f^\epsilon}$,
\begin{align}
\langle\sqrt{f^\epsilon},P_t^+\sqrt{f^\epsilon}\rangle
&\le\int_{\SM}f^\epsilon\,\frac{P_t^+u+P_t^-u}{2u}\dd w\notag\\
&\le\int_{\SM}f^\epsilon(x,z)
\max_{\zeta\in\mathbb S_xM}\frac{P_t^+u+P_t^-u}{2u}\dd w\notag\\
&=\int_{\SM}\max_{\zeta\in\mathbb S_xM}\frac{P_t^+u+P_t^-u}{2u}\dd w,
\label{eq:finite-fiber-bound}
\end{align}
the last equality because $\varrho\equiv1$. Since
$(P_t^+u+P_t^-u)/(2u)$ is smooth and positive, the fiber maximum lies in
$C(M)$; by \eqref{eq:finite-jensen}, if
\eqref{eq:finite-fiber-bound} is less than one, then
$\lambda_1^\epsilon>0$.

\emph{Step 5.} Fix $t>0$.

\emph{\textup{(i)} implies \textup{(ii)} and \textup{(iii)}.} Under
\textup{(i)}, Step 1 gives $\|P_t^+\|<1$, so by \eqref{eq:finite-beta} the
supremum in \eqref{eq:finite-affinity-bound} is less than one for every $t>0$,
which is \textup{(ii)}; and Step 3 supplies a smooth $u>0$ with
$P_t^+u+P_t^-u<2u$, which is \textup{(iii)}.

\emph{\textup{(ii)} or \textup{(iii)} implies \textup{(iv)}.} Under
\textup{(ii)} the quantity inside the logarithm in
\eqref{eq:finite-affinity-bound} is less than one; under \textup{(iii)} the
same holds for \eqref{eq:finite-test-bound}. In either case the logarithm is
negative, so $\lambda_1^\epsilon>0$, which is \textup{(iv)}.

\emph{Failure of \textup{(i)} excludes \textup{(iv)}.} Suppose that the fields
admit a common invariant metric $g$, and let $C<\infty$ bound its distortion
from the reference metric. Since $g$ is invariant, $D_x\phi_{t,\omega}$ is a
$g$-isometry, and
\begin{equation*}
C^{-1}|v|\le|v|_g\le C|v|,\qquad
|D_x\phi_{t,\omega}v|_g=|v|_g
\quad\Longrightarrow\quad
C^{-2}|v|\le|D_x\phi_{t,\omega}v|\le C^{2}|v|.
\end{equation*}
Hence $\bigl|\log|D_x\phi_{t,\omega}z|\bigr|\le2\log C$ for every $t>0$, so
$\lambda_1^\epsilon=0$: \textup{(iv)} fails, which is
\textup{(iv)}$\Rightarrow$\textup{(i)}.

The three paragraphs give
\[
\textup{(i)}\Longrightarrow\textup{(ii)}\Longrightarrow\textup{(iv)}
\Longrightarrow\textup{(i)},
\qquad
\textup{(i)}\Longrightarrow\textup{(iii)}\Longrightarrow\textup{(iv)},
\]
so \textup{(i)}, \textup{(ii)}, \textup{(iii)}, and \textup{(iv)} are
equivalent.
\end{proof}

\subsection{An averaged-drift positivity criterion}\label{sec:effective}

Throughout this subsection the noise fields $X_1,\ldots,X_r$ are
Killing for the reference metric. Then $\diver\widetilde X_k=0$ for
$k\ge1$, so the noise flows are isometries and their closure $G$ in
\eqref{eq:noise-group} is compact.

The first lemma defines the average over $G$ and identifies it with the
orthogonal projection onto the common noise-invariant subspace; it also
records the properties of this projection that are used below.

\begin{lemma}
\label{lem:effective-noise-average}
For every $u\in L^2(\SM,\dd w)$ the limit
\begin{equation}\label{eq:effective-projection}
\Nav u:=\lim_{s\to\infty}
\exp\!\left(\frac{s}{2}\sum_{k=1}^{r}\widetilde X_k^2\right)u,
\end{equation}
exists in $L^2$, and $\Nav$ has the following properties.
\begin{enumerate}[label=\textup{(\roman*)}]
\item $\Nav$ is the orthogonal projection onto the common
noise-invariant subspace $\bigcap_{k=1}^{r}\ker\widetilde X_k$, where each
kernel is taken in the distributional sense, equivalently as invariance
under the corresponding noise flow.
\item If $G$ is the compact closure of the group generated by the noise
flows, then $\Nav$ is the Haar average over $G$, that is,
\begin{equation}\label{eq:effective-haar-average}
\Nav u=\int_Gu\circ\psi\,\dd\psi.
\end{equation}
\item $\Nav1=1$, $\Nav u\ge0$ whenever $u\ge0$, and
$\Nav\bigl(C^\infty(\SM)\bigr)\subset C^\infty(\SM)$.
\item For smooth $u$ and $k\ge1$,
\[
\Nav\widetilde X_ku=0,
\qquad
\int_{\SM}g^2\phi\dd w=\int_{\SM}g^2\Nav\phi\dd w
\quad(g=\Nav g\in L^2,\ \phi\in L^\infty),
\]
and $\Nav$ satisfies the conditional Cauchy--Schwarz inequality
\begin{equation}\label{eq:effective-conditional-cs}
|\Nav(uv)|^2\le\Nav(u^2)\,\Nav(v^2),\qquad u,v\in L^\infty.
\end{equation}
\end{enumerate}
\end{lemma}

\begin{proof}
\rev{The group $G$ defined in \eqref{eq:noise-group} is a compact
subgroup of $\operatorname{Isom}(M,g_0)$ by the Myers--Steenrod
theorem \cite{MyersSteenrod}.}
It acts smoothly on $\SM$; write $\psi w$ for the image of $w$
under $\psi$ and let $\dd\psi$ be the normalized Haar measure of $G$. The
average
\[
\Nav_Gu:=\int_Gu\circ\psi\,\dd\psi
\]
is the orthogonal projection onto
$\operatorname{Ran}\Nav_G=\{u:u\circ\psi=u\ \text{for all }\psi\in G\}$:
an invariant $u$ is fixed by the average, and
$\Nav_Gu\circ\psi_0=\Nav_Gu$ for every $\psi_0\in G$ by invariance of $\dd\psi$.
Hence $\Nav_G^2=\Nav_G=\Nav_G^*$.

To identify $\Nav$ with $\Nav_G$, consider the closed form
\[
b(u)=\frac12\sum_{k=1}^{r}\|\widetilde X_ku\|_2^2 .
\]
The associated operator $B=-\frac12\sum_{k=1}^{r}\widetilde X_k^2$ obeys
$b(u)=\langle u,Bu\rangle$, because $\widetilde X_k^*=-\widetilde X_k$ by
\eqref{eq:prelim-half-density} and $\diver\widetilde X_k=0$ give
\begin{equation}\label{eq:effective-form-identity}
\langle u,Bu\rangle
=-\frac12\sum_{k=1}^{r}\langle u,\widetilde X_k^2u\rangle
=-\frac12\sum_{k=1}^{r}\langle\widetilde X_k^*u,\widetilde X_ku\rangle
=\frac12\sum_{k=1}^{r}\|\widetilde X_ku\|_2^2\ \ge0.
\end{equation}
Thus $B$ is nonnegative and self-adjoint, and since the right side of
\eqref{eq:effective-form-identity} is a sum of nonnegative terms,
\[
Bu=0
\iff\widetilde X_ku=0\quad(k=1,\ldots,r),
\]
that is, $\ker B=\bigcap_{k=1}^{r}\ker\widetilde X_k$. Differentiating
along the complete noise flows of \eqref{eq:lifted-flow},
\[
\frac{\mathrm d}{\mathrm dt}\,
u\circ\exp\bigl(t\widetilde X_k\bigr)
=(\widetilde X_ku)\circ\exp\bigl(t\widetilde X_k\bigr)=0 ,
\]
so $\widetilde X_ku=0$ makes $u$ invariant under the whole flow, and hence
under $G$ by \eqref{eq:noise-group}. Therefore
\begin{equation}\label{eq:effective-kernel}
\ker B=\bigcap_{k=1}^{r}\ker\widetilde X_k=\operatorname{Ran}\Nav_G.
\end{equation}
With spectral measure $E_B$ of the nonnegative self-adjoint $B$,
\[
\Nav u=\lim_{s\to\infty}e^{-sB}u=E_B(\{0\})u=\Nav_Gu ,
\]
because $e^{-s\lambda}\to0$ for $\lambda>0$ while $e^{-sB}$ acts as the
identity on $\ker B=\operatorname{Ran}\Nav_G$ by
\eqref{eq:effective-kernel}, and because
$e^{-sB}=\exp\bigl(\frac s2\sum_{k=1}^{r}\widetilde X_k^2\bigr)$ is the
operator in \eqref{eq:effective-projection}. This proves \textup{(i)},
and \textup{(ii)} with it, since $\Nav_G$ is by construction the Haar
average over $G$.

Property \textup{(iii)} follows from the identification $\Nav=\Nav_G$ and
$\int_G\dd\psi=1$: a constant integrand gives $\Nav1=1$, a nonnegative one
gives $\Nav u\ge0$, and differentiating under the integral sign is
justified because $G$ is compact and acts smoothly,
\[
\Nav1=1,\qquad
u\ge0\ \Longrightarrow\ \Nav u\ge0,\qquad
\Nav\bigl(C^\infty(\SM)\bigr)\subset C^\infty(\SM).
\]

For \textup{(iv)}, the average $\Nav_Gu$ is invariant under the noise
flows of \eqref{eq:lifted-flow}: with $g'=g\exp(t\widetilde X_k)$ and
invariance of $\dd\psi$,
\[
\Nav\bigl(u\circ\exp(t\widetilde X_k)\bigr)(w)
=\int_Gu\bigl(\exp(t\widetilde X_k)\psi w\bigr)\dd\psi
=\int_Gu\circ\psi'\dd\psi'=\Nav u(w),
\]
so the left side is constant in $t$, and differentiation at $t=0$ gives
$\Nav\widetilde X_ku=0$. Next, $\Nav$ preserves integrals because
$\Nav^*=\Nav$ and $\Nav1=1$,
\begin{equation}\label{eq:effective-integral-preserving}
\int_{\SM}\Nav h\dd w=\langle\Nav h,1\rangle
=\langle h,\Nav1\rangle=\int_{\SM}h\dd w,
\end{equation}
and an invariant $g=\Nav g$ may be taken out of the average,
\begin{equation}\label{eq:effective-invariant-module}
\Nav(g\phi)(w)=\int_Gg(\psi w)\phi(\psi w)\dd\psi
=g(w)\int_G\phi(\psi w)\dd\psi=g(w)\,\Nav\phi(w).
\end{equation}
Together, with $h=g^2\phi$, \eqref{eq:effective-integral-preserving} and
\eqref{eq:effective-invariant-module} give
\begin{equation}\label{eq:effective-invariant-test}
\int_{\SM}g^2\phi\dd w
=\int_{\SM}\Nav(g^2\phi)\dd w
=\int_{\SM}g^2\Nav\phi\dd w.
\end{equation}
Finally, at each $w$ the measure $\dd\psi$ is a probability measure, so
Cauchy--Schwarz gives
\[
\begin{aligned}
|\Nav(uv)(w)|^2
&=\left|\int_G(u\circ\psi)(v\circ\psi)\dd\psi\right|^2\\
&\le\left(\int_Gu^2\circ\psi\,\dd\psi\right)
\left(\int_Gv^2\circ\psi\,\dd\psi\right)
=\Nav(u^2)(w)\,\Nav(v^2)(w).
\end{aligned}
\]
This proves \textup{(iv)}.
\end{proof}

The projection $\Nav$ is the conditional expectation onto the common
invariant $\sigma$-algebra. The conditional Poincar\'e gap is
\begin{equation}\label{eq:effective-gap}
\gamma:=\inf_{\substack{u\in C^\infty(\SM;\mathbb R)\\
\|u\|_2=1,\ \Nav u=0}}
\sum_{k=1}^r\|\widetilde X_ku\|_2^2>0.
\end{equation}
For smooth $u$, Lemma~\ref{lem:effective-noise-average} gives
$\Nav(u-\Nav u)=0$ and $\widetilde X_k\Nav u=0$ for $k\ge1$.
Applying the definition to the normalized difference when it is nonzero
gives the equivalent inequality
\begin{equation}\label{eq:prelim-conditional-gap}
\sum_{k=1}^r\|\widetilde X_ku\|_2^2
\ge\gamma\|u-\Nav u\|_2^2,
\qquad u\in C^\infty(\SM;\mathbb R).
\end{equation}

The next theorem reduces the criterion to a single scalar function:
$\lambda_1^\epsilon>0$ holds if and only if some
$u\in C^\infty(\SM;\mathbb R)$ satisfies $\Nav(\widetilde X_0u)\ge1$ on
$\SM$, and every such $u$ yields an explicit lower bound.

\begin{theorem}
\label{thm:effective-main}
Assume \eqref{eq:volume}, \rev{\eqref{eq:parabolic}},
\eqref{eq:finite-stationarity} and \eqref{eq:effective-gap}, and let
$X_1,\ldots,X_r$ be Killing for the reference metric. The following
assertions are equivalent:
\begin{enumerate}
\item The lifted flows $\widetilde\phi_t^k$ of \eqref{eq:lifted-flow},
$k=0,\ldots,r$, have no common invariant Borel probability measure on
$\SM$.
\item There is $u\in C^\infty(\SM;\mathbb R)$ such that
\begin{equation}\label{eq:effective-witness}
\Nav(\widetilde X_0u)\ge1
\qquad\textup{everywhere on }\SM.
\end{equation}
\item The top Lyapunov exponent of \eqref{eq:sde} is strictly positive.
\end{enumerate}
For every test function satisfying \eqref{eq:effective-witness},
\begin{equation}\label{eq:effective-bound}
\lambda_1^{\epsilon}\ \ge\
\frac{2\epsilon\gamma}
{n[\widetilde{\mathcal L}u]^{2}}\ >\ 0,
\end{equation}
where $\gamma>0$ is the infimum in \eqref{eq:effective-gap}.
\end{theorem}

\begin{proof}
The \rev{parabolic condition \eqref{eq:parabolic}} implies
\begin{equation*}
\exists\,k,\ \varphi\in C^\infty:\qquad
\widetilde X_k\varphi\not\equiv0,\qquad
v:=\varphi-\Nav\varphi\ne0,\qquad
\Nav v=0.
\end{equation*}
Thus $v/\|v\|_2$ is an admissible test function in
\eqref{eq:effective-gap}, which shows that the class there is nonempty
and that the infimum is finite: since $v$ is smooth and $\SM$ is compact,
\begin{equation*}
\gamma\le
\frac{\sum_{k=1}^{r}\|\widetilde X_kv\|_2^2}{\|v\|_2^2}
\le\frac{\sum_{k=1}^{r}\|\widetilde X_kv\|_\infty^2}{\|v\|_2^2}
<\infty.
\end{equation*}
Assume \textup{(i)}. By Lemma~\ref{lem:prelim-separation}, there are smooth
real functions $\varphi_0,\ldots,\varphi_r$ and $c_0>0$ such that
\[
\sum_{k=0}^r\widetilde X_k\varphi_k\ge c_0\qquad\text{on }\SM.
\]
By Lemma~\ref{lem:effective-noise-average}\textup{(iii)--(iv)}, $\Nav$
preserves order and constants, and $\Nav\widetilde X_k\varphi_k=0$ for
$k\ge1$. Therefore
\[
\Nav(\widetilde X_0\varphi_0)
=\Nav\left(\sum_{k=0}^r\widetilde X_k\varphi_k\right)\ge c_0.
\]
Taking $u=\varphi_0/c_0$ gives \eqref{eq:effective-witness} and proves
\textup{(ii)}.

We prove \textup{(ii)}$\Rightarrow$\textup{(iii)}. Let $u$ satisfy
\eqref{eq:effective-witness}. By \eqref{eq:lift} and
Lemma~\ref{lem:effective-noise-average}\textup{(iv)},
$\Nav\widetilde X_k^2u=0$ for $k\ge1$; hence
\[
\Nav(\widetilde{\mathcal L}u)=\Nav\widetilde X_0u\ge1 .
\]
Integrating the inequality above against $f^{\epsilon}\dd w$, and using
self-adjointness of $\Nav$
(Lemma~\ref{lem:effective-noise-average}\textup{(i)}) and
\eqref{eq:finite-stationarity}, gives
\begin{equation}
\label{eq:effective-averaged-test}
1\le\int_{\SM}f^{\epsilon}\,\Nav(\widetilde{\mathcal L}u)\,\dd w
=\int_{\SM}\widetilde{\mathcal L}u\,\Nav f^{\epsilon}\,\dd w
=\int_{\SM}\widetilde{\mathcal L}u\,
\bigl(\Nav f^{\epsilon}-f^{\epsilon}\bigr)\dd w.
\end{equation}
By \eqref{eq:effective-integral-preserving},
$\int_{\SM}\bigl(\Nav f^{\epsilon}-f^{\epsilon}\bigr)\dd w=0$, so in the last
integral of \eqref{eq:effective-averaged-test} we may subtract from
$\widetilde{\mathcal L}u$ any constant. Subtracting the midpoint of its range,
and bounding the resulting factor by half the oscillation, gives
\begin{equation}
\label{eq:effective-oscillation-bound}
1\le\int_{\SM}\bigl|\Nav f^{\epsilon}-f^{\epsilon}\bigr|\,
\Bigl\lvert\widetilde{\mathcal L}u-\tfrac12\Bigl(\max_{\SM}\widetilde{\mathcal L}u
+\min_{\SM}\widetilde{\mathcal L}u\Bigr)\Bigr\rvert\dd w
\le\tfrac12[\widetilde{\mathcal L}u]\,
\bigl\|f^{\epsilon}-\Nav f^{\epsilon}\bigr\|_{1}.
\end{equation}
By Lemma~\ref{lem:effective-noise-average}\textup{(iii)} the projection
$\Nav f^{\epsilon}$ is nonnegative and smooth, and by
\eqref{eq:effective-haar-average} it is $G$-invariant, so
$\sqrt{\Nav f^{\epsilon}}\in\operatorname{Ran}\Nav$. The module property
\eqref{eq:effective-invariant-module} with
$g=\sqrt{\Nav f^{\epsilon}}$ and $\phi=\sqrt{f^{\epsilon}}$, together with
$\Nav^{2}=\Nav$, gives for both signs
\begin{equation}
\label{eq:effective-conditional-variance}
\Nav\bigl(\sqrt{f^{\epsilon}}\mp\sqrt{\Nav f^{\epsilon}}\bigr)^{2}
=2\Nav f^{\epsilon}
\mp2\sqrt{\Nav f^{\epsilon}}\;\Nav\sqrt{f^{\epsilon}}.
\end{equation}
Both factors $\sqrt{f^{\epsilon}}\mp\sqrt{\Nav f^{\epsilon}}$ are bounded, since
$f^{\epsilon}$ is smooth and positive on the compact $\SM$, and their product is
$f^{\epsilon}-\Nav f^{\epsilon}$; applying \eqref{eq:effective-conditional-cs}
to them and then \eqref{eq:effective-conditional-variance} gives
\begin{equation}
\label{eq:effective-pointwise-projection}
\begin{aligned}
\Nav\bigl|f^{\epsilon}-\Nav f^{\epsilon}\bigr|
&\le\sqrt{\Nav\bigl(\sqrt{f^{\epsilon}}-\sqrt{\Nav f^{\epsilon}}\bigr)^{2}}\,
\sqrt{\Nav\bigl(\sqrt{f^{\epsilon}}+\sqrt{\Nav f^{\epsilon}}\bigr)^{2}}\\
&=\sqrt{\bigl(2\Nav f^{\epsilon}-2\sqrt{\Nav f^{\epsilon}}\;\Nav\sqrt{f^{\epsilon}}\bigr)
\bigl(2\Nav f^{\epsilon}+2\sqrt{\Nav f^{\epsilon}}\;\Nav\sqrt{f^{\epsilon}}\bigr)}\\
&=2\sqrt{\Nav f^{\epsilon}
\bigl(\Nav f^{\epsilon}-\bigl(\Nav\sqrt{f^{\epsilon}}\bigr)^{2}\bigr)}.
\end{aligned}
\end{equation}
The radicand is nonnegative by \eqref{eq:effective-conditional-cs} with
$u=\sqrt{f^{\epsilon}}$ and $v=1$, since $\Nav1=1$. Since $\Nav$ is an
orthogonal projection
(Lemma~\ref{lem:effective-noise-average}\textup{(i)}) and
$\|\sqrt{f^{\epsilon}}\|_{2}=1$ by \eqref{eq:finite-stationarity}, its integral is
\[
\int_{\SM}\bigl(\Nav f^{\epsilon}-(\Nav\sqrt{f^{\epsilon}})^{2}\bigr)\dd w
=\bigl\|\sqrt{f^{\epsilon}}-\Nav\sqrt{f^{\epsilon}}\bigr\|_{2}^{2}.
\]
Integrating \eqref{eq:effective-pointwise-projection}, using that $\Nav$
preserves integrals and the identity above, and applying Cauchy--Schwarz in
$L^{2}(\SM,\dd w)$ to the two factors on the right, gives
\begin{equation}
\label{eq:effective-conditional-TV}
\begin{aligned}
\int_{\SM}\bigl|f^{\epsilon}-\Nav f^{\epsilon}\bigr|\,\dd w
&\le2\int_{\SM}\sqrt{\Nav f^{\epsilon}
\bigl(\Nav f^{\epsilon}-\bigl(\Nav\sqrt{f^{\epsilon}}\bigr)^{2}\bigr)}\,\dd w\\
&\le2\Bigl(\int_{\SM}
\bigl(\Nav f^{\epsilon}-\bigl(\Nav\sqrt{f^{\epsilon}}\bigr)^{2}\bigr)\dd w
\Bigr)^{1/2}\\
&=2\bigl\|\sqrt{f^{\epsilon}}-\Nav\sqrt{f^{\epsilon}}\bigr\|_{2}.
\end{aligned}
\end{equation}
Combining \eqref{eq:effective-oscillation-bound} and
\eqref{eq:effective-conditional-TV} yields
$\bigl\|\sqrt{f^{\epsilon}}-\Nav\sqrt{f^{\epsilon}}\bigr\|_2
\ge1/[\widetilde{\mathcal L}u]$, hence $[\widetilde{\mathcal L}u]>0$. Then
\eqref{eq:prelim-conditional-gap} with $u=\sqrt{f^{\epsilon}}$ and the
Fisher identity \eqref{eq:FIidentity} give
\begin{equation*}
\lambda_1^\epsilon
=\frac{2\epsilon}{n}\sum_{k=1}^r
\bigl\|\widetilde X_k\sqrt{f^{\epsilon}}\bigr\|_2^2
\ge\frac{2\epsilon\gamma}{n}
\bigl\|\sqrt{f^{\epsilon}}-\Nav\sqrt{f^{\epsilon}}\bigr\|_2^2
\ge\frac{2\epsilon\gamma}{n[\widetilde{\mathcal L}u]^2}>0,
\end{equation*}
which is the bound \eqref{eq:effective-bound} of the theorem. This proves
\textup{(ii)}$\Rightarrow$\textup{(iii)}.

Conversely, suppose that \textup{(i)} fails and let $\mu$ be a common
invariant probability. Since $\mu$ is invariant under the lifted flow,
$\widetilde{\mathcal L}^*\mu=0$, so $\mu=f^\epsilon\dd w$ by
Lemma~\ref{lem:density}\textup{(iii)}. Invariance under each noise flow
$\widetilde\phi_t^k$, $k\ge1$, gives $\widetilde X_k^*f^\epsilon=0$ for
$1\le k\le r$. By \eqref{eq:prelim-half-density} with
$Y=\widetilde X_k$ and $u=\sqrt{f^\epsilon}$ (here $D_k=\widetilde X_k$, since
$\diver\widetilde X_k=0$),
\[
\widetilde X_k^*f^\epsilon
=\widetilde X_k^*\bigl((\sqrt{f^\epsilon})^{2}\bigr)
=-2\sqrt{f^\epsilon}\;D_k\sqrt{f^\epsilon}
=-2\sqrt{f^\epsilon}\;\widetilde X_k\sqrt{f^\epsilon} ,
\]
so $\widetilde X_k\sqrt{f^\epsilon}=0$, as $f^\epsilon>0$. Then \eqref{eq:FIidentity}
gives $\lambda_1^\epsilon=0$, that is, \textup{(iii)} fails. Hence
\textup{(iii)} implies \textup{(i)}. This completes the proof.

\end{proof}

\begin{corollary}
\label{cor:effective-epsilon}
Let the drift and the noise fields satisfy the hypotheses of
Theorem~\ref{thm:effective-main}, with \eqref{eq:finite-stationarity}
assumed for every $\epsilon>0$, and let $u$ satisfy
\eqref{eq:effective-witness}. Then for every $E>0$ and every
$0<\epsilon\le E$,
\begin{equation}
\label{eq:effective-epsilon-linear}
\lambda_1^\epsilon\ \ge\
\frac{2\gamma}{n\,C_E(u)^{2}}\,\epsilon,
\qquad
C_E(u):=2\|\widetilde X_0u\|_\infty
+E\sum_{k=1}^r\|\widetilde X_k^2u\|_\infty,
\end{equation}
\end{corollary}

\begin{proof}
Neither \eqref{eq:effective-witness} nor $\Nav$ depends on $\epsilon$, so
a single witness $u$ serves for all $0<\epsilon\le E$. By \eqref{eq:lift},
the subadditivity $[a+b]\le[a]+[b]$ of the oscillation and
$[a]\le2\|a\|_\infty$,
\[
0<[\widetilde{\mathcal L}u]
\le2\|\widetilde X_0u\|_\infty
+\epsilon\sum_{k=1}^r\|\widetilde X_k^2u\|_\infty
\le C_E(u) .
\]
Inserting this into \eqref{eq:effective-bound} gives
\eqref{eq:effective-epsilon-linear}.
The assumption that \eqref{eq:finite-stationarity} holds for every
$\epsilon>0$ is no restriction in Section~\ref{sec:abc}: there the full
support is verified at a single positive intensity, and the argument at the
end of the proof of Theorem~\ref{thm:abc-main} transfers it to all
intensities.
\end{proof}

Corollary~\ref{cor:effective-epsilon} records the linear-in-$\epsilon$ form of
\eqref{eq:effective-bound} for small $\epsilon$.

Set
\begin{align}
\mathcal M&:=\Bigl(\widetilde X_0-\frac{\epsilon}{2}
\sum_{k=1}^{r}\widetilde X_k^2\Bigr)\bigl(\diver\widetilde X_0\bigr),\notag\\
\kappa_\epsilon&:=\Bigl[2\|\diver\widetilde X_0\|_\infty
+\tfrac{4}{\epsilon}\bigl(1+2\|\mathcal M\|_\infty^{2}
+\|\mathcal M\|_\infty\bigr)\Bigr]^{-1}>0.
\label{eq:effective-definitions-MK}
\end{align}
The next theorem states that a definite sign of the projected drift,
together with the gap, yields an explicit positive lower bound for
$\lambda_1^\epsilon$. Its hypothesis is the witness condition
\eqref{eq:effective-witness} for the single test
$u=-\diver\widetilde X_0$, so no search for a test function is needed; the
proof also yields the exponential contraction
\eqref{eq:effective-operator-contraction} of $e^{t\mathcal A^+_\epsilon}$.

\begin{theorem}
\label{thm:effective-contraction}
Assume \eqref{eq:volume} and \rev{\eqref{eq:parabolic}}, assume
\eqref{eq:finite-stationarity} for every $\epsilon>0$, and let
$X_1,\ldots,X_r$ be Killing for
the reference metric. Suppose moreover that
\begin{equation}\label{eq:effective-normalized-average}
\Nav[-\widetilde X_0(\diver\widetilde X_0)]\ge1
\qquad\text{on }\SM,
\end{equation}
and that the normalized gap condition holds:
\begin{equation}\label{eq:effective-normalized-gap}
\sum_{k=1}^{r}\|\widetilde X_k u\|_{L^2}^2
\ge\|u-\Nav u\|_{L^2}^2,
\qquad u\in C^\infty(\SM;\mathbb R).
\end{equation}
Equivalently, $\gamma\ge1$ in \eqref{eq:effective-gap}. Then, for
every $\epsilon>0$,
\begin{equation}
\label{eq:effective-lambda-kappa}
\lambda_1^{\epsilon}\ge\frac{\kappa_\epsilon}{3n}>0.
\end{equation}
\end{theorem}

\begin{proof}
Under the Killing hypothesis $\diver\widetilde X_k=0$ for $k\ge1$, the
generator \eqref{eq:finite-adjoint} reads
\begin{equation}
\label{eq:effective-definitions}
\mathcal A^+_\epsilon=\widetilde X_0+\tfrac12\diver\widetilde X_0
+\frac{\epsilon}{2}\sum_{k=1}^{r}\widetilde X_k^2,
\qquad
H(u):=\int_{\SM}\bigl(1-\kappa_\epsilon\diver\widetilde X_0\bigr)
u^2\dd w.
\end{equation}
Along $\dot u=\mathcal A^+_\epsilon u$, differentiating $H$ of
\eqref{eq:effective-definitions} gives
\begin{equation}
\label{eq:effective-H-identity}
\frac{\mathrm d}{\mathrm dt}H(u)
=2\int_{\SM}u\,\mathcal A^+_\epsilon u\dd w
-\kappa_\epsilon\cdot2\int_{\SM}
(\diver\widetilde X_0)u\,\mathcal A^+_\epsilon u\dd w,
\end{equation}
and it remains to compute the two integrals on the right.
Since $\kappa_\epsilon\|\diver\widetilde X_0\|_\infty\le\tfrac12$ by
\eqref{eq:effective-definitions-MK}, the weight $1-\kappa_\epsilon
\diver\widetilde X_0$ is bounded between $\tfrac12$ and $\tfrac32$, so
\begin{equation}
\label{eq:effective-weight-comparable}
\tfrac12\|u\|_2^2\le H(u)\le\tfrac32\|u\|_2^2.
\end{equation}
By Lemma~\ref{lem:prelim-half-density} and $\diver\widetilde X_k=0$ for
$k\ge1$, the first integral is
\begin{equation}
\label{eq:effective-unweighted}
\begin{split}
2\int_{\SM}u\,\mathcal A^+_\epsilon u\dd w
&=2\int_{\SM}u\,\widetilde X_0u\dd w
+\int_{\SM}(\diver\widetilde X_0)u^2\dd w
-\epsilon\sum_{k=1}^{r}\|\widetilde X_ku\|_2^2\\
&=\int_{\SM}\Bigl(\widetilde X_0(u^2)+(\diver\widetilde X_0)u^2\Bigr)\dd w
-\epsilon\sum_{k=1}^{r}\|\widetilde X_ku\|_2^2\\
&=-\epsilon\sum_{k=1}^{r}\|\widetilde X_ku\|_2^2.
\end{split}
\end{equation}

For the second integral, splitting $\mathcal A^+_\epsilon$ gives
\begin{equation}
\label{eq:effective-split}
\begin{split}
2\int_{\SM}(\diver\widetilde X_0)u\mathcal A^+_\epsilon u\dd w
&=2\int_{\SM}(\diver\widetilde X_0)u
\bigl(\widetilde X_0+\tfrac12\diver\widetilde X_0\bigr)u\dd w\\
&\quad+\epsilon\sum_{k=1}^{r}\int_{\SM}(\diver\widetilde X_0)u
\widetilde X_k^2u\dd w.
\end{split}
\end{equation}
The weight $\diver\widetilde X_0$ converts the skew-symmetry of the drift
into transport along $\widetilde X_0$:
\begin{align}
2\int_{\SM}(\diver\widetilde X_0)u
\bigl(\widetilde X_0+\tfrac12\diver\widetilde X_0\bigr)u\dd w
&=\int_{\SM}(\diver\widetilde X_0)\widetilde X_0(u^2)\dd w
+\int_{\SM}(\diver\widetilde X_0)^2u^2\dd w\notag\\
&=-\int_{\SM}(\diver\widetilde X_0)^2u^2\dd w
-\int_{\SM}\bigl(\widetilde X_0\diver\widetilde X_0\bigr)u^2\dd w\notag\\
&\qquad+\int_{\SM}(\diver\widetilde X_0)^2u^2\dd w\notag\\
&=-\int_{\SM}\bigl(\widetilde X_0\diver\widetilde X_0\bigr)u^2\dd w,
\label{eq:effective-drift-integration}
\end{align}
where the second equality uses the divergence theorem applied to the vector
field $(\diver\widetilde X_0)u^2\widetilde X_0$, and the last equality uses
\eqref{eq:adjoint} with $\varphi=1$.
For the noise, $\diver\widetilde X_0$ does not commute with $\widetilde X_k$:
\begin{align}
\int_{\SM}(\diver\widetilde X_0)u\widetilde X_k^2u\dd w
&=-\int_{\SM}(\widetilde X_ku)\widetilde X_k
\bigl[(\diver\widetilde X_0)u\bigr]\dd w\notag\\
&=-\int_{\SM}(\diver\widetilde X_0)|\widetilde X_ku|^2\dd w
-\int_{\SM}u\bigl(\widetilde X_k\diver\widetilde X_0\bigr)
\widetilde X_ku\dd w\notag\\
&=-\int_{\SM}(\diver\widetilde X_0)|\widetilde X_ku|^2\dd w
+\frac12\int_{\SM}\bigl(\widetilde X_k^2\diver\widetilde X_0\bigr)u^2\dd w,
\label{eq:effective-noise-integration}
\end{align}
where the first equality is \eqref{eq:adjoint} applied to
$\phi=\widetilde X_ku$, the second the product rule, and the third
$u\widetilde X_ku=\tfrac12\widetilde X_k(u^2)$ followed by \eqref{eq:adjoint}
again. Inserting \eqref{eq:effective-drift-integration} and
\eqref{eq:effective-noise-integration} into \eqref{eq:effective-split},
\begin{align}
&2\int_{\SM}(\diver\widetilde X_0)u\mathcal A^+_\epsilon u\dd w\notag\\
&\quad=-\int_{\SM}(\widetilde X_0\diver\widetilde X_0)u^2\dd w
+\frac{\epsilon}{2}\sum_{k=1}^{r}\int_{\SM}
\bigl(\widetilde X_k^2\diver\widetilde X_0\bigr)u^2\dd w
-\epsilon\sum_{k=1}^{r}\int_{\SM}(\diver\widetilde X_0)
|\widetilde X_ku|^2\dd w\notag\\
&\quad=-\int_{\SM}\mathcal M u^2\dd w
-\epsilon\sum_{k=1}^{r}\int_{\SM}(\diver\widetilde X_0)
|\widetilde X_ku|^2\dd w.
\label{eq:effective-weighted-energy}
\end{align}
The last line of \eqref{eq:effective-weighted-energy} collects the $u^2$
terms into $\mathcal M$, and inserting
\eqref{eq:effective-unweighted} and \eqref{eq:effective-weighted-energy} into
\eqref{eq:effective-H-identity} gives
\begin{equation}
\label{eq:effective-H-derivative}
\frac{\mathrm d}{\mathrm dt}H(u)
=-\epsilon\sum_{k=1}^{r}\int_{\SM}
\bigl(1-\kappa_\epsilon\diver\widetilde X_0\bigr)|\widetilde X_ku|^2\dd w
+\kappa_\epsilon\int_{\SM}\mathcal M u^2\dd w.
\end{equation}

The gap \eqref{eq:effective-normalized-gap}, together with the lower bound
in \eqref{eq:effective-weight-comparable}, bounds the first term of
\eqref{eq:effective-H-derivative}:
\[
-\epsilon\sum_{k=1}^{r}\int_{\SM}
\bigl(1-\kappa_\epsilon\diver\widetilde X_0\bigr)|\widetilde X_ku|^2\dd w
\le-\frac{\epsilon}{2}\sum_{k=1}^{r}\|\widetilde X_ku\|_2^2
\le-\frac{\epsilon}{2}\|u-\Nav u\|_2^2 .
\]
By Lemma~\ref{lem:effective-noise-average}\textup{(iv)} applied to
$w=\diver\widetilde X_0$,
$\Nav\bigl[\widetilde X_k^2(\diver\widetilde X_0)\bigr]=0$ for $k\ge1$,
so hypothesis \eqref{eq:effective-normalized-average} reads
\begin{equation*}
\Nav\mathcal M
=\Nav\bigl[\widetilde X_0(\diver\widetilde X_0)\bigr]\le-1.
\end{equation*}
Applying \eqref{eq:effective-invariant-test} to the invariant
function $\Nav u$ and $\phi=\mathcal M$ gives the quadratic form
\begin{equation}
\label{eq:effective-invariant-quadratic}
\int_{\SM}\mathcal M\,(\Nav u)^2\dd w
=\int_{\SM}(\Nav u)^2\,\Nav\mathcal M\dd w
\le-\|\Nav u\|_2^2.
\end{equation}
Applying \eqref{eq:effective-invariant-quadratic} to the decomposition
$u=\Nav u+(u-\Nav u)$ gives
\begin{equation}
\label{eq:effective-split-estimate}
\begin{split}
\int_{\SM}\mathcal M u^2\dd w
={}&\int_{\SM}\mathcal M\,(\Nav u)^2\dd w
+2\int_{\SM}\mathcal M\,\Nav u\,(u-\Nav u)\dd w
+\int_{\SM}\mathcal M(u-\Nav u)^2\dd w\\
\le{}&-\|\Nav u\|_2^2
+2\|\mathcal M\|_\infty\|\Nav u\|_2\|u-\Nav u\|_2
+\|\mathcal M\|_\infty\|u-\Nav u\|_2^2\\
\le{}&-\tfrac12\|\Nav u\|_2^2
+\bigl(2\|\mathcal M\|_\infty^2+\|\mathcal M\|_\infty\bigr)
\|u-\Nav u\|_2^2.
\end{split}
\end{equation}
From the definition \eqref{eq:effective-definitions-MK} of $\kappa_\epsilon$,
\[
\kappa_\epsilon\bigl(2\|\mathcal M\|_\infty^2+\|\mathcal M\|_\infty\bigr)
\le\frac\epsilon4,
\qquad
\kappa_\epsilon\le\frac\epsilon4 .
\]
Multiplying \eqref{eq:effective-split-estimate} by $\kappa_\epsilon$ and
inserting these bounds,
\[
\kappa_\epsilon\int_{\SM}\mathcal M u^2\dd w
\le-\frac{\kappa_\epsilon}{2}\|\Nav u\|_2^2
+\frac{\epsilon}{4}\|u-\Nav u\|_2^2 .
\]
Adding this to the bound for the first term of
\eqref{eq:effective-H-derivative}, and using
$\|u\|_2^2=\|\Nav u\|_2^2+\|u-\Nav u\|_2^2$ together with
$\kappa_\epsilon\le\frac{\epsilon}{4}$, gives
\begin{equation}
\label{eq:effective-H-decay}
\frac{\mathrm d}{\mathrm dt}H(u)
\le-\frac\epsilon4\|u-\Nav u\|_2^2
-\frac{\kappa_\epsilon}{2}\|\Nav u\|_2^2
\le-\frac{\kappa_\epsilon}{2}\|u\|_2^2
\le-\frac{\kappa_\epsilon}{3}H(u).
\end{equation}
The last inequality uses \eqref{eq:effective-weight-comparable}.

Since $P_t^+=e^{t\mathcal A^+_\epsilon}$ and
$\partial_tP_t^+u'=\mathcal A^+_\epsilon P_t^+u'$ for $u'\in C^\infty$ by
\eqref{eq:finite-adjoint}, substituting $u=P_t^+u'$ into
\eqref{eq:effective-H-decay} and applying Gronwall's inequality gives
$H(P_t^+u')\le e^{-t\kappa_\epsilon/3}H(u')$. With the two sides of
\eqref{eq:effective-weight-comparable} and density in $L^2$,
\begin{equation}
\label{eq:effective-operator-contraction}
\|P_t^+u'\|_2^2\le2H(P_t^+u')\le2e^{-t\kappa_\epsilon/3}H(u')
\le3e^{-t\kappa_\epsilon/3}\|u'\|_2^2,
\qquad
\|P_t^+\|_{2\to2}\le\sqrt3\,e^{-t\kappa_\epsilon/6}.
\end{equation}
The supremum in \eqref{eq:finite-affinity-bound} is at most
$\|P_t^+\|_{2\to2}$; only the weak inequality is needed below. Thus
\eqref{eq:finite-affinity-bound} and \eqref{eq:effective-operator-contraction}
give
\[
\lambda_1^\epsilon
\ge-\frac2{nt}\log
\Bigl(\sup_{\|u'\|_2=1}\langle u',P_t^+u'\rangle\Bigr)
\ge-\frac2{nt}\log\|P_t^+\|_{2\to2}
\ge\frac{\kappa_\epsilon}{3n}-\frac{\log3}{nt}
\ \xrightarrow[t\to\infty]{}\ \frac{\kappa_\epsilon}{3n}>0,
\]
which is \eqref{eq:effective-lambda-kappa}.
\end{proof}

To make the conclusions easy to read and compare, we collect the methods of
this section in Table~\ref{tab:methods}.

\begin{table}[!t]
\centering
\footnotesize
\caption{The criteria of Section~\ref{sec:finite-time}: what each one requires
and the lower bound on $\lambda_1^\epsilon$ that it returns.}
\label{tab:methods}
\renewcommand{\arraystretch}{1.3}
\begin{tabular}{@{}L{2.7cm}L{4.75cm}>{\centering\arraybackslash}p{6.6cm}@{}}
\toprule
\textbf{Criterion} & \textbf{What must be verified or computed}
 & \textbf{Bound on $\lambda_1^\epsilon$} \\
\midrule
Theorems~\ref{thm:main}, \ref{thm:positive-tests}
 & \eqref{eq:hormander} for the noise fields alone; the infimum
   \eqref{eq:rayleigh}, or one positive test function
 & $\displaystyle \lambda_1^\epsilon\ge\frac{2\epsilon}{n}\rho$ \\
Theorem~\ref{thm:rigidity-main}\textup{(i)}, \textup{(iii)}
 & \eqref{eq:parabolic}; the stationary density $h$ of
   $\mathcal Q=\frac12\sum_{i=0}^{r}\widetilde X_i^2$; the constants
   \eqref{eq:rigidity-constant-a}--\eqref{eq:rigidity-defect}
 & $\displaystyle \lambda_1^\epsilon\ge
   \frac{\epsilon\,\mathcal D_s(X)^2}
        {2nK_s^2\left(A_s+\epsilon B_s\right)^2}$ \\
Theorem~\ref{thm:rigidity-main}\textup{(ii)}
 & \eqref{eq:parabolic}; functions $\varphi_0,\ldots,\varphi_r$ with
   $\sum_{i=0}^{r}\widetilde X_i\varphi_i\ge c_0>0$
 & $\displaystyle \lambda_1^\epsilon\ge
   \frac{\epsilon c_0^2}
   {2n\Bigl\lVert\sum_{k}
   \bigl(\varphi_k-\tfrac{\epsilon}{2}\widetilde X_k\varphi_0\bigr)^2
   \Bigr\rVert_\infty}$ \\
Theorem~\ref{thm:finite-certificate}
 & \eqref{eq:parabolic}, \eqref{eq:finite-stationarity}; one time $t>0$
   and one positive $u$
 & $\displaystyle \begin{gathered}
   \lambda_1^\epsilon\ge
   -\frac{2}{nt}\log\max_{w\in\SM}\\[2pt]
   \frac{\left[\exp\!\left(t\mathcal A^{+}_{\epsilon}\right)u\right](w)
        +\left[\exp\!\left(t\mathcal A^{-}_{\epsilon}\right)u\right](w)}{2u(w)}
   \end{gathered}$ \\
Theorem~\ref{thm:effective-main}
 & \eqref{eq:parabolic}, \eqref{eq:finite-stationarity}; Killing noise;
   the gap $\gamma>0$ of \eqref{eq:effective-gap}; one $u$
   with \eqref{eq:effective-witness}
 & $\displaystyle \lambda_1^\epsilon\ge
   \frac{2\epsilon\gamma}{n\bigl[\widetilde{\mathcal L}u\bigr]^2}$ \\
Theorem~\ref{thm:effective-contraction}
 & as in Theorem~\ref{thm:effective-main}, with $\gamma\ge1$ in
   \eqref{eq:effective-normalized-average}
   and \eqref{eq:effective-normalized-gap}; no test function
 & $\displaystyle \lambda_1^\epsilon\ge\frac{\kappa_\epsilon}{3n}$ \\
\bottomrule
\end{tabular}
\end{table}

\section{Examples}\label{sec:abc}

The bounds of Theorems~\ref{thm:main}, \ref{thm:rigidity-main}
and~\ref{thm:effective-main} are not numerical: the first is a variational
infimum, and all three rest on abstract hypotheses. Each criterion is therefore checked below on one concrete system,
and in that system these quantities become explicit: the Baxendale--Rozovskii
four-mode noise on $\mathbb T^2$ (Theorem~\ref{thm:nonkilling-explicit}),
the Kolmogorov flow on $\mathbb T^2$ with one additive and one shear noise
(Theorem~\ref{thm:kolmogorov-realizations}), and the ABC drifts on $\mathbb T^3$
with additive translation noise (Theorems~\ref{thm:abc-reversal}
and~\ref{thm:abc-main}).

For the Baxendale--Rozovskii four-mode noise the strong H\"ormander condition
holds, so the drift-uniform bound of Theorem~\ref{thm:main} applies,
its constant depends on the noise alone, and the drift is left free. For the
Kolmogorov flow the strong condition fails and the drift enters the brackets,
so only the parabolic criterion of Theorem~\ref{thm:rigidity-main} applies; this
example shows that \eqref{eq:parabolic} can hold although the noise fields
alone do not satisfy \eqref{eq:hormander}, so letting the drift participate in
the brackets extends the range of the criterion. The same flow also carries two
noises with one common one-point law
and different spectra, so a criterion has to rest on the lifted diffusion
rather than on the generator. For ABC drifts the noise is Killing and the
bound of Theorem~\ref{thm:effective-main} uses the single test function
$u=-\diver\widetilde X_0$; in that bound the drift enters the numerator only
through its noise average, while the denominator still involves the
unaveraged generator.

\subsection{The Baxendale--Rozovskii four-mode flow}
\label{sec:nonkilling-noise}

\begin{revision}
This example uses only the drift-uniform bound of Theorem~\ref{thm:main},
whose constant depends on the noise alone, so the drift is left free.
On the flat torus $M=\mathbb R^2/(2\pi\mathbb Z)^2$ take $n=2$, $r=4$,
$x=(x_1,x_2)$ and $z=(z_1,z_2)\in\mathbb S^1$, and set
$z^\perp=(-z_2,z_1)$. The classical four-mode fields of
Baxendale--Rozovskii \cite[p.~57]{BaxendaleRozovskii}, which also occur
in Gess and Yaroslavtsev \cite[Theorem~6.2]{GessYaroslavtsev}, are
\begin{equation}\label{eq:nonkilling-noise}
\begin{aligned}
X_1(x)&=(0,\sin x_1),&\qquad X_2(x)&=(0,\cos x_1),\\
X_3(x)&=(\sin x_2,0),& X_4(x)&=(\cos x_2,0).
\end{aligned}
\end{equation}
The drift $X_0\in C^\infty(TM)$ is arbitrary subject to $\diver X_0=0$, and
the equation is
\begin{equation}\label{eq:br-autonomous}
\mathrm dx_t=X_0(x_t)\,\mathrm dt+
\sqrt\epsilon\sum_{k=1}^{4}X_k(x_t)\circ\mathrm dW_t^k,
\qquad\epsilon>0.
\end{equation}
Sections~2--3 supply the half-density operators $D_k$, the energy
$\mathcal E$ and the variational bottom $\rho$; as the positive test function
we take
\begin{equation}\label{eq:nonkilling-tests}
u(x,z)=(z_1^4+z_2^4)^{-3/16},
\qquad \frac12\le z_1^4+z_2^4\le1.
\end{equation}

In the kinematic-dynamo picture, a conducting fluid carries a magnetic field
and stretches it along its own flow. The four-mode noise models this
stretching, with fields pointing alternately in the horizontal and the
vertical direction. They do not commute, so the noise pushes the flow in every
direction and the induced diffusion is nondegenerate. A positive top exponent
then means that the flow amplifies a weak magnetic field exponentially: the
field exhibits the dynamo effect, or exponential stretching, in the sense of
Baxendale and Rozovskii \cite{BaxendaleRozovskii}. Any initial field is also eventually stretched into
one preferred direction, so the field becomes strongly anisotropic. Unlike the bounds in
Bedrossian, Blumenthal and Punshon-Smith \cite{BBPS}
and Arnold, Eizenberg and Wihstutz \cite{ArnoldEizenbergWihstutz}, which refer to the stationary state of the
drift at hand or hold only as the noise tends to infinity, the constant here is
computed from the noise fields alone, so it is uniform over all divergence-free
drifts. The dichotomy of \cite{BW} names the two alternatives without deciding
between them, whereas Theorem~\ref{thm:nonkilling-explicit} below tells which
one holds here.

\needspace{10\baselineskip}
\begin{theorem}
\label{thm:nonkilling-explicit}
Let $X_1,\ldots,X_4$ be the fields \eqref{eq:nonkilling-noise}, let
$X_0\in C^\infty(TM)$ with $\diver X_0=0$, and let
$\epsilon>0$. Then the variational bottom $\rho$ of \eqref{eq:rayleigh} and
the top Lyapunov exponent of \eqref{eq:br-autonomous} satisfy
\begin{equation}\label{eq:nonkilling-lambda}
\rho\ge\frac{18\sqrt2-19}{32}>\frac15,
\qquad
\lambda_1^\epsilon\ge\epsilon\rho
>\frac{\epsilon}{5}.
\end{equation}
\end{theorem}

\begin{proof}
Clearly $\diver X_k=0$. In the orthonormal frame with horizontal vectors
$(\partial_1,0),(\partial_2,0)$ and vertical vector $(0,z^\perp)$ the lift
\eqref{eq:lift} reads
$\widetilde X_k=(X_k,\ \langle\nabla X_kz,z^\perp\rangle z^\perp)$, so only the
vertical coordinate has to be computed, and it is the inner product
$\langle\nabla X_kz,z^\perp\rangle$. For $X_1=(0,\sin x_1)$ one has
$\partial_1X_1=(0,\cos x_1)$ and $\partial_2X_1=(0,0)$, hence
$\nabla X_1z=z_1(0,\cos x_1)$ and
\[
\bigl\langle(0,z_1\cos x_1),\ z^\perp\bigr\rangle
=0\cdot(-z_2)+z_1\cos x_1\cdot z_1
=z_1^2\cos x_1 .
\]
The other three fields are treated the same way, the derivative being taken in
$x_1$ for $X_2$ and in $x_2$ for $X_3$ and $X_4$, so that
\begin{equation}\label{eq:nonkilling-lift-components}
\begin{aligned}
\widetilde X_1&=(0,\sin x_1,z_1^2\cos x_1),&
\widetilde X_2&=(0,\cos x_1,-z_1^2\sin x_1),\\
\widetilde X_3&=(\sin x_2,0,-z_2^2\cos x_2),&
\widetilde X_4&=(\cos x_2,0,z_2^2\sin x_2).
\end{aligned}
\end{equation}
Consequently,
\begin{equation}\label{eq:nonkilling-nondegeneracy}
\sum_{k=1}^{4}\widetilde X_k\otimes\widetilde X_k
=\Bigl(\sum_{k=1}^{4}\widetilde X_k^{(i)}\widetilde X_k^{(j)}
\Bigr)_{i,j=1}^{3}
=\begin{pmatrix}
1&0&0\\0&1&0\\0&0&z_1^4+z_2^4
\end{pmatrix}
\ge\begin{pmatrix}
\tfrac12&0&0\\0&\tfrac12&0\\0&0&\tfrac12
\end{pmatrix}.
\end{equation}
Thus \eqref{eq:hormander} holds by \eqref{eq:nonkilling-nondegeneracy}, and
Lemmas~\ref{lem:density}\textup{(i)}
and~\ref{lem:FK} give the stationary density and the fixed-initial-point
exponent for every allowed drift.

No smooth invariant metric exists either. Take the single noise field
$X_1(x)=(0,\sin x_1)$. Its deterministic flow solves
\begin{equation*}
\dot x_1=0,\qquad \dot x_2=\sin x_1
\qquad\Longrightarrow\qquad
\phi_t^1(x_1,x_2)=(x_1,\ x_2+t\sin x_1).
\end{equation*}
At $x_0=(0,0)$ one has $\sin0=0$, hence $\phi_t^1(0,0)=(0,0)$: the point is
fixed by the flow. Its derivative at $x_0$ is
\[
D_{x_0}\phi_t^1
=\begin{pmatrix}1&0\\ t\cos x_1&1\end{pmatrix}_{x_1=0}
=\begin{pmatrix}1&0\\ t&1\end{pmatrix}.
\]
Since the unit vector $e_1=(1,0)$ is mapped to $(1,t)$, whose length is
$\sqrt{1+t^2}$, the operator norm is bounded below by that length:
\begin{equation}\label{eq:nonkilling-norm-growth}
\|D_{x_0}\phi_t^1\|\ge\sqrt{1+t^2}.
\end{equation}
An invariant metric $g$ would make $\phi_t^1$ an isometry of $(M,g)$ for every
$t$ by \eqref{eq:killing-no-stretch}. As $x_0$ is fixed, each $D_{x_0}\phi_t^1$
would then be an isometry of the single inner product $g(x_0)$, hence of norm
$1$, which contradicts \eqref{eq:nonkilling-norm-growth}.

It remains to bound $\rho$ below by one explicit test. Take $v=v(z)$ and put
$\partial:=-z_2\partial_{z_1}+z_1\partial_{z_2}$. Since $v$ does not depend on
$x$, only the third component of $\widetilde X_k$ acts:
\begin{equation}\label{eq:nonkilling-test-action}
\widetilde X_kv=\eta_k\partial v,
\qquad
\eta_k:=\ip{\nabla X_k(x)z}{z^\perp},
\end{equation}
where $\eta_k$ is the third component of $\widetilde X_k$ in
\eqref{eq:nonkilling-lift-components}.
Also $X_k$ is divergence-free and, on the circle,
$\diver(\eta_k\partial)=\partial\eta_k$, so
\begin{equation}\label{eq:nonkilling-test-div}
\diver\widetilde X_k=\partial\eta_k.
\end{equation}
Thus $D_k$ acts on such $v$ as $\eta_k\partial+\tfrac12\diver\widetilde X_k$.
Moreover $X_k\eta_k=X_k\partial\eta_k=0$, as $X_k$ differentiates only the
coordinate missing from $\eta_k$. Hence
$\widetilde X_k\eta_k=\eta_k\partial\eta_k$ and
$\widetilde X_k\diver\widetilde X_k=\eta_k\partial\diver\widetilde X_k$.
Expanding $D_k^2v=D_k(D_kv)$ and using \eqref{eq:nonkilling-test-div} gives
\begin{equation}\label{eq:nonkilling-Dk2}
\begin{aligned}
D_k^2v
&=\widetilde X_k^2v+(\diver\widetilde X_k)\widetilde X_kv
+\tfrac12(\widetilde X_k\diver\widetilde X_k)v
+\tfrac14(\diver\widetilde X_k)^2v\\
&=\eta_k^2\partial^2v
+\bigl(\eta_k\partial\eta_k+\eta_k\diver\widetilde X_k\bigr)\partial v
+\Bigl(\tfrac12\eta_k\partial(\diver\widetilde X_k)
+\tfrac14(\diver\widetilde X_k)^2\Bigr)v\\
&=\Bigl(\eta_k^2\partial^2v+\eta_k\partial\eta_k\,\partial v\Bigr)
+\eta_k\partial\eta_k\,\partial v
+\tfrac12\eta_k\partial^2\eta_k\,v
+\tfrac14(\partial\eta_k)^2v.
\end{aligned}
\end{equation}
For the four fields the third components are
\begin{gather*}
\eta_1=z_1^2\cos x_1,\qquad \eta_2=-z_1^2\sin x_1,\\
\eta_3=-z_2^2\cos x_2,\qquad \eta_4=z_2^2\sin x_2.
\end{gather*}
Since $\partial$ does not act on $x$, summing in $k$, with
$\sin^2x_i+\cos^2x_i=1$ and $z_1^2+z_2^2=1$, gives the four coefficients of
the last line of \eqref{eq:nonkilling-Dk2}:
\begin{equation}\label{eq:nonkilling-sums}
\begin{gathered}
\sum_{k=1}^{4}\eta_k^2=z_1^4+z_2^4,\qquad
\sum_{k=1}^{4}\eta_k\partial\eta_k=-2z_1z_2(z_1^2-z_2^2),\\
\sum_{k=1}^{4}\tfrac12\eta_k\partial^2\eta_k=4z_1^2z_2^2-1,\qquad
\sum_{k=1}^{4}\tfrac14(\partial\eta_k)^2=2z_1^2z_2^2.
\end{gathered}
\end{equation}
Substituting \eqref{eq:nonkilling-sums} term by term and collecting,
\begin{equation}\label{eq:nonkilling-Dk2-sum}
\begin{aligned}
\sum_{k=1}^{4}D_k^2v
={}&(z_1^4+z_2^4)\partial^2v
-2z_1z_2(z_1^2-z_2^2)\partial v
-2z_1z_2(z_1^2-z_2^2)\partial v+{}\\
&(4z_1^2z_2^2-1)v+2z_1^2z_2^2v\\
={}&(z_1^4+z_2^4)\partial^2v
-4z_1z_2(z_1^2-z_2^2)\partial v
+(6z_1^2z_2^2-1)v.
\end{aligned}
\end{equation}
For the test \eqref{eq:nonkilling-tests}, use
\begin{gather*}
(-z_2\partial_{z_1}+z_1\partial_{z_2})(z_1^4+z_2^4)
=-4z_1z_2(z_1^2-z_2^2),\\
(-z_2\partial_{z_1}+z_1\partial_{z_2})^2(z_1^4+z_2^4)
=-4+32z_1^2z_2^2.
\end{gather*}
Put $A:=z_1^4+z_2^4$, so that
\begin{equation}\label{eq:nonkilling-u-ratios}
\frac{\partial u}{u}=-\frac{3}{16}\frac{\partial A}{A},\qquad
\frac{\partial^2u}{u}=-\frac{3}{16}\frac{\partial^2A}{A}
+\frac{57}{256}\frac{(\partial A)^2}{A^2}.
\end{equation}
Then, by \eqref{eq:nonkilling-Dk2-sum} and \eqref{eq:nonkilling-u-ratios},
\begin{equation*}
\begin{aligned}
V_u
&=-\frac{1}{u}\sum_{k=1}^{4}D_k^2u
=-\Bigl[A\frac{\partial^2u}{u}
-4z_1z_2(z_1^2-z_2^2)\frac{\partial u}{u}
+6z_1^2z_2^2-1\Bigr]\\
&=\frac{3}{16}\partial^2A-\frac{9}{256}\frac{(\partial A)^2}{A}
-\bigl(6z_1^2z_2^2-1\bigr)\\
&=\frac{3}{16}\bigl(-4+32z_1^2z_2^2\bigr)
-\frac{9}{16}\frac{z_1^2z_2^2(z_1^2-z_2^2)^2}{z_1^4+z_2^4}
-\bigl(6z_1^2z_2^2-1\bigr)\\
&=\frac14-\frac{9}{16}\frac{z_1^2z_2^2(z_1^2-z_2^2)^2}{z_1^4+z_2^4}.
\end{aligned}
\end{equation*}
Since $z_1^2+z_2^2=1$,
\begin{equation*}
\begin{aligned}
\frac{z_1^2z_2^2(z_1^2-z_2^2)^2}{z_1^4+z_2^4}
&=\frac{z_1^2z_2^2\bigl(1-4z_1^2z_2^2\bigr)}{z_1^4+z_2^4}
=\frac{\bigl(1-(z_1^4+z_2^4)\bigr)\bigl(2(z_1^4+z_2^4)-1\bigr)}{2(z_1^4+z_2^4)}\\
&=\frac32-(z_1^4+z_2^4)-\frac1{2(z_1^4+z_2^4)}
\le\frac32-\sqrt2,
\end{aligned}
\end{equation*}
where the last step is the arithmetic--geometric mean inequality.
Therefore
\begin{equation*}
V_u\ge\frac14-\frac9{16}\left(\frac32-\sqrt2\right)
=\frac{18\sqrt2-19}{32}>\frac15.
\end{equation*}
By Lemma~\ref{lem:upgrade-transform} and the lower bound for $V_u$, every
smooth $v$ satisfies
$\mathcal E(v)\ge\frac{18\sqrt2-19}{32}\|v\|_2^2$.
Taking the infimum over $\|v\|_2=1$ in \eqref{eq:rayleigh} proves the first
inequality in
\eqref{eq:nonkilling-lambda}. Finally, $n=2$ together with the Fisher
identity yields
\[
\lambda_1^\epsilon
=\epsilon\,\mathcal E(\sqrt{f^\epsilon})
\ge\epsilon\rho,
\qquad \|\sqrt{f^\epsilon}\|_2=1,
\]
which is the second inequality in \eqref{eq:nonkilling-lambda}.
\end{proof}

\end{revision}

\subsection{The Kolmogorov flow with two noises}
\label{sec:kolmogorov-flow}

We take the Kolmogorov drift $X_0=(\sin y,0)$ on the flat torus
$M=\mathbb R^2/(2\pi\mathbb Z)^2$ and compare two divergence-free noises. Here
$W^1,W^2,W^3$ are independent Brownian motions and $\circ$ denotes the
Stratonovich product; the two equations are
\begin{equation}\label{eq:kolmogorov-fields}
\begin{gathered}
\text{additive:}\quad
\mathrm dx_t=\sin y_t\,\mathrm dt+\sqrt{\epsilon}\circ\mathrm dW^1_t,
\qquad
\mathrm dy_t=\sqrt{\epsilon}\circ\mathrm dW^2_t,\\
\text{shear:}\quad
\mathrm dx_t=\sin y_t\,\mathrm dt+\sqrt{\epsilon}\circ\mathrm dW^3_t,
\qquad
\mathrm dy_t=\sqrt{\epsilon}\bigl(\sin x_t\circ\mathrm dW^1_t
+\cos x_t\circ\mathrm dW^2_t\bigr).
\end{gathered}
\end{equation}
Since the two systems have the same generator,
\[
L=\sin y\,\partial_x+\frac{\epsilon}{2}\,\Delta,
\]
no criterion that uses only this single-point generator can distinguish them;
the top Lyapunov exponent, which depends on the derivative cocycle, can.

The Kolmogorov flow is the steady shear
\[
u=(\sin y,0).
\]
The fluid moves along $x$ with speed $\sin y$, so neighbouring layers slide past
each other. This shear balances a sinusoidal body force in the two-dimensional
Navier--Stokes equations, and Kolmogorov proposed it in a seminar in 1958. With a
single length scale and straight streamlines it is the simplest parallel shear:
its linear stability was settled by Meshalkin and Sinai \cite{MeshalkinSinai},
and it is the standard test case for mixing along $x$ and for enhanced
dissipation of Constantin, Kiselev, Ryzhik and Zlato\v{s} \cite{CKRZ}.

The shear noise satisfies
\eqref{eq:parabolic} but not \eqref{eq:hormander}: Theorem~\ref{thm:main} does not
apply, while Theorem~\ref{thm:rigidity-main} does and needs no uniformity in the
drift. The condition of \cite{DKK} is sufficient for positivity but yields no
explicit constant; the dichotomy of \cite{BW} decides neither alternative, and
the bounds of \cite{ArnoldEizenbergWihstutz} hold only as the noise tends to
infinity, whereas Theorem~\ref{thm:kolmogorov-realizations} below settles both
noises of \eqref{eq:kolmogorov-fields}. The resulting bound \eqref{eq:kolmogorov-bound}
is explicit for every $\epsilon>0$, not only asymptotically.
\begin{newrevision}
For the shear noise, the lower bound from
Theorem~\ref{thm:rigidity-main}\textup{(iv)} and a separate upper bound
together give the rate at which $\lambda_1^\epsilon$ decays as
$\epsilon\to0$, namely $\lambda_1^\epsilon\asymp\epsilon^{1/3}$; see
Theorem~\ref{thm:kolmogorov-realizations}\textup{(iii)} below.
\end{newrevision}

\begin{theorem}\label{thm:kolmogorov-realizations}
Fix $\epsilon>0$. For the two systems in \eqref{eq:kolmogorov-fields} the
following hold.
\begin{enumerate}
\item Additive noise: the spectrum is $(0,0)$.
\item Shear noise: the spectrum is $(\lambda_1^\epsilon,-\lambda_1^\epsilon)$
with
\begin{equation}\label{eq:kolmogorov-bound}
\lambda_1^\epsilon\ge\frac{4\epsilon}{(\sqrt{61}+12\epsilon)^{2}}>0.
\end{equation}
\item \begin{newrevision}
For the shear noise, moreover,
\begin{equation}\label{eq:kolmogorov-sharp}
\frac{1}{64}\min\{\epsilon^{1/3},1\}\le\lambda_1^\epsilon\le\epsilon^{1/3}.
\end{equation}
\end{newrevision}
\end{enumerate}
\end{theorem}

\begin{proof}
\emph{Step 1.} For the additive system the linearized equations reduce to
$\mathrm d(\delta x)=\cos y_t\,\delta y_t\,\mathrm dt$ and
$\mathrm d(\delta y)=0$, so with $A_t:=\int_0^t\cos y_s\,\mathrm ds$
\[
D\phi_t=\begin{pmatrix}1&A_t\\ 0&1\end{pmatrix},
\]
whose singular values satisfy
$1/\sqrt{2+A_t^{2}}\le s_2\le s_1\le\sqrt{2+A_t^{2}}$. Since
$\lvert A_t\rvert\le t$,
\[
\lambda_1^\epsilon=\lim_{t\to\infty}\frac{\log s_1}{t}=0,
\qquad
\lambda_2^\epsilon=\lim_{t\to\infty}\frac{\log s_2}{t}=0 ,
\]
so the spectrum is $(0,0)$, which is \textup{(i)}. In Steps 2--4 the noise is
the shear noise and \textup{(ii)} is proved.

\emph{Step 2.} Write $z=(z_1,z_2)$, so that $z^\perp=(-z_2,z_1)$ and
$\partial:=-z_2\partial_{z_1}+z_1\partial_{z_2}$ is the fiber derivative of
\eqref{eq:nonkilling-test-action}. By \eqref{eq:lift},
\begin{equation}\label{eq:kolmogorov-lifts}
\begin{aligned}
\widetilde X_0&=\sin y\,\partial_x-\cos y\,z_2^{2}\,\partial,
& \widetilde X_3&=\partial_x,\\
\widetilde X_1&=\sin x\,\partial_y+\cos x\,z_1^{2}\,\partial,
& \widetilde X_2&=\cos x\,\partial_y-\sin x\,z_1^{2}\,\partial.
\end{aligned}
\end{equation}
Note that
\begin{equation}\label{eq:kolmogorov-span}
\sin x\,\widetilde X_1+\cos x\,\widetilde X_2=\partial_y,
\qquad
\cos x\,\widetilde X_1-\sin x\,\widetilde X_2=z_1^{2}\,\partial,
\end{equation}
so the noise alone already gives $\partial_x,\partial_y$ and $z_1^{2}\partial$:
\[
\operatorname{span}\{\partial_x,\ \partial_y,\ z_1^{2}\,\partial\}\subset
\mathcal H_{\widetilde X_0}(w)\qquad(w\in\SM).
\]
Since
$[\partial_y,\partial_x]=[\partial_y,\partial]=0$ and $[Y,fZ]=(Yf)Z+f[Y,Z]$,
\begin{equation}\label{eq:kolmogorov-brackets}
\begin{aligned}
[\partial_y,\widetilde X_0]
&=[\partial_y,\sin y\,\partial_x]-[\partial_y,\cos y\,z_2^{2}\,\partial]
=\cos y\,\partial_x+\sin y\,z_2^{2}\,\partial,\\
[\partial_y,[\partial_y,\widetilde X_0]]
&=[\partial_y,\cos y\,\partial_x]+[\partial_y,\sin y\,z_2^{2}\,\partial]
=-\sin y\,\partial_x+\cos y\,z_2^{2}\,\partial.
\end{aligned}
\end{equation}
With the weights $\sin y$ and $\cos y$ the $\partial_x$ terms cancel and
\begin{equation*}
\sin y\,[\partial_y,\widetilde X_0]
+\cos y\,[\partial_y,[\partial_y,\widetilde X_0]]
=z_2^{2}\,\partial,
\end{equation*}
so $z_2^{2}\partial\in\mathcal H_{\widetilde X_0}(w)$, and
$z_1^{2}\partial\in\mathcal H_{\widetilde X_0}(w)$ by \eqref{eq:kolmogorov-span}.
Since $z_1^{2}+z_2^{2}=1$,
\[
z_1^{2}\,\partial+z_2^{2}\,\partial=\partial\quad\text{on }\SM ,
\]
hence $\partial\in\mathcal H_{\widetilde X_0}(w)$. Since
$\partial_x,\partial_y,\partial$ are linearly independent at every $w$,
\[
T_w\SM=\operatorname{span}\{\partial_x,\partial_y,\partial\}
\subset\mathcal H_{\widetilde X_0}(w).
\]
Conversely $\mathcal H_{\widetilde X_0}(w)\subset T_w\SM$, because every field
in $\mathcal G_{\widetilde X_0}$ is a tangent vector field on $\SM$. Hence
$\mathcal H_{\widetilde X_0}(w)=T_w\SM$, which is \eqref{eq:parabolic}.
The strong condition \eqref{eq:hormander} fails, because
the noise fields are tangent to the sections $z=\pm(0,1)$, so the drift acts
only through the brackets \eqref{eq:kolmogorov-brackets}.

\emph{Step 3.} Absorb $\sqrt{\epsilon}$ into the controls $u_1,u_2,u_3$. The control system is
\[
\dot x=\sin y+u_3,\qquad
\dot y=u_1\sin x+u_2\cos x,\qquad
\dot z=\bigl(-\cos y\,z_2^{2}+v\,z_1^{2}\bigr)z^\perp ,
\]
where $v:=u_1\cos x-u_2\sin x$ enters through
\[
\begin{pmatrix}\dot y\\ v\end{pmatrix}
=U\begin{pmatrix}u_1\\ u_2\end{pmatrix},
\qquad
U:=\begin{pmatrix}\sin x&\cos x\\ \cos x&-\sin x\end{pmatrix},
\qquad
U^{\mathsf T}U=I .
\]
Since $U$ is orthogonal, $v$ is prescribed freely along any base path.

First move
\[
w\longmapsto(0,0)\longmapsto(0,\pi/2)\longmapsto w',
\qquad v=0 ,
\]
the three transfers inducing circle diffeomorphisms $F_1,F_2,F_3$. Then take
$v=-1$ at $(0,0)$ and $v=0$ at $(0,\pi/2)$, and wait there for $s$ and $2\pi-s$.
This gives
\[
z_{3+2\pi}=F_3\circ F_2\circ R_{-s}\circ F_1(z),
\qquad
\{z_{3+2\pi}:0\le s\le2\pi\}=\mathbb S^{1},
\]
with $R_{-s}$ the rotation of $\mathbb S^{1}$ by angle $-s$. By
the Stroock--Varadhan support theorem \cite{StroockVaradhan},
the law of $w_T$ charges every open set at $T=3+2\pi$, that is,
\begin{equation}\label{eq:kolmogorov-support}
P_T(v,O)>0\qquad\bigl(v\in\SM,\ O\subseteq\SM\ \text{nonempty open}\bigr).
\end{equation}

By \eqref{eq:parabolic}, H\"ormander regularity \cite[Theorem~1.1]{Hormander} and compact
Krylov--Bogolyubov averaging \cite{KrylovBogolyubov}, the lifted diffusion has a
stationary probability $\mu=f^\epsilon\dd w$ with
\[
f^\epsilon\in C^\infty(\SM),\qquad f^\epsilon\ge0,\qquad
\int_{\SM}f^\epsilon\dd w=1,\qquad
\widetilde{\mathcal L}^*f^\epsilon=0 ,
\]
and only the strict inequality remains. Since $P_T(v,O)>0$ for every
$v\in\SM$ by \eqref{eq:kolmogorov-support}, and $\mu$ is a probability,
\begin{equation*}
\mu(O)=\int_{\SM}P_T(v,O)\,\mu(\dd v)>0
\qquad (O\subseteq\SM\ \text{nonempty open}).
\end{equation*}
Full support alone does not give $f^\epsilon>0$ pointwise; by
Lemma~\ref{lem:strict-positivity} it does. Thus $f^\epsilon>0$ on $\SM$, and
together with the properties above this is \eqref{eq:finite-stationarity}.
Uniqueness is Lemma~\ref{lem:density}\textup{(iii)}, whose hypothesis
\eqref{eq:finite-stationarity} has just been verified, and
Lemma~\ref{lem:FK}
gives the deterministic top exponent, the second exponent being its negative by
\eqref{eq:volume}.

It remains to see that this exponent is positive. The fields
$X_0,\ldots,X_r$ admit no common invariant metric on $M$. Indeed, the flow of
$\sin x\,\partial_y$ fixes the points $(0,y)$, and
\[
D_{(0,y)}\phi_t
=\begin{pmatrix}1&0\\ t&1\end{pmatrix},
\qquad
\norm{D_{(0,y)}\phi_t}\ge\sqrt{1+t^{2}} ,
\]
so the operator norm is unbounded as $t\to\infty$. If a metric $g$ were
invariant, then $D\phi_t$ would be a $g$-isometry,
so $\mathcal L_{X_1}g=0$ would force
$\lVert D_{(0,y)}\phi_t\rVert_{g}=1$ for every $t$, a contradiction. By
Theorem~\ref{thm:rigidity-main}\textup{(iii)}, this absence of an invariant
metric is equivalent to $\lambda_1^\epsilon>0$, and Step~4 quantifies it.

\emph{Step 4.} Put $\chi:=z_1^{2}-z_2^{2}$ and set
\[
\psi:=2z_1z_2\,(2+\chi),\qquad F:=2z_1z_2\bigl(1-\tfrac12\chi\bigr).
\]
Since $\chi^{2}+(2z_1z_2)^{2}=1$, $\partial\chi=-2(2z_1z_2)$ and
$\partial(2z_1z_2)=2\chi$,
\[
\partial\psi=4\chi+4\chi^{2}-2,\qquad \partial F=1+2\chi-2\chi^{2}.
\]
By $2z_1^{2}=1+\chi$ and $2z_2^{2}=1-\chi$,
\[
z_1^{2}\,\partial F-\tfrac12z_2^{2}\,\partial\psi
=\frac{(1+\chi)(1+2\chi-2\chi^{2})}{2}
-\frac{(1-\chi)(2\chi+2\chi^{2}-1)}{2}=1 .
\]
Set
\[
\varphi_0=\cos y\,\psi,\qquad
\begin{pmatrix}\varphi_1\\ \varphi_2\end{pmatrix}
=\tfrac14\sin2y\,z_2^{2}\,\partial\psi
\begin{pmatrix}\sin x\\ \cos x\end{pmatrix}
+F\begin{pmatrix}\cos x\\ -\sin x\end{pmatrix},
\qquad
\varphi_3=0 .
\]
The two column vectors in the last display are orthonormal, so
\eqref{eq:kolmogorov-lifts} gives
\begin{equation*}
\widetilde X_0\varphi_0+\sum_{k=1}^{3}\widetilde X_k\varphi_k
=z_1^{2}\,\partial F-\tfrac12z_2^{2}\,\partial\psi=1,
\end{equation*}
so the hypothesis of Theorem~\ref{thm:rigidity-main}\textup{(ii)} holds with
$c_0=1$, the remaining hypotheses of that theorem having been checked in
Steps~2 and~3. The bounds
\[
\norm{\psi}_\infty\le\tfrac52,\qquad
\norm{\partial\psi}_\infty\le6,\qquad
\norm{F}_\infty\le\tfrac54
\]
give
\[
\norm{(\varphi_1,\varphi_2)}_\infty\le\frac{\sqrt{61}}{4},
\qquad
\bigl\lVert(\widetilde X_1\varphi_0,\widetilde X_2\varphi_0)\bigr\rVert_\infty
\le6 ,
\]
hence, by the triangle inequality in $\mathbb R^{2}$, and since the third
summand vanishes ($\widetilde X_3=\partial_x$ by
\eqref{eq:kolmogorov-lifts}, $\varphi_3=0$, and
$\varphi_0=\cos y\,\psi(z)$ does not depend on $x$),
\[
\Bigl\lVert\Bigl(\sum_{k=1}^{3}
\bigl(\varphi_k-\tfrac{\epsilon}{2}\widetilde X_k\varphi_0\bigr)^{2}
\Bigr)^{1/2}\Bigr\rVert_\infty
=\Bigl\lVert\Bigl(\sum_{k=1}^{2}
\bigl(\varphi_k-\tfrac{\epsilon}{2}\widetilde X_k\varphi_0\bigr)^{2}
\Bigr)^{1/2}\Bigr\rVert_\infty
\le\frac{\sqrt{61}}{4}+3\epsilon .
\]
Theorem~\ref{thm:rigidity-main}\textup{(ii)} with $n=2$ and $c_0=1$ therefore
yields
\[
\lambda_1^{\epsilon}\ge
\frac{\epsilon}{\displaystyle4\Bigl(\frac{\sqrt{61}}{4}+3\epsilon\Bigr)^{2}}
=\frac{4\epsilon}{(\sqrt{61}+12\epsilon)^{2}},
\]
which is \eqref{eq:kolmogorov-bound}.

\begin{newrevision}
\emph{Step 5.} We prove \textup{(iii)}. Let $C>0$, put
\[
T(z):=\frac{(z_1,\,4\sqrt C\,z_2)}{\sqrt{z_1^2+16Cz_2^2}},
\qquad\text{for } z=(z_1,z_2)\in\mathbb S^1,
\]
and recall $\psi,F,\partial$ from Step~4. For every smooth $a$ on
$\mathbb S^1$,
\begin{equation}\label{eq:kolmogorov-rescaling}
z_1^2\,\partial(a\circ T)
=4\sqrt C\,\bigl((z_1^2\partial a)\circ T\bigr),
\qquad
z_2^2\,\partial(a\circ T)
=\frac1{4\sqrt C}\,\bigl((z_2^2\partial a)\circ T\bigr).
\end{equation}
Indeed, for $z=(\cos\theta,\sin\theta)$, direct differentiation of $T$
gives the angular derivative $4\sqrt C/(z_1^2+16Cz_2^2)$. Set
\begin{equation}\label{eq:kolmogorov-tests}
\varphi_0:=8C^{3/2}\cos y\,\psi\circ T,\qquad
\binom{\eta_1}{\eta_2}:=\sqrt C\,\cos^2y\,(F\circ T)
\binom{\cos x}{-\sin x},\qquad \eta_3:=0 .
\end{equation}
By \eqref{eq:kolmogorov-lifts}, \eqref{eq:kolmogorov-span} and
\eqref{eq:kolmogorov-rescaling},
\[
\widetilde X_0\varphi_0
=-2C\cos^2y\,\bigl(z_2^2\partial\psi\bigr)\circ T,
\qquad
\widetilde X_1\eta_1+\widetilde X_2\eta_2
=4C\cos^2y\,\bigl(z_1^2\partial F\bigr)\circ T .
\]
Using the identity
$z_1^2\partial F-\tfrac12z_2^2\partial\psi=1$ from Step~4, we obtain
\[
\widetilde X_0\varphi_0+\sum_{k=1}^3\widetilde X_k\eta_k
=4C\cos^2y,
\qquad
\sum_{k=1}^3\eta_k^2
=C\cos^4y\,(F\circ T)^2\le\frac{25}{16}C\cos^4y .
\]

To determine the order, fix $\epsilon>0$, keep $\varphi_0$ from
\eqref{eq:kolmogorov-tests}, and insert the test functions
$\widetilde\eta_k:=\eta_k-\frac\epsilon2\widetilde X_k\varphi_0$ in
\eqref{eq:rigidity-small-noise}. Since
\[
\begin{aligned}
\widetilde{\mathcal L}\varphi_0+\sum_{k=1}^3\widetilde X_k\widetilde\eta_k
&=\widetilde X_0\varphi_0+\frac{\epsilon}{2}\sum_{k=1}^3\widetilde X_k^2\varphi_0
+\sum_{k=1}^3\widetilde X_k\eta_k
-\frac{\epsilon}{2}\sum_{k=1}^3\widetilde X_k^2\varphi_0\\
&=\widetilde X_0\varphi_0+\sum_{k=1}^3\widetilde X_k\eta_k
=4C\cos^2y,
\end{aligned}
\]
inequality \eqref{eq:rigidity-small-noise}, with $n=2$ and
$\int_M\cos^2y\,\dd m=\frac12$, becomes
\begin{equation}\label{eq:kolmogorov-fixed-eps}
\frac{\lambda_1^\epsilon}{\epsilon}
\ge2C-\int_M\max_{z\in\mathbb S_xM}
\sum_{k=1}^3\Bigl(\eta_k-\frac\epsilon2\widetilde X_k\varphi_0\Bigr)^2\dd m .
\end{equation}
By \eqref{eq:kolmogorov-span} and
$\widetilde X_3\varphi_0=\partial_x\varphi_0=0$,
\[
\begin{aligned}
\sum_{k=1}^3|\widetilde X_k\varphi_0|^2
&=|\partial_y\varphi_0|^2+|z_1^2\,\partial\varphi_0|^2\\
&=64C^3\Bigl(\sin^2y\,(\psi\circ T)^2
+16C\cos^2y\,\bigl((z_1^2\partial\psi)\circ T\bigr)^2\Bigr).
\end{aligned}
\]
Using $\|\psi\|_\infty\le\frac52$ and
$\|\partial\psi\|_\infty\le6$ from Step~4, we bound the maximum over
$z\in\mathbb S_xM$ uniformly by
$64C^3(\frac{25}{4}\sin^2y+576C\cos^2y)$. Choose
\[
C:=\frac1{64}\min\{\epsilon^{-2/3},\epsilon^{-1}\};
\]
then $\epsilon^2C^2\le64^{-2}$ and $\epsilon^2C^3\le64^{-3}$, and hence
\begin{equation*}
\begin{aligned}
\frac{\epsilon^2}{4}\int_M\max_{z\in\mathbb S_xM}
\sum_{k=1}^3|\widetilde X_k\varphi_0|^2\,\dd m
&\le50\epsilon^2C^3+72\cdot64\,\epsilon^2C^4\\
&\le\Bigl(\frac{50}{64^2}+\frac{72}{64^2}\Bigr)C
<\frac{2\cdot64}{64^2}C
=\frac{1}{32}C .
\end{aligned}
\end{equation*}
By Young's inequality, the definitions of $\eta_k$, the bound
$\|F\|_\infty\le\frac54$, $\int_M\cos^4y\,\dd m=\frac38$ and the
preceding estimate,
\[
\begin{aligned}
\int_M\max_{z\in\mathbb S_xM}
\sum_{k=1}^3\Bigl(\eta_k-\frac\epsilon2\widetilde X_k\varphi_0\Bigr)^2\dd m
&\le\frac32\int_M\max_{z\in\mathbb S_xM}\sum_{k=1}^3\eta_k^2\,\dd m
+\frac{3\epsilon^2}{4}\int_M\max_{z\in\mathbb S_xM}
\sum_{k=1}^3|\widetilde X_k\varphi_0|^2\dd m\\
&\le\frac32\cdot\frac{25}{16}\cdot\frac38\,C
+3\cdot\frac{1}{32}C<C .
\end{aligned}
\]
Inserting this into \eqref{eq:kolmogorov-fixed-eps} yields
$\lambda_1^\epsilon/\epsilon>2C-C=C>0$, that is,
\[
\lambda_1^\epsilon\ge\epsilon C
=\frac1{64}\min\{\epsilon^{1/3},1\}.
\]

It remains to prove the upper bound. Differentiating
\eqref{eq:kolmogorov-fields}, for the image $(\delta x_t,\delta y_t)$
of a nonzero initial tangent vector we have
\[
\mathrm d(\delta x_t)=\cos y_t\,\delta y_t\,\mathrm dt,
\qquad
\mathrm d(\delta y_t)=\sqrt\epsilon\,\delta x_t
\bigl(\cos x_t\,\mathrm dW_t^1-\sin x_t\,\mathrm dW_t^2\bigr).
\]
There is no additional It\^o drift: $\delta x_t$ has finite variation and
the martingale part of $x_t$ is driven only by $W^3$. Put
\[
E_t:=\epsilon^{2/3}(\delta x_t)^2+(\delta y_t)^2 .
\]
By It\^o's formula,
\[
\mathrm dE_t
=\bigl(2\epsilon^{2/3}\delta x_t\delta y_t\cos y_t
+\epsilon(\delta x_t)^2\bigr)\,\mathrm dt
+2\sqrt\epsilon\,\delta x_t\delta y_t
\bigl(\cos x_t\,\mathrm dW_t^1-\sin x_t\,\mathrm dW_t^2\bigr).
\]
Applying It\^o's formula to $\frac12\log E_t$ then gives
\[
\begin{aligned}
\mathrm d\Bigl[\frac12\log E_t\Bigr]
&=\frac{\epsilon^{2/3}\delta x_t\delta y_t\cos y_t}{E_t}\,\mathrm dt
+\frac{\epsilon(\delta x_t)^2\bigl(\epsilon^{2/3}(\delta x_t)^2-(\delta y_t)^2\bigr)}{2E_t^2}\,\mathrm dt\\
&\quad+\frac{\sqrt\epsilon\,\delta x_t\delta y_t}{E_t}
\bigl(\cos x_t\,\mathrm dW_t^1-\sin x_t\,\mathrm dW_t^2\bigr).
\end{aligned}
\]
The inequalities
\[
2\epsilon^{1/3}|\delta x_t\delta y_t|
\le\epsilon^{2/3}(\delta x_t)^2+(\delta y_t)^2=E_t,
\qquad
\epsilon(\delta x_t)^2\le\epsilon^{1/3}\cdot\epsilon^{2/3}(\delta x_t)^2
\le\epsilon^{1/3}E_t,
\]
together with $|\epsilon^{2/3}(\delta x_t)^2-(\delta y_t)^2|\le E_t$,
show that both drift coefficients are bounded in absolute value by
$\frac12\epsilon^{1/3}$. Since $\cos^2x_t+\sin^2x_t=1$, the quadratic
variation of the martingale term has time derivative
\[
\frac{\epsilon(\delta x_t)^2(\delta y_t)^2}
{\bigl(\epsilon^{2/3}(\delta x_t)^2+(\delta y_t)^2\bigr)^2}
\le\frac{\epsilon^{1/3}}4 .
\]
Integrating, dividing by $t$ and using the strong law of large numbers
for continuous local martingales, we obtain, for each fixed nonzero
initial tangent vector,
\[
\limsup_{t\to\infty}\frac1{2t}\log
\bigl(\epsilon^{2/3}(\delta x_t)^2+(\delta y_t)^2\bigr)
\le\epsilon^{1/3}
\qquad\text{almost surely.}
\]
For fixed $\epsilon$ the weighted norm is equivalent to the Euclidean
norm. Applying this to the initial vectors $e_1,e_2$ and using
$\|D\phi_t\|\le\sqrt2\max_{i=1,2}|D\phi_te_i|$ gives
$\lambda_1^\epsilon\le\epsilon^{1/3}$. Since $\det D\phi_t=1$, the
second exponent is $-\lambda_1^\epsilon$. This proves \eqref{eq:kolmogorov-sharp}
and \textup{(iii)}, and completes the proof.
\end{newrevision}
\end{proof}

\subsection{ABC flows with additive noise}

\rev{The ABC (Arnold--Beltrami--Childress) drifts
\cite{Arnold1965,Childress1970} are the standard Beltrami
test fields of Lagrangian chaos and of the kinematic dynamo problem.}
Let $M=\mathbb R^3/(2\pi\mathbb Z)^3$ have its flat metric and coordinates
$x=(x_1,x_2,x_3)$, set $n=r=3$, and take the three noise fields in
\eqref{eq:sde} to be the coordinate fields
\begin{equation}\label{eq:abc-noise}
X_1(x)=(1,0,0),\qquad X_2(x)=(0,1,0),\qquad X_3(x)=(0,0,1).
\end{equation}
\begin{revision}
The three ABC modes are
\begin{equation*}
M_1=(0,\sin x_1,\cos x_1),\quad
M_2=(\cos x_2,0,\sin x_2),\quad
M_3=(\sin x_3,\cos x_3,0).
\end{equation*}
\end{revision}
For coefficients
$b_1,b_2,b_3\in\mathbb R\setminus\{0\}$ the drift is
\begin{equation}\label{eq:abc-modes}
X_0(x)=b_1M_1(x)+b_2M_2(x)+b_3M_3(x)
=\begin{pmatrix}
b_3\sin x_3+b_2\cos x_2\\
b_1\sin x_1+b_3\cos x_3\\
b_2\sin x_2+b_1\cos x_1
\end{pmatrix}.
\end{equation}
Each mode $M_j$ satisfies $\diver M_j=0$ and
$\operatorname{curl}M_j=M_j$; hence
\[
\diver X_0=0,\qquad\operatorname{curl}X_0=X_0 .
\]

In the kinematic-dynamo picture, a positive top exponent is the mechanism
behind exponential stretching of a weak magnetic field; the next result
shows that additive noise makes the top exponent explicitly positive for
every ABC drift with all three coefficients nonzero.
Theorem~\ref{thm:effective-main} is easy to apply here: the noise is Killing
and the conditional Poincar\'e gap is one. One test function then gives the bound, and no
invariant metric or Poisson problem is needed. \rev{For these drifts with
additive translation noise, by Theorem~\ref{thm:abc-main} below we obtain
explicit two-sided bounds for $\lambda_1^\epsilon$.} Whereas those of
\cite{BBPS} are tied to the stationary density of the drift at hand, the bounds
here are explicit at every noise strength.

\begin{theorem}
\label{thm:abc-reversal}
Let $M=\mathbb R^3/(2\pi\mathbb Z)^3$ be flat, let $r=3$, let
$X_1,X_2,X_3$ be the coordinate fields, and let $X_0$ be a drift of the
form \eqref{eq:abc-modes}. Then for every $\epsilon>0$ and every fixed initial
base point, the full
ordered Lyapunov spectrum exists almost surely, is deterministic and
independent of that point, and satisfies
\begin{equation*}
\bigl(\lambda_1^\epsilon,\lambda_2^\epsilon,\lambda_3^\epsilon\bigr)
=\bigl(\lambda_1^\epsilon,0,-\lambda_1^\epsilon\bigr).
\end{equation*}
\end{theorem}

\begin{proof}
Let $m$ be normalized base volume and
$L^\pm:=\pm X_0+\frac\epsilon2\Delta$, so that $(L^+)^*=L^-$. Since
$\diver X_0=0$ and the $X_k$ are translations, $m$ is stationary for $L^+$.
If $\theta\,\mathrm dm$ is stationary too, testing
$L^-\theta=0$ against $\theta$ gives
\[
0=\int_M\theta\,L^-\theta\,\mathrm dm
=-\frac\epsilon2\|\nabla\theta\|_{L^2(m)}^2,
\]
hence $\theta=1$. So $m$ is the unique stationary probability, and the
$L^+$-process is ergodic.

Time reversal turns the stationary $L^+$-process into the
stationary $L^-$-process, since the generators are adjoint:
\begin{equation*}
(x_{t-s}^{+})_{0\le s\le t}\stackrel{\mathrm{law}}{=}(x_s^{-})_{0\le s\le t}.
\end{equation*}
Since $M_j(x+\pi(1,1,1))=-M_j(x)$ for $j=1,2,3$, the drift satisfies
$X_0(x+\pi(1,1,1))=-X_0(x)$. Hence the translation
$\tau(x)=x+\pi(1,1,1)$ has $D\tau=I$ and $\tau_*X_0=-X_0$, while
$\tau_*X_k=X_k$, and it preserves $m$; so it carries $L^-$-paths to
$L^+$-paths. Composing the two statements, the time-reversed forward path,
translated by the half-period symmetry, is distributed as the forward path,
that is, $\bigl(\tau x^+_{t-s}\bigr)_{0\le s\le t}$ has the same law as
$(x^+_s)_{0\le s\le t}$. Hence the linearization along the reversed path,
which at time $t$ is $(D_x\phi_{t,\omega})^{-1}$, satisfies
\begin{equation}\label{eq:abc-inverse-law}
(D_x\phi_{t,\omega})^{-1}\stackrel{\mathrm{law}}{=}D_x\phi_{t,\omega}.
\end{equation}

Since $\|(D_x\phi_{t,\omega})^{\pm1}\|\le e^{t\|\nabla X_0\|_\infty}$,
Theorem~\ref{thm:met} is applicable, and ergodicity makes the exponents
deterministic for $m$-almost every starting point. By
\eqref{eq:abc-inverse-law} and
$s_i((D_x\phi_{t,\omega})^{-1})=s_{4-i}(D_x\phi_{t,\omega})^{-1}$, for
ordered singular values $s_1\ge s_2\ge s_3$,
\begin{equation*}
\lambda_i^\epsilon=-\lambda_{4-i}^\epsilon,
\qquad\text{so}\qquad
\lambda_2^\epsilon=0,\quad
\lambda_3^\epsilon=-\lambda_1^\epsilon.
\end{equation*}

Fix a starting point $x$ and $\delta>0$. Ellipticity gives
$\operatorname{Law}_x(x_\delta)\ll m$, and the exponents depend only on the
increments after time $\delta$, which are independent of $x_\delta$; being tail
events that hold $m$-almost everywhere, they hold $\PP_x$-almost surely. As
$D_x\phi_{t+\delta,\omega}=D_{x_\delta}\phi_{t,\theta_\delta\omega}\,
D_x\phi_{\delta,\omega}$,
\begin{equation*}
\frac{s_i\bigl(D_{x_\delta}\phi_{t,\theta_\delta\omega}\bigr)}
{\|(D_x\phi_{\delta,\omega})^{-1}\|}
\le s_i(D_x\phi_{t+\delta,\omega})
\le\|D_x\phi_{\delta,\omega}\|\,
s_i\bigl(D_{x_\delta}\phi_{t,\theta_\delta\omega}\bigr),
\end{equation*}
so the exponents of $D_{x_\delta}\phi_{t,\theta_\delta\omega}$ and of
$D_x\phi_{t+\delta,\omega}$ coincide. Hence they exist,
are deterministic, and do not depend on $x$.
\end{proof}

\begin{theorem}
\label{thm:abc-main}
For every drift in \eqref{eq:abc-modes} with all three coefficients
nonzero, consider equation \eqref{eq:sde} with
\eqref{eq:abc-noise}. For every $\epsilon>0$, for every fixed initial base
point the top Lyapunov exponent exists almost surely, is deterministic, and
satisfies
\begin{align}\label{eq:abc-general-lower}
\lambda_1^\epsilon\ge{}&\frac{\epsilon}{3}
\left(\sum_{k=1}^{3}|\nabla X_0(0)X_k(0)|^{-2}\right)^{-2}
\left(\max_{1\le k\le3}|\nabla X_0(0)X_k(0)|\right)^{-2}\notag\\
&\quad\cdot
\left(6\sqrt2\max_{1\le k\le3}|\nabla X_0(0)X_k(0)|
+\epsilon\right)^{-2}>0.
\end{align}
The same exponent satisfies
\begin{equation}\label{eq:abc-general-upper}
\lambda_1^\epsilon
\le\sqrt2\max_{1\le k\le3}|\nabla X_0(0)X_k(0)|,
\qquad
\epsilon\lambda_1^\epsilon
\le12\max_{1\le k\le3}|\nabla X_0(0)X_k(0)|^2.
\end{equation}
\end{theorem}

\begin{proof}
We first verify the hypotheses of Theorem~\ref{thm:effective-main}. We have
$\diver X_0=0$ and $\widetilde X_k=(e_k,0)$; the noise fields are Killing
for the flat metric. Since the flat base volume has total mass $(2\pi)^3$,
\[
\Nav u(z)=\frac1{(2\pi)^3}\int_Mu(x,z)\,\mathrm dx.
\]
It therefore remains to verify \rev{\eqref{eq:parabolic}, \eqref{eq:finite-stationarity} and the
value in \eqref{eq:effective-gap}}. Write $x=(x_1,x_2,x_3)$ and expand
$u(\cdot,z)$ in the Fourier series
\[
u(x,z)=\sum_{\ell\in\mathbb Z^3}\widehat u_\ell(z)e^{i\ell\cdot x},
\qquad\text{where}\quad
\widehat u_\ell(z):=\frac1{(2\pi)^3}\int_Mu(x,z)e^{-i\ell\cdot x}\dd x .
\]
Averaging in $x$ annihilates every $\ell\ne0$, so
$\Nav u=\widehat u_0$ and
\[
u(x,z)-\Nav u(x,z)=\sum_{\ell\ne0}\widehat u_\ell(z)e^{i\ell\cdot x}.
\]
As
$\dd w=\frac{\dd x}{(2\pi)^3}\frac{\dd z}{4\pi}$, Parseval's identity in
$x$ at fixed $z$, followed by integration in $z$, gives
\[
\|u-\Nav u\|_2^2
=\sum_{\ell\ne0}\int_{\mathbb S^2}|\widehat u_\ell(z)|^2\,\frac{\dd z}{4\pi}.
\]
Since $|\ell|^2\ge1$ for every $\ell\in\mathbb Z^3\setminus\{0\}$,
\[
\|u-\Nav u\|_2^2
\le\sum_{\ell\ne0}|\ell|^2\int_{\mathbb S^2}|\widehat u_\ell(z)|^2\,\frac{\dd z}{4\pi}
=\sum_{\ell\ne0}\sum_{k=1}^3\ell_k^2
 \int_{\mathbb S^2}|\widehat u_\ell(z)|^2\,\frac{\dd z}{4\pi}
=\sum_{k=1}^3\|\widetilde X_ku\|_2^2,
\]
where the last equality uses $\widetilde X_k=\partial_{x_k}$, which
multiplies the $\ell$-th Fourier coefficient by $i\ell_k$. There is
equality throughout for $u=\sin x_1$; since $\Nav u=0$ and
$\|u\|_2^2$ equals the right-hand side for that function, the infimum in
\eqref{eq:effective-gap} equals $1$.

Since $[\widetilde X_i,\widetilde X_j]=0$ by \eqref{eq:prelim-lift}, the
three noise fields already span every horizontal vector; it remains to
obtain the vertical direction $z^\perp$ from brackets with
$\widetilde X_0$. Since $X_0=\sum_ib_iM_i$ with $M_i$ depending on
$x_i$ only,
\[
\partial_k\nabla X_0=-b_kM_k\otimes e_k,
\qquad
\partial_k^2\nabla X_0=-b_k(\partial_kM_k)\otimes e_k .
\]
In the flat
trivialization $\widetilde X_k=(e_k,0)$ and
$\widetilde X_0=(X_0,\Pi_z\nabla X_0z)$, so differentiating in $x_k$ gives
\[
[\widetilde X_k,\widetilde X_0]
=\bigl(\partial_kX_0,\ \Pi_z(\partial_k\nabla X_0)z\bigr),
\qquad
[\widetilde X_k,[\widetilde X_k,\widetilde X_0]]
=\bigl(\partial_k^2X_0,\ \Pi_z(\partial_k^2\nabla X_0)z\bigr).
\]
The horizontal parts lie in the noise span, so only the vertical parts
$\Pi_z(\partial_k\nabla X_0)z$ and $\Pi_z(\partial_k^2\nabla X_0)z$ matter.
It remains to show that at each point these span $z^\perp$.

At each $x_k$ the vectors $M_k$ and $\partial_kM_k$ form an orthonormal
basis of $\operatorname{span}\{e_i:i\ne k\}$, so
\[
\operatorname{span}_{x_k}\{\partial_k\nabla X_0,\partial_k^2\nabla X_0\}
=\operatorname{span}\{E_{ik}:i\ne k\},
\qquad
\Pi_zE_{ik}z=z_k\Pi_ze_i ,
\]
where $E_{ik}$ is the elementary matrix. Hence, up to the nonzero factor
$-b_k$, the brackets furnish the vertical vectors $z_k\Pi_ze_i$, $i\ne k$.
Fix $k$ with $z_k\ne0$, possible since $|z|=1$. If
$\sum_{i\ne k}\lambda_i\Pi_ze_i=0$, then
$\sum_{i\ne k}\lambda_ie_i=tz$ for some $t\in\mathbb R$; comparing $k$-th
coordinates gives $t=0$, hence $\lambda_i=0$. Thus $\Pi_ze_i$, $i\ne k$,
are independent, and as two vectors in the two-dimensional space
$z^\perp$ they span it; so \rev{\eqref{eq:parabolic} holds}.

By \eqref{eq:parabolic}, compact Krylov--Bogolyubov averaging \cite{KrylovBogolyubov}
gives a stationary probability $\mu$, and H\"ormander regularity makes its
density $f^\epsilon$ smooth and nonnegative. It remains to obtain full support,
which then upgrades nonnegativity to strict positivity by
Lemma~\ref{lem:strict-positivity}.

\begin{revision}
Let $K:=\operatorname{supp}\mu$.
\emph{First, $K$ is forward invariant.} If $O\subseteq\SM$ is open and
disjoint from $K$, stationarity gives
$\int_{\SM}P_t(w,O)\dd\mu(w)=0$; the integrand is nonnegative and, by the
Feller property, lower semicontinuous, so it vanishes on $K$. By the
Stroock--Varadhan support theorem every Stratonovich controlled path started
in $K$ stays in $K$; with the zero control, the flow of $\widetilde X_0$
preserves $K$.

\emph{Second, all base translations preserve $K$.} Here
$\widetilde X_k=(\partial_{x_k},0)$ for $k=1,2,3$. Since $\mathbb T^3$
and $\mathbb S^2$ are compact, the lifted drift $\widetilde X_0^\epsilon$
is bounded on $\SM$. For fixed $\epsilon>0$ and $a\in\mathbb R^3$, take
the constant control with components
$u_k=a_k/(\sqrt\epsilon\,\delta)$. During time $\delta$ it produces the
noise displacement $\sqrt\epsilon\,u_k\,\delta=a_k$, while the bounded
lifted drift contributes an error $O(\delta)$ in base and fiber. Letting
$\delta\to0$ and using that
$K$ is closed gives $(x+a,z)\in K$ for $(x,z)\in K$, and applying this to
$-a$ shows that every translation of the base preserves $K$. Since
$X_0(x+\pi(1,1,1))=-X_0(x)$ and $D\tau=I$ for
$\tau(x,z)=(x+\pi(1,1,1),z)$, the map $\tau$ is such a translation and
satisfies $\tau_*\widetilde X_0=-\widetilde X_0$; conjugating the forward flow
of $\widetilde X_0$ by $\tau$ therefore shows that the backward flow preserves
$K$ as well.

\emph{Third, $K=\SM$.} By \eqref{eq:parabolic} the fields
$\widetilde X_0,\ldots,\widetilde X_3$ generate a bracket module that spans
$T_w\SM$ at every $w$, so each orbit of the group generated by their two-sided
flows is open. The manifold $\SM=\mathbb T^3\times\mathbb S^2$ is connected,
so there is a single orbit and $K=\SM$.
\end{revision}

Lemma~\ref{lem:strict-positivity} then gives $f^\epsilon>0$ on $\SM$, and
Lemma~\ref{lem:density}\textup{(iii)} makes $f^\epsilon\dd w$ the unique
stationary probability, hence \eqref{eq:finite-stationarity} holds.

For the lower bound, put $z_k:=\langle z,e_k\rangle$,
$b_*:=\max_{1\le k\le3}|b_k|$. The test function is
$u:=-\diver\widetilde X_0=3\langle z,\nabla X_0z\rangle$. Since
$\nabla_zu=3(\nabla X_0+\nabla X_0^T)z$, we obtain by the chain rule
\[
\widetilde X_0u
=X_0\cdot\nabla_xu
+3\left(|\nabla X_0z|^2+\langle z,(\nabla X_0)^2z\rangle
-2\langle z,\nabla X_0z\rangle^2\right).
\]
The three estimates below pair the sine
and cosine components in the Haar average $\Nav$ of
Lemma~\ref{lem:effective-noise-average}\textup{(ii)}.
In the first estimate, with $M_k':=\partial_kM_k$, the $k$-th diagonal
factor averages to $\Nav(|M_k'|^2)=1$, while each cross term is a
product of two zero-mean functions of distinct variables:
\begin{equation}\label{eq:abc-first}
\Nav(|\nabla X_0z|^2)
=\sum_{k=1}^3b_k^2z_k^2\,\Nav\bigl(|M_k'|^2\bigr)
+2\sum_{j<k}b_jb_kz_jz_k\,\Nav\bigl(\langle M_j',M_k'\rangle\bigr)
=\sum_{k=1}^3b_k^2z_k^2.
\end{equation}
In the second estimate, every summand carries the factor
$\langle e_j,M_k'\rangle$, which vanishes identically when $j=k$ and is
a zero-mean function of $x_k$ when $j\ne k$:
\begin{equation}\label{eq:abc-second}
\Nav\langle z,(\nabla X_0)^2z\rangle
=\sum_{j,k=1}^3b_jb_kz_k\,
\Nav\bigl(\langle z,M_j'\rangle\langle e_j,M_k'\rangle\bigr)=0.
\end{equation}
In the third estimate the cross terms again vanish; since $M_k'$ is a unit
vector orthogonal to $e_k$ that runs once round the circle $e_k^\perp$ as
$x_k$ varies, the average in $x_k$ of $\langle z,M_k'\rangle^2$ is half the
squared length of the projection of $z$ onto $e_k^\perp$, that is
$\frac12(1-z_k^2)$, so
\begin{equation}\label{eq:abc-third}
\begin{aligned}
\Nav\bigl(\langle z,\nabla X_0z\rangle^2\bigr)
&=\sum_{k=1}^3b_k^2z_k^2\,\Nav\bigl(\langle z,M_k'\rangle^2\bigr)
=\frac12\sum_{k=1}^3b_k^2z_k^2\bigl(1-z_k^2\bigr).
\end{aligned}
\end{equation}
Here
$\Nav(X_0\cdot\nabla_xu)
=(2\pi)^{-3}\int_M\diver(X_0u)\,\mathrm dx=0$ because
$\diver X_0=0$, while
\eqref{eq:abc-first}, \eqref{eq:abc-second} and \eqref{eq:abc-third}
evaluate the three averaged terms:
\[
\begin{aligned}
\Nav(\widetilde X_0u)
&=\Nav(X_0\cdot\nabla_xu)
+3\Bigl(\Nav(|\nabla X_0z|^2)+\Nav\langle z,(\nabla X_0)^2z\rangle
-2\Nav\bigl(\langle z,\nabla X_0z\rangle^2\bigr)\Bigr)\\
&=3\left(\sum_{k=1}^3b_k^2z_k^2
-\sum_{k=1}^3b_k^2z_k^2\left(1-z_k^2\right)\right)
=3\sum_{k=1}^3b_k^2z_k^4
\ge\frac{3}{\sum_{k=1}^3b_k^{-2}},
\end{aligned}
\]
the last step being Cauchy--Schwarz,
\[
1=\Bigl(\sum_kz_k^2\Bigr)^2
=\Bigl(\sum_k|b_k|z_k^2\cdot\frac1{|b_k|}\Bigr)^2
\le\Bigl(\sum_kb_k^2z_k^4\Bigr)\Bigl(\sum_kb_k^{-2}\Bigr),
\]
with equality at $z_k^2=b_k^{-2}/\sum_jb_j^{-2}$. Hence $v:=\frac13\Bigl(\sum_kb_k^{-2}\Bigr)u$ satisfies
$\Nav(\widetilde X_0v)\ge1$, which is the witness condition
\eqref{eq:effective-witness}.

Since
$X_0=\sum_ib_iM_i$ and $\widetilde X_k=\partial_k$,
\begin{equation}\label{eq:abc-elementary}
|X_0|^2\le2\sum_{k=1}^3b_k^2\le6b_*^2,\qquad
|\nabla X_0z|^2\le2\sum_{k=1}^3b_k^2z_k^2\le2b_*^2,\qquad
|u|\le3\sqrt2b_*,
\end{equation}
and
\begin{equation}\label{eq:abc-derivatives}
|\widetilde X_ku|^2\le9b_k^2z_k^2\left(1-z_k^2\right),
\qquad
\sum_{k=1}^3|\widetilde X_ku|^2
\le9b_*^2\Bigl(1-\sum_kz_k^4\Bigr)\le6b_*^2.
\end{equation}
The chain rule yields
\[
\widetilde X_0u=X_0\cdot\nabla_xu
+3\langle\Pi_z\nabla X_0z,\nabla X_0z\rangle
+3\langle z,\nabla X_0\Pi_z\nabla X_0z\rangle,
\]
and hence, by \eqref{eq:abc-elementary} and \eqref{eq:abc-derivatives},
\begin{equation}\label{eq:abc-norm}
\|\widetilde X_0u\|_\infty
\le6b_*^2+6\|\nabla X_0\|^2
\le6b_*^2+12b_*^2=18b_*^2.
\end{equation}
Since $\operatorname{supp}\widehat u
\subset\{\pm e_1,\pm e_2,\pm e_3\}$, one has
$\sum_k\widetilde X_k^2u=-u$, and hence, by \eqref{eq:abc-norm} and
\eqref{eq:abc-elementary},
\[
\|\widetilde{\mathcal L}u\|_\infty
\le\|\widetilde X_0u\|_\infty+\tfrac\epsilon2\|u\|_\infty
\le18b_*^2+\frac{3\sqrt2}{2}\epsilon b_*
=\frac{3\sqrt2}{2}b_*\left(6\sqrt2b_*+\epsilon\right).
\]
As $v=cu$ with
$c:=\frac13\bigl(\sum_kb_k^{-2}\bigr)$ and $[a]\le2\|a\|_\infty$ for
every $a$,
\[
[\widetilde{\mathcal L}v]
=c\,[\widetilde{\mathcal L}u]
\le2c\|\widetilde{\mathcal L}u\|_\infty
=\frac23\Bigl(\sum_kb_k^{-2}\Bigr)\|\widetilde{\mathcal L}u\|_\infty .
\]
By Theorem~\ref{thm:effective-main} with the witness $v$, $\gamma=1$ and
$n=3$ we then obtain
\[
\lambda_1^\epsilon
\ge\frac{2\epsilon}
 {3\,[\widetilde{\mathcal L}v]^2}
\ge\frac{3\epsilon}{2\bigl(\sum_kb_k^{-2}\bigr)^2\|\widetilde{\mathcal L}u\|_\infty^2}
\ge\frac{\epsilon}{3\bigl(\sum_kb_k^{-2}\bigr)^2b_*^2\left(6\sqrt2b_*+\epsilon\right)^2},
\]
which is \eqref{eq:abc-general-lower}.

For the upper bound, by the Furstenberg--Khasminskii formula,
\[
\lambda_1^\epsilon
=\int_{\SM}\langle z,\nabla X_0z\rangle f^\epsilon\dd w
=\frac13\int_{\SM}uf^\epsilon\dd w
\le\sqrt2b_* .
\]
Applying it to $\widetilde{\mathcal L}u$ and using
$\widetilde{\mathcal L}^*f^\epsilon=0$ gives
\[
\lambda_1^\epsilon
=\frac13\int_{\SM}u\,f^\epsilon\dd w
=\frac2{3\epsilon}\int_{\SM}\widetilde X_0u\,f^\epsilon\dd w
\le\frac{12b_*^2}{\epsilon}.
\]
This proves \eqref{eq:abc-general-upper}. Finally, the full support $K=\SM$
obtained above does not depend on the value of $\epsilon$: rescaling a control
by $\sqrt{\epsilon_0/\epsilon}$ produces the same controlled path for the
intensity $\epsilon_0$, so a support computed at one positive intensity is
forward invariant at every other one. Hence it suffices to verify
\eqref{eq:finite-stationarity} once, and
Lemma~\ref{lem:density}\textup{(iii)} then identifies the stationary
probability for all $\epsilon>0$. This completes the proof.
\end{proof}

\begin{remark}
The constants in \eqref{eq:abc-general-lower} and
\eqref{eq:abc-general-upper} are explicit functions of $b_*$ and $\sum_kb_k^{-2}$,
hence of the velocity field, and contain no unknown stationary density.
For $b_1=b_2=b_3=1$, where $b_*=1$ and $\sum_kb_k^{-2}=3$, they become
\[
\frac{\epsilon}{27\left(6\sqrt2+\epsilon\right)^2}
\le\lambda_1^\epsilon
\le\min\left\{\sqrt2,\ \frac{12}{\epsilon}\right\},
\qquad\epsilon>0,
\]
so that $\lambda_1^\epsilon\asymp\epsilon^{-1}$ at large noise. The
bounds are uniform on every coefficient set bounded above and away from
zero; for $|b_k|\in[1/2,2]$, where $b_*\le2$ and $\sum_kb_k^{-2}\le12$, they read
\[
\frac{\epsilon}{1728\left(12\sqrt2+\epsilon\right)^2}
\le\lambda_1^\epsilon
\le\min\left\{2\sqrt2,\ \frac{48}{\epsilon}\right\}.
\]
\end{remark}

\appendix
\section{Weakly dissipative Euler systems}\label{app:euler}

\begin{newrevision}
In this appendix we show that the divergence criterion of
Theorem~\ref{thm:rigidity-main}\textup{(iv)} is not restricted to the
compact setting: it recovers the divergence result of Bedrossian,
Blumenthal and Punshon-Smith \cite[Theorem~C]{BBPS} for weakly dissipative
Euler-type systems. Here the base manifold is $\mathbb R^n$ with $n\ge2$;
the role of normalized volume is played by stationary probability
measures of the base process.

Following the small-noise scaling of \cite[eq.~(1.8)]{BBPS}, let $A$ be
a real symmetric negative definite $n\times n$ matrix, let
$X_1,\ldots,X_r\in\mathbb R^n$ be constant vectors, and let
$B:\mathbb R^n\times\mathbb R^n\to\mathbb R^n$ be bilinear satisfying
\begin{equation}\label{eq:euler-assumptions}
B\not\equiv0,\qquad \diver\bigl(B(x,x)\bigr)=0,\qquad
\langle B(x,x),x\rangle=0\quad(x\in\mathbb R^n).
\end{equation}
Consider
\begin{equation}\label{eq:euler-sde}
\mathrm dx_t^\epsilon
=\bigl(B(x_t^\epsilon,x_t^\epsilon)+\epsilon Ax_t^\epsilon\bigr)\,\mathrm dt
+\sqrt\epsilon\sum_{k=1}^rX_k\,\mathrm dW_t^k,
\qquad 0<\epsilon\le1.
\end{equation}
The rescaling from \cite[eq.~(1.7)]{BBPS} to \eqref{eq:euler-sde}
replaces $\epsilon$ by $\epsilon^{3/2}$ and multiplies the top exponent by
$\sqrt\epsilon$, so the ratio of exponent to parameter is unchanged; see
\cite[Remark~1.1]{BBPS}. Put
\[
X_0(x):=B(x,x),\qquad X_0^\epsilon(x):=B(x,x)+\epsilon Ax;
\]
then
\[
\diver X_0=0,\qquad
\langle X_0(x),x\rangle=0\quad(x\in\mathbb R^n).
\]
The damping contributes divergence $\epsilon\operatorname{tr}A$; that is,
$\diver X_0^\epsilon=\epsilon\operatorname{tr}A$. On
$\mathbb S\mathbb R^n=\mathbb R^n\times\mathbb S^{n-1}$, by
\eqref{eq:lift},
\begin{equation}\label{eq:euler-lifts}
\begin{aligned}
\widetilde X_0(x,z)&=\bigl(B(x,x),\ \Pi_z(B(x,z)+B(z,x))\bigr),\\
\widetilde X_0^\epsilon(x,z)&=\widetilde X_0(x,z)
+\epsilon\bigl(Ax,\ \Pi_zAz\bigr),\\
\widetilde X_k(x,z)&=(X_k,0),\qquad 1\le k\le r .
\end{aligned}
\end{equation}

In the proposition below, for $0<\epsilon<1$ let $\mu^\epsilon$ denote
the base marginal of $f^\epsilon\,\mathrm dq$, where $\mathrm dq$ is
Lebesgue measure on $\mathbb S\mathbb R^n$ and $f^\epsilon$ is the
stationary probability density of the lifted process, and let $\mu^1$
denote any stationary probability measure of the base process at
$\epsilon=1$.

\begin{proposition}\label{prop:euler-divergence}
Assume that the fields
$\widetilde X_0^\epsilon,\widetilde X_1,\ldots,\widetilde X_r$ satisfy
the parabolic H\"ormander condition on $\mathbb S\mathbb R^n$ uniformly
in $0<\epsilon<1$ in the sense of \cite[Definition~4.1]{BBPS}, and that
for each $0<\epsilon<1$ the lifted process has a unique stationary
probability density $f^\epsilon$. Then for every $C>0$ there exist
$\varphi_0,\eta_1,\ldots,\eta_r\in C_c^\infty(\mathbb S\mathbb R^n;\mathbb R)$,
independent of $\epsilon$, such that
\begin{equation}\label{eq:euler-test}
\inf_{0<\epsilon\le1}\int_{\mathbb R^n}\min_{z\in\mathbb S^{n-1}}
\Bigl[\widetilde X_0\varphi_0
+\sum_{k=1}^r\bigl(\widetilde X_k\eta_k-\eta_k^2\bigr)\Bigr](x,z)\,
\mathrm d\mu^\epsilon(x)>C.
\end{equation}
\end{proposition}

\begin{proof}
\emph{Step 1.} Fix $0<\epsilon\le1$ and write
$x_t^\epsilon$ for the solution of \eqref{eq:euler-sde} starting at
$x$. By \eqref{eq:euler-assumptions},
\begin{equation}\label{eq:euler-moment-sde}
\mathrm d|x_t^\epsilon|^2
=\epsilon\Bigl(2\langle Ax_t^\epsilon,x_t^\epsilon\rangle
+\sum_{k=1}^r|X_k|^2\Bigr)\mathrm dt
+2\sqrt\epsilon\sum_{k=1}^r
\langle x_t^\epsilon,X_k\rangle\,\mathrm dW_t^k .
\end{equation}
Let
$\tau_R:=\inf\{s\ge0:|x_s^\epsilon|\ge R\}$ be the first exit time from
the ball of radius $R$. Up to the stopping time $t\wedge\tau_R$ the
process is bounded, so the stochastic integral in
\eqref{eq:euler-moment-sde} is a true martingale and has zero
expectation. Hence
\[
\E_x|x_{t\wedge\tau_R}^\epsilon|^2
=|x|^2+\epsilon\,\E_x\int_0^{t\wedge\tau_R}
\Bigl(2\langle Ax_s^\epsilon,x_s^\epsilon\rangle
+\sum_{k=1}^r|X_k|^2\Bigr)\,\mathrm ds .
\]
Since $A$ is negative definite, $\langle Ax,x\rangle\le0$, and therefore
\[
\E_x|x_{t\wedge\tau_R}^\epsilon|^2
\le |x|^2+\epsilon t\sum_{k=1}^r|X_k|^2 .
\]
On the event $\{\sup_{0\le s\le t}|x_s^\epsilon|\ge R\}$ one has
$|x_{t\wedge\tau_R}^\epsilon|\ge R$. Thus Markov's inequality gives
\[
\mathbb P_x\Bigl(\sup_{0\le s\le t}|x_s^\epsilon|\ge R\Bigr)
\le\frac{|x|^2+\epsilon t\sum_{k=1}^r|X_k|^2}{R^2},
\]
so $R\to\infty$ shows that the solution does not explode.

For the second estimate, drop the nonnegative term
$\E_x|x_{t\wedge\tau_R}^\epsilon|^2$ from the stopped identity and
bound the integral of $\sum_{k=1}^r|X_k|^2$ by
$t\sum_{k=1}^r|X_k|^2$:
\[
2\epsilon\,\E_x\int_0^{t\wedge\tau_R}
\langle-Ax_s^\epsilon,x_s^\epsilon\rangle\,\mathrm ds
\le |x|^2+\epsilon t\sum_{k=1}^r|X_k|^2 .
\]
Since the solution does not explode, $t\wedge\tau_R\to t$ almost surely
as $R\to\infty$. Since $-A$ is positive definite,
$\langle-Ax,x\rangle\ge0$. Fatou's lemma therefore yields
\[
2\epsilon\int_0^t\E_x
\langle-Ax_s^\epsilon,x_s^\epsilon\rangle\,\mathrm ds
\le |x|^2+\epsilon t\sum_{k=1}^r|X_k|^2 .
\]
Dividing by $2\epsilon t$ gives
\[
\frac1t\int_0^t\E_x\langle-Ax_s^\epsilon,x_s^\epsilon\rangle\,\mathrm ds
\le\frac{|x|^2}{2\epsilon t}
+\frac12\sum_{k=1}^r|X_k|^2 .
\]
Since $-A$ is positive definite, the time averages of the laws of
$x_s^\epsilon$, $0\le s\le t$, are uniformly tight for $t\ge1$. By the
Feller property, every weak limit as $t\to\infty$ is stationary, so at
$\epsilon=1$ one may choose a stationary probability $\mu^1$.

For every $R>0$, apply It\^o's formula to
$h_R(x):=R\bigl(1-e^{-|x|^2/R}\bigr)$, use stationarity of
$\mu^\epsilon$ and \eqref{eq:euler-moment-sde}; the contribution of
$B(x,x)$ vanishes by \eqref{eq:euler-assumptions}, and dividing by
$\epsilon$ gives
\[
2\int_{\mathbb R^n}e^{-|x|^2/R}\langle-Ax,x\rangle\,
\mathrm d\mu^\epsilon(x)
=\int_{\mathbb R^n}e^{-|x|^2/R}
\sum_{k=1}^r\Bigl(|X_k|^2-\frac2R\langle x,X_k\rangle^2\Bigr)
\,\mathrm d\mu^\epsilon(x).
\]
Letting $R\to\infty$, monotone convergence on the left and dominated
convergence on the right (using
$|x|^2e^{-|x|^2/R}/R\le e^{-1}$) yield
\begin{equation}\label{eq:euler-moment}
\int_{\mathbb R^n}\langle-Ax,x\rangle\,\mathrm d\mu^\epsilon(x)
=\frac12\sum_{k=1}^r|X_k|^2,
\qquad 0<\epsilon\le1 .
\end{equation}
Let $\mathcal K$ be the set of Borel probability measures $\nu$ on
$\mathbb S\mathbb R^n$ satisfying
\begin{equation}\label{eq:euler-K}
\int_{\mathbb S\mathbb R^n}\langle-Ax,x\rangle\,\mathrm d\nu(x,z)
\le\frac12\sum_{k=1}^r|X_k|^2 .
\end{equation}
Since $-A$ is positive definite, \eqref{eq:euler-K} bounds
$\int|x|^2\,\mathrm d\nu$; hence $\mathcal K$ is uniformly tight.
The left-hand side of \eqref{eq:euler-K} is lower semicontinuous under
weak convergence, so $\mathcal K$ is a nonempty compact convex set.

\emph{Step 2.} Suppose that \eqref{eq:euler-test} fails for some $C>0$.
For
$\psi=(\varphi_0,\eta_1,\ldots,\eta_r)\in
C_c^\infty(\mathbb S\mathbb R^n;\mathbb R)^{r+1}$ write
\[
F_\psi:=\widetilde X_0\varphi_0
+\sum_{k=1}^r\bigl(\widetilde X_k\eta_k-\eta_k^2\bigr).
\]
For each $\epsilon\in(0,1]$, choose a Borel measurable minimizer
$z_\psi(x)$ of $F_\psi(x,\cdot)$ on every fiber
$\{x\}\times\mathbb S^{n-1}$, and let $\nu$ be the lift of
$\mu^\epsilon$ via $x\mapsto(x,z_\psi(x))$. By
\eqref{eq:euler-moment}, $\nu\in\mathcal K$ and
\[
\int_{\mathbb S\mathbb R^n}F_\psi\,\mathrm d\nu
=\int_{\mathbb R^n}\min_{z\in\mathbb S^{n-1}}F_\psi(x,z)\,
\mathrm d\mu^\epsilon(x).
\]
By the assumed failure of \eqref{eq:euler-test}, for every $\psi$
\[
\inf_{0<\epsilon\le1}\int_{\mathbb R^n}\min_{z\in\mathbb S^{n-1}}
F_\psi(x,z)\,\mathrm d\mu^\epsilon(x)\le C .
\]
Fix $\delta>0$. For every $\psi$ we can choose
$\epsilon=\epsilon(\psi,\delta)\in(0,1]$ such that the integral on the
left is less than $C+\delta$; lifting $\mu^\epsilon$ as above gives
$\nu_{\psi,\delta}\in\mathcal K$ with
$\int_{\mathbb S\mathbb R^n}F_\psi\,\mathrm d\nu_{\psi,\delta}<C+\delta$.
Hence $\inf_{\nu\in\mathcal K}\int F_\psi\,\mathrm d\nu\le C+\delta$ for
every $\psi$, so
\[
\sup_\psi\inf_{\nu\in\mathcal K}
\int_{\mathbb S\mathbb R^n}F_\psi\,\mathrm d\nu\le C+\delta .
\]
Letting $\delta\to0$ gives the same inequality with $C$ in place of
$C+\delta$.
Give $C_c^\infty(\mathbb S\mathbb R^n;\mathbb R)$ the norm
$a\mapsto\|a\|_\infty+\sum_{i=0}^r\|\widetilde X_ia\|_\infty$, and
equip the product with the sum of these norms. For fixed $\nu$, the map
$\psi\mapsto\int F_\psi\,\mathrm d\nu$ is concave and continuous (affine
in $\varphi_0$ and quadratic with negative leading term in each
$\eta_k$); for fixed $\psi$, the map
$\nu\mapsto\int F_\psi\,\mathrm d\nu$ is affine and continuous on
$\mathcal K$. Sion's minimax theorem \cite{Sion} therefore gives
\begin{equation}\label{eq:euler-minimax}
\min_{\nu\in\mathcal K}\sup_\psi\int_{\mathbb S\mathbb R^n}
F_\psi\,\mathrm d\nu\le C .
\end{equation}
As a supremum of continuous affine functions in $\nu$, the function being
minimized in \eqref{eq:euler-minimax} is lower semicontinuous; since
$\mathcal K$ is compact, the minimum is attained. Fix a minimizer $\nu$; then
$\int F_\psi\,\mathrm d\nu\le C$ for every $\psi$.

Taking $\psi=(\lambda\varphi_0,0,\ldots,0)$ gives
$\lambda\int\widetilde X_0\varphi_0\,\mathrm d\nu\le C$ for all
$\lambda\in\mathbb R$. Letting $\lambda\to\pm\infty$ yields
\begin{equation}\label{eq:euler-X0}
\int_{\mathbb S\mathbb R^n}\widetilde X_0\varphi_0\,\mathrm d\nu=0,
\qquad \varphi_0\in C_c^\infty(\mathbb S\mathbb R^n;\mathbb R).
\end{equation}
Next fix $1\le k\le r$ and take $\psi$ with only the $k$-th component
nonzero, equal to $t\eta_k$. Put
$A:=\int\widetilde X_k\eta_k\,\mathrm d\nu$ and
$B:=\int\eta_k^2\,\mathrm d\nu\ge0$. Then $tA-t^2B\le C$ for every
$t\in\mathbb R$. If $B=0$, then $tA\le C$ for all $t\in\mathbb R$,
which forces $A=0$; if $B>0$, taking $t=A/(2B)$ gives $A^2\le4BC$. Thus
\begin{equation}\label{eq:euler-Xk}
\Bigl|\int_{\mathbb S\mathbb R^n}\widetilde X_k\eta_k\,\mathrm d\nu\Bigr|^2
\le4C\int_{\mathbb S\mathbb R^n}\eta_k^2\,\mathrm d\nu,
\qquad 1\le k\le r .
\end{equation}

\emph{Step 3.} Let $\widetilde\phi_t^i$ be the
deterministic flow of $\widetilde X_i$ ($0\le i\le r$). The flow
$\widetilde\phi_t^0$ is complete because $\langle X_0(x),x\rangle=0$
keeps $|x|$ constant in $\mathbb R^n$, and
$\widetilde\phi_t^k(x,z)=(x+tX_k,z)$ for $k\ge1$ by
\eqref{eq:euler-lifts}. For
$a\in C_c^\infty(\mathbb S\mathbb R^n)$,
\[
\frac{\mathrm d}{\mathrm dt}\int_{\mathbb S\mathbb R^n}
a\circ\widetilde\phi_t^i\,\mathrm d\nu
=\int_{\mathbb S\mathbb R^n}
\widetilde X_i(a\circ\widetilde\phi_t^i)\,\mathrm d\nu .
\]
By \eqref{eq:euler-X0}, this derivative vanishes for $i=0$; by
\eqref{eq:euler-Xk} its absolute value is at most
$2\sqrt C\,\|a\circ\widetilde\phi_t^k\|_{L^2(\nu)}
\le2\sqrt C\,\|a\|_\infty$ for $i=k\ge1$. Hence
\begin{equation}\label{eq:euler-TV}
(\widetilde\phi_t^0)_\#\nu=\nu,\qquad
\bigl\|(\widetilde\phi_t^k)_\#\nu-\nu\bigr\|_{\mathrm{TV}}
\le2\sqrt C\,|t|,\quad 1\le k\le r .
\end{equation}
Since pushforward is a contraction in total variation, for every finite
sequence $(i_1,\ldots,i_N)$ and every $(t_1,\ldots,t_N)$,
\begin{equation}\label{eq:euler-TVN}
\bigl\|(\widetilde\phi_{t_N}^{i_N}\circ\cdots\circ
\widetilde\phi_{t_1}^{i_1})_\#\nu-\nu\bigr\|_{\mathrm{TV}}
\le2\sqrt C\sum_{j=1}^N|t_j| .
\end{equation}

The uniform parabolic H\"ormander condition and \eqref{eq:euler-lifts}
give, by letting $\epsilon\to0$ in the uniform bracket estimates
of \cite[Definition~4.1]{BBPS},
\begin{equation}\label{eq:euler-Lie}
\operatorname{Lie}\{\widetilde X_0,\ldots,\widetilde X_r\}(w)
=T_w\mathbb S\mathbb R^n,\qquad w\in\mathbb S\mathbb R^n .
\end{equation}
Indeed, brackets of
$\widetilde X_0^\epsilon,\widetilde X_1,\ldots,\widetilde X_r$ depend
smoothly on $\epsilon$ and tend to the corresponding brackets of
$\widetilde X_0,\widetilde X_1,\ldots,\widetilde X_r$; a fixed bracket
length and a uniform spanning lower bound on compact sets therefore
survive the limit. By \eqref{eq:euler-Lie}, $X_0$ cannot vanish
identically, since otherwise all the lifted fields in \eqref{eq:euler-Lie}
would be constant and horizontal and could not span the tangent space for
$n\ge2$.

Fix $w\in\mathbb S\mathbb R^n$. By \eqref{eq:euler-Lie} and Sussmann's
orbit theorem \cite{Sussmann1973}, there exist a finite sequence
$(i_1,\ldots,i_N)$ and a reference time $\tau\in\mathbb R^N$ such that
the endpoint map
\begin{equation}\label{eq:euler-endpoint}
\Phi(t_1,\ldots,t_N):=
\bigl(\widetilde\phi_{t_N}^{i_N}\circ\cdots\circ
\widetilde\phi_{t_1}^{i_1}\bigr)(w)
\end{equation}
satisfies $\operatorname{rank}\mathrm D\Phi(\tau)=2n-1$. By continuity,
some $(2n-1)\times(2n-1)$ minor of $\mathrm D\Phi$ remains nonzero at
$\tau$ for all starting points in a neighborhood $U$ of $w$.

For every $w\in U$, let $\Phi_w$ denote the endpoint map obtained from
\eqref{eq:euler-endpoint} with this starting point. The zero-damping
lifted fields are real analytic and have complete flows: the flow of
$\widetilde X_0$ keeps $|x|$ constant, while the flows of $\widetilde X_k$
are translations. Consequently $\Phi_w$ is real analytic in
$(t_1,\ldots,t_N)$, and the minor chosen above is a real-analytic
function which is nonzero at $\tau$, hence not identically zero. Its zero
set is therefore a Lebesgue-null set; outside this set, $\Phi_w$ has full
rank $2n-1$ throughout every sufficiently small time box. At each such
point, the constant-rank theorem puts $\Phi_w$ in the form of a
coordinate projection in suitable local coordinates. Covering the
complement of the zero set by countably many such coordinate
neighborhoods and using Fubini's theorem, we conclude that the preimage
of every Lebesgue-null set of $\mathbb S\mathbb R^n$ under $\Phi_w$ is a
Lebesgue-null set in parameter space.

Let $K\subset U$ be compact with Lebesgue measure zero. Put
\[
g_t:=\widetilde\phi_{t_N}^{i_N}\circ\cdots\circ\widetilde\phi_{t_1}^{i_1}.
\]
By continuity of the inverse flows and compactness of $K$, the preimage
$g_t^{-1}(K)$ lies in $U$ for all sufficiently small
$t=(t_1,\ldots,t_N)$. The null-preimage property just proved therefore
yields
\[
\int_B\nu\bigl(g_t^{-1}K\bigr)\,\mathrm dt
=\int_U\Bigl(\int_B\mathbf 1_K\bigl(\Phi_w(t)\bigr)\,\mathrm dt\Bigr)
\mathrm d\nu(w)=0
\]
for every small time box $B$. Hence $(g_t)_\#\nu(K)=\nu(g_t^{-1}K)=0$
for almost every $t\in B$. Taking such $t\to0$ and using
\eqref{eq:euler-TVN} gives
\[
\nu(K)\le(g_t)_\#\nu(K)+2\sqrt C\sum_{j=1}^N|t_j|
=2\sqrt C\sum_{j=1}^N|t_j|\longrightarrow0,
\]
so $\nu(K)=0$. By inner regularity and a countable covering of
$\mathbb S\mathbb R^n$, $\nu$ vanishes on every Lebesgue-null set, and
the Radon--Nikodym theorem gives
\begin{equation*}
\mathrm d\nu=f^0\,\mathrm dq,\qquad f^0\ge0,\qquad
\int_{\mathbb S\mathbb R^n}f^0\,\mathrm dq=1 .
\end{equation*}

\emph{Step 4.} Let $\phi_t^0$ be the flow of $X_0$ on $\mathbb R^n$;
its lift to $\mathbb S\mathbb R^n$ is the flow $\widetilde\phi_t^0$
already introduced in Step 3. From \eqref{eq:euler-assumptions} and the
quadratic homogeneity $X_0(sx)=s^2X_0(x)$ we obtain
\[
\phi_t^0(sx)=s\phi_{st}^0(x),\qquad |\phi_t^0(x)|=|x|,
\qquad \det D_x\phi_t^0=1 .
\]
Differentiating the first identity at $s=1$ and using
$\langle B(\phi_t^0(x),\phi_t^0(x)),\phi_t^0(x)\rangle=0$ gives
\begin{equation}\label{eq:euler-scaling}
|D_x\phi_t^0 x|^2
=|\phi_t^0(x)+tB(\phi_t^0(x),\phi_t^0(x))|^2
=|x|^2+t^2|B(\phi_t^0(x),\phi_t^0(x))|^2 .
\end{equation}
By \eqref{eq:prelim-jacobian},
$\operatorname{Jac}_{dq}\widetilde\phi_t^0(x,z)
=|D_x\phi_t^0z|^{-n}$; since $(\widetilde\phi_t^0)_\#\nu=\nu$ by
\eqref{eq:euler-TV}, the change-of-variables formula yields
\begin{equation}\label{eq:euler-density-invariance}
f^0(\widetilde\phi_t^0(x,z))
=f^0(x,z)|D_x\phi_t^0z|^n \qquad \nu\text{-a.e.}
\end{equation}
As $B(x,x)$ is a nonzero polynomial vector field, its zero set has
Lebesgue measure zero and hence $\nu$-measure zero. Since $\nu$ is a
probability measure with $\nu=f^0\mathrm dq$ and $f^0\in L^1(\mathrm dq)$,
we can choose $R>1$ such that
\begin{equation}\label{eq:euler-good-set}
\nu\Bigl\{|x|\le R,\ |B(x,x)|\ge R^{-1},\
R^{-1}\le f^0(x,z)\le R\Bigr\}>\frac34 .
\end{equation}
Let $G_R$ denote the set in \eqref{eq:euler-good-set}. By invariance,
\[
\nu\bigl(G_R\cap(\widetilde\phi_t^0)^{-1}(G_R)\bigr)
\ge 2\nu(G_R)-1>\frac12 .
\]
After deleting the $\nu$-null exceptional set in
\eqref{eq:euler-density-invariance}, this estimate persists, and both
\eqref{eq:euler-scaling} and \eqref{eq:euler-density-invariance} hold
on the resulting intersection, which we denote by $E_t$. On $E_t$,
\eqref{eq:euler-scaling} and
$|B(\phi_t^0(x),\phi_t^0(x))|\ge R^{-1}$, $|x|\le R$ give
\[
\|D_x\phi_t^0\|\ge\frac{|D_x\phi_t^0x|}{|x|}
\ge\frac{t}{R^2}.
\]
Similarly, \eqref{eq:euler-density-invariance} and the bounds on $f^0$
at the two endpoints give
\[
|D_x\phi_t^0z|^n
=\frac{f^0(\widetilde\phi_t^0(x,z))}{f^0(x,z)}
\le\frac{R}{R^{-1}}=R^2.
\]
Hence, for $t>0$,
\begin{equation}\label{eq:euler-singular-bounds}
\|D_x\phi_t^0\|\ge\frac{t}{R^2},
\qquad
|D_x\phi_t^0z|\le R^{2/n}.
\end{equation}
Fix $x$ and choose an orthonormal basis of $T_x\mathbb R^n$ whose first
vector is the top right singular vector of $D_x\phi_t^0$. Writing
$z=(z_1,\ldots,z_n)\in\mathbb S^{n-1}$, we obtain
$|D_x\phi_t^0z|\ge\|D_x\phi_t^0\||z_1|$. Combined with
\eqref{eq:euler-singular-bounds} on $E_t$, this yields
\[
|z_1|\le\frac{R^{2/n}}{t/R^2}=\frac{R^{2+2/n}}{t}.
\]
Since $E_t$ is contained in the ball $|x|\le R$ and $f^0\le R$ on
$E_t$, fiberwise integration gives
\[
\frac12<\nu(E_t)=\int_{E_t}f^0\,\mathrm dq
\le R\int_{|x|\le R}\mathrm dx
\int_{\{z\in\mathbb S^{n-1}:\,|z_1|\le R^{2+2/n}/t\}}\mathrm dz
\longrightarrow0
\qquad(t\to\infty),
\]
a contradiction. Thus \eqref{eq:euler-minimax} is impossible and
\eqref{eq:euler-test} holds.
\end{proof}

\begin{theorem}\label{thm:euler-divergence}
Under the hypotheses of Proposition~\ref{prop:euler-divergence},
\[
\lim_{\epsilon\to0}\frac{\lambda_1^\epsilon}{\epsilon}
=+\infty .
\]
\end{theorem}

\begin{proof}
Fix $0<\epsilon<1$. Since $\diver X_0=0$ by
\eqref{eq:euler-assumptions} and $\diver(Ax)=\operatorname{tr}A$,
we have $\diver X_0^\epsilon=\epsilon\operatorname{tr}A$. Let
\[
\widetilde{\mathcal L}
=\widetilde X_0^\epsilon+\frac\epsilon2\sum_{k=1}^r\widetilde X_k^2
\]
be the lifted generator of \eqref{eq:euler-sde}. By the
Fisher-information identity \cite[eq.~(6.1)]{BBPS},
\begin{equation}\label{eq:euler-Fisher}
\frac{n\lambda_1^\epsilon}{\epsilon}-2\operatorname{tr}A
=\frac12\sum_{k=1}^r\int_{\mathbb S\mathbb R^n}
\frac{|\widetilde X_k^*f^\epsilon|^2}{f^\epsilon}\,\mathrm dq,
\end{equation}
where $\widetilde X_k^*$ is the formal adjoint with respect to
$\mathrm dq$. Since $f^\epsilon$ is smooth and nonnegative by
H\"ormander regularity and its first derivatives vanish at its zeros,
the quotients are understood to be zero there. For
$\eta_k\in C_c^\infty(\mathbb S\mathbb R^n;\mathbb R)$, integration by
parts and completion of the square give
\[
\begin{aligned}
\int_{\mathbb S\mathbb R^n}
\bigl(\widetilde X_k\eta_k-\eta_k^2\bigr)f^\epsilon\,\mathrm dq
&=\int_{\mathbb S\mathbb R^n}
\bigl(\eta_k\widetilde X_k^*f^\epsilon-\eta_k^2f^\epsilon\bigr)\,\mathrm dq\\
&=\int_{\mathbb S\mathbb R^n}
\left[\frac{|\widetilde X_k^*f^\epsilon|^2}{4f^\epsilon}
-f^\epsilon\left(\eta_k-\frac{\widetilde X_k^*f^\epsilon}{2f^\epsilon}\right)^2\right]\mathrm dq
\le\frac14\int_{\mathbb S\mathbb R^n}
\frac{|\widetilde X_k^*f^\epsilon|^2}{f^\epsilon}\,\mathrm dq .
\end{aligned}
\]
Summing over $k$, using \eqref{eq:euler-Fisher} and stationarity
$\int\widetilde{\mathcal L}\varphi_0\,f^\epsilon\,\mathrm dq=0$, and
bounding the integrand from below by its fiber minimum, we obtain
\begin{equation}\label{eq:euler-bound}
\frac{\lambda_1^\epsilon}{\epsilon}
\ge\frac2n\Bigl\{\operatorname{tr}A
+\int_{\mathbb R^n}\min_{z\in\mathbb S^{n-1}}
\Bigl[\widetilde{\mathcal L}\varphi_0
+\sum_{k=1}^r(\widetilde X_k\eta_k-\eta_k^2)\Bigr](x,z)\,
\mathrm d\mu^\epsilon(x)\Bigr\}.
\end{equation}
For fixed $\varphi_0\in C_c^\infty(\mathbb S\mathbb R^n;\mathbb R)$,
\eqref{eq:euler-lifts} gives
\[
\|\widetilde{\mathcal L}\varphi_0-\widetilde X_0\varphi_0\|_\infty
\le\epsilon\Bigl(\|(Ax,\Pi_zAz)\cdot\nabla\varphi_0\|_\infty
+\frac12\Bigl\|\sum_{k=1}^r\widetilde X_k^2\varphi_0\Bigr\|_\infty\Bigr)
\longrightarrow0
\]
as $\epsilon\to0$. Given $C>0$, choose the test functions
provided by Proposition~\ref{prop:euler-divergence}. Then
\eqref{eq:euler-bound} together with \eqref{eq:euler-test} yields
\[
\liminf_{\epsilon\to0}\frac{\lambda_1^\epsilon}{\epsilon}
\ge\frac2n\bigl(C+\operatorname{tr}A\bigr).
\]
Since $C>0$ is arbitrary, the claim follows.
\end{proof}
\end{newrevision}

\begingroup
\renewcommand{\addcontentsline}[3]{}
\section*{Acknowledgements}
\endgroup

This work is supported by the National Key R\&D Program of China under
grant 2023YFA1009200, and by the National Natural Science Foundation of
China under grants 12531009 and 126B2011.

\begingroup
\renewcommand{\addcontentsline}[3]{}
\section*{Declarations}
\endgroup

\noindent\textbf{Author Contributions.}\quad
We equally contributed to the manuscript.

\medskip
\noindent\textbf{Data Availability.}\quad
No datasets were generated or analysed during the current study.

\medskip
\noindent\textbf{Competing interests.}\quad
The authors declare no competing interests.

\end{document}